\documentclass[11pt]{amsart}
\usepackage[utf8]{inputenc}
\usepackage[pdftex]{graphicx}
\usepackage{amssymb}
\usepackage{amsmath}
\usepackage{amsfonts}
\usepackage{amsthm}
\usepackage{bm}
\usepackage{mathrsfs}
\usepackage{comment}
\usepackage[left=2cm, right=2cm, bottom=3cm]{geometry}
\IfFileExists{stmaryrd.sty}{\usepackage{stmaryrd}}{}
\usepackage{enumitem}
\usepackage{mathtools}
\usepackage{thmtools}
\usepackage{thm-restate}
\makeatletter
\@ifundefined{newcounteralias}{}{%
  \renewcommand\thmt@autorefsetup{%
    \@xa\def\csname\thmt@envname autorefname\@xa\endcsname\@xa{\thmt@thmname}}%
}
\makeatother

\IfFileExists{ulem.sty}{\usepackage[normalem]{ulem}}{} 

\usepackage{xcolor}
\definecolor{antiquefuchsia}{rgb}{0.57, 0.36, 0.51}
\definecolor{azure}{rgb}{0.0, 0.5, 1.0}
\definecolor{indigo}{rgb}{0.0, 0.25, 0.42}

\definecolor{linkcolour}{rgb}{0,0,0.7}
\definecolor{urlcolour}{rgb}{0,0,0.4}
\definecolor{citecolour}{rgb}{0.4,0.1,0}

\usepackage[backref=page, colorlinks = true, linkcolor = linkcolour, citecolor = citecolour]{hyperref}

\renewcommand*{\backref}[1]{}
\renewcommand*{\backrefalt}[4]{%
	\ifcase #1 (Not cited.)%
	\or        (Cited on page~#2.)%
	\else      (Cited on pages~#2.)%
	\fi}

\makeatletter
\def\th@plain{%
	\thm@notefont{}
	\itshape 
}
\def\th@definition{%
	\thm@notefont{}
	\normalfont 
}
\makeatother

\numberwithin{equation}{section}

\usepackage[nameinlink,noabbrev]{cleveref}
\hypersetup{hypertexnames=false}
\makeatletter
\disable@package@load{etex}{}
\makeatother
\usepackage{autonum}
\usepackage{xpatch}

\newtheorem{theorem}{Theorem}[section]
\newtheorem{lemma}[theorem]{Lemma}
\newtheorem{proposition}[theorem]{Proposition}
\newtheorem{corollary}[theorem]{Corollary}

\newtheorem{conjecture}{Conjecture}
\newtheorem{conjectureprime}{Conjecture}

\crefname{conjectureprime}{conjecture}{conjectures}
\Crefname{conjectureprime}{Conjecture}{Conjectures}

\theoremstyle{definition}
\newtheorem{definition}[theorem]{Definition}
\newtheorem{convention}[theorem]{Convention}

\newtheorem*{definition*}{Definition}
\theoremstyle{remark}
\newtheorem{remark}[theorem]{Remark}

\crefname{conjecture}{conjecture}{conjectures}
\Crefname{conjecture}{Conjecture}{Conjectures}
\crefname{convention}{convention}{conventions}
\Crefname{convention}{Convention}{Conventions}

\newtheoremstyle{named}{}{}{\itshape}{}{\bfseries}{.}{.5em}{#3}
\theoremstyle{named}

\newcommand{\Z}{\mathbb{Z}}
\newcommand{\R}{\mathbb{R}}

\newcommand{\ind}{\mathrm{ind}}

\newcommand{\mres}{\mathbin{\vrule height 1.6ex depth 0pt width
		0.13ex\vrule height 0.13ex depth 0pt width 1.3ex}}

\newcommand{\cur}[1]{[\![#1]\!]}

\DeclareMathOperator{\spt}{spt}
 
\DeclareMathOperator{\dvol}{dvol}
\DeclareMathOperator{\dist}{dist}
\DeclareMathOperator{\dmn}{dmn}
\DeclareMathOperator{\diam}{diam}
\DeclareMathOperator{\Per}{Per}
\DeclareMathOperator{\BV}{BV}

\DeclareMathOperator{\Vol}{Vol}
\DeclareMathOperator{\Area}{Area}
\DeclareMathOperator{\divergence}{div}

\DeclareMathOperator{\Ric}{Ric}

\DeclareMathOperator{\Hess}{Hess}

\DeclareMathOperator{\graph}{graph}

\DeclareMathOperator{\reg}{reg}
\DeclareMathOperator{\sing}{sing}

\DeclareMathOperator{\Lip}{Lip}
\DeclareMathOperator{\MetRp}{Met_{\Ric >0}}

\DeclareMathOperator{\hnm}{\mathfrak{h}_\textnormal{nm}}

\def\Z{\ensuremath\mathbb{Z}}

\newcommand{\one}{\bm{1}}

\newcommand{\Acal}{\mathcal{A}}

\newcommand{\Ccal}{\mathcal{C}}

\newcommand{\Fcal}{\mathcal{F}}
\newcommand{\Gcal}{\mathcal{G}}
\newcommand{\Hcal}{\mathcal{H}}
\newcommand{\Ical}{\mathcal{I}}

\newcommand{\Ncal}{\mathcal{N}}
\newcommand{\Ocal}{\mathcal{O}}
\newcommand{\Pcal}{\mathcal{P}}

\newcommand{\Scal}{\mathcal{S}}

\newcommand{\Ucal}{\mathcal{U}}
\newcommand{\Vcal}{\mathcal{V}}

\newcommand{\Zcal}{\mathcal{Z}}

\newcommand{\Xfrak}{\mathfrak{X}}

\newcommand{\Gscr}{\mathscr{G}}

\newcommand{\Nscr}{\mathscr{N}}

\newcommand{\Pscr}{\mathscr{P}}

\newcommand{\Cbf}{\mathbf{C}}

\newcommand{\Fbf}{\mathbf{F}}

\newcommand{\Ibf}{\mathbf{I}}

\newcommand{\Lbf}{\mathbf{L}}
\newcommand{\Mbf}{\mathbf{M}}

\newcommand{\Wbf}{\mathbf{W}}

\newcommand{\fbf}{\mathbf{f}}

\newcommand{\vbf}{\mathbf{v}}

\newcommand{\IV}{\mathcal{IV}}

\title[Generic existence of a smooth minimal hypersurface in dimensions 9, 10, and 11]{Generic existence of a smooth minimal hypersurface under positive Ricci curvature in dimensions 9, 10, and 11}

\author[R. Caniato]{Riccardo Caniato}
\address{Warwick Mathematics Institute, Zeeman Building, University of Warwick, Coventry, CV4 7AL, United Kingdom}
\email{riccardo.caniato@warwick.ac.uk}

\author[M. Gaudet]{Mitchell Gaudet}
\address{University of Toronto, Department of Mathematics, 40 St George Street, Toronto, ON M5S 2E4, Canada}
\email{mitchell.gaudet@mail.utoronto.ca}

\author[L. Sarnataro]{Lorenzo Sarnataro}
\address{University of Toronto, Department of Mathematics, 40 St George Street, Toronto, ON M5S 2E4, Canada}
\email{lorenzo.sarnataro@utoronto.ca}

\author[F. Schulze]{Felix Schulze}
\address{Warwick Mathematics Institute, Zeeman Building, University of Warwick, Coventry, CV4 7AL, United Kingdom}
\email{felix.schulze@warwick.ac.uk}

\author[T. Talipov]{Talant Talipov}
\address{University of Toronto, Department of Mathematics, 40 St George Street, Toronto, ON M5S 2E4, Canada}
\email{talant.talipov@mail.utoronto.ca}

\begin{document}
	\begin{abstract}
        For $9\leq n+1\leq11$, we show that a generic closed $(n+1)$-dimensional Riemannian manifold with positive Ricci curvature admits a smooth closed embedded two-sided minimal hypersurface of index one which realises the first min-max width of the area functional. This extends the result of Chodosh--Liokumovich--Spolaor to these dimensions. The main idea of the proof is to reduce the regularity problem for min-max minimal hypersurfaces to a local Plateau problem near their singular sets and then apply the recent results on generic regularity for the Plateau problem by Chodosh--Mantoulidis--Schulze and Chodosh--Mantoulidis--Schulze--Wang.
	\end{abstract}
	\maketitle
	\thispagestyle{empty}

    \setcounter{tocdepth}{1}
    \tableofcontents
    
	\section{Introduction}\label{sec:intro}
	
	Minimal submanifolds are a central object of study in geometric analysis, and their existence theory has played a major role in the development of the calculus of variations. The easiest way to produce a minimal submanifold is to minimise area in some nontrivial class. 
	
	The well-known Plateau problem asks for the existence of a $k$-dimensional submanifold $\Sigma\subset \R^{n+1}$ of least area among those spanning a prescribed boundary $\Gamma^{k-1}$. In the early 1930s, Douglas and Rad\'o independently solved the classical problem of finding a least-area disc spanning a Jordan curve in $\R^3$ \cite{DouglasPlateau,RadoPlateau}. Later, geometric measure theory, and, more specifically, the theory of integral currents \cite{FedererFleming}, provided a very general framework in which the Plateau problem can be posed in arbitrary dimension. In the codimension-one setting (i.e. when $k=n$), given a smooth, closed, oriented $(n-1)$-dimensional submanifold $\Gamma\subset\R^{n+1}$, one seeks an integral $n$-current $T$ of least mass among those satisfying $\partial T=\cur{\Gamma}$. On a closed Riemannian manifold $(M^{n+1},g)$, a closely related problem is to minimise mass among integral cycles representing a prescribed non-zero homology class $\alpha\in H_n(M;\Z)$. For both problems, the compactness and lower semicontinuity theorems of Federer--Fleming \cite{FedererFleming} imply the existence of minimisers in the class of integral $n$-currents.
	
	Moreover, by the classical interior regularity theory \cite{Fleming62,DeGiorgi65,Almgren66,Simons68,Federer70}, any such minimiser $T$ is supported on a smooth minimal hypersurface away from a closed set $\sing T$ of Hausdorff dimension at most $n-7$. For the oriented Plateau problem, Hardt--Simon's boundary regularity theorem \cite{HardtSimonBoundary} also shows that the singular set $\sing T$ is disjoint from the boundary $\Gamma$. 
	In particular, minimisers are smooth when $n+1\leq7$, while in ambient dimension eight their singularities are isolated points. 
	This dimension bound is sharp, as it is shown e.g. by the 7-dimensional Simons cone \cite{Simons68} $C^{3,3}\subset \R^8$, which is area-minimising (by Bombieri--De Giorgi--Giusti \cite{BDGG69}) and has an isolated singularity at the origin. Products $C^{3,3}\times \R^k$ with Euclidean factors exhibit examples of locally area-minimising $n$-currents with singular sets of Hausdorff dimension $n-7$ for all $n\geq 7$.
	
	A longstanding question in geometric measure theory (\cite[Problem~108]{Yau82}, \cite[Problem~5.16]{Bro86}) is whether singularities are a \emph{generic} feature of area-minimising hypersurfaces, or, more precisely, whether they persist under small perturbations of the boundary (in the case of the Plateau problem) or the metric (in the case of homology minimisers). As a consequence of the results in \cite{HardtSimon85}, Hardt--Simon obtained a generic regularity theorem for the Plateau problem in $\R^8$ which states that singularities of area-minimising 7-dimensional hypersurfaces can be perturbed away by (arbitrarily small) $C^\infty$ perturbations of the boundary $\Gamma$. Building on this theorem, Smale \cite{Smale93} established the corresponding generic regularity result for homological minimisers under perturbations of the ambient metric. The recent results of Chodosh--Mantoulidis--Schulze \cite{CMS1,CMS2} establish generic smoothness for the Plateau problem and for homological minimisation in ambient dimensions $9 \leq n+1 \leq 10$, together with improved partial regularity in higher dimensions. Even more recently, Chodosh--Mantoulidis--Schulze--Wang \cite{CMSW} extended generic smoothness to ambient dimension $n+1 = 11$. For our purposes, consider the following version of generic regularity for the Plateau problem, which we state directly in the setting of Riemannian manifolds.
	
	\begin{conjecture}[Generic regularity for the Plateau problem: Riemannian version]
		\label{conj:plateau}
		Let $(N^{n+1}, \mathrm g)$ be a smooth closed oriented Riemannian manifold, and let $\Gamma\subset N$ be a smooth closed oriented $(n-1)$-dimensional embedded submanifold such that $[\Gamma]=0\in H_{n-1}(N;\mathbb Z)$.
		Then there exist arbitrarily small $C^\infty$-perturbations $\Gamma'$ of $\Gamma$ for which every area-minimising integral $n$-current with boundary $\cur{\Gamma'}$ is of the form $\cur{\Sigma'}$ for a smooth compact embedded oriented hypersurface $\Sigma'\subset N$ with $\partial \Sigma'=\Gamma'$.
	\end{conjecture}
	
		In order to be able to deal with possibly non-orientable manifolds, we need the following slightly stronger version of \Cref{conj:plateau}.
	
	\begin{conjectureprime}
		\label{conj:plateau-equivariant}
		Let $(N^{n+1}, \mathrm g)$ be a smooth closed oriented Riemannian manifold, and let $\tau$ be a free orientation-reversing isometric involution of $N$. Let
		$\Gamma\subset N$ be a smooth closed oriented $(n-1)$-dimensional embedded submanifold and suppose there exists an area-minimising integral $n$-current $T$ such that $\partial T=\cur{\Gamma}$ and $\tau_\#T=-T$.
		Then there exist arbitrarily small $\tau$-equivariant $C^\infty$-perturbations $\Gamma'$ of $\Gamma$ such that every area-minimising integral $n$-current $T'$
		with $\partial T'=\cur{\Gamma'}$ is of the form
		\[
		T'=\cur{\Sigma'},
		\]
		where $\Sigma'\subset N$ is a smooth compact oriented embedded
		hypersurface with $\partial\Sigma'=\Gamma'$.
	\end{conjectureprime}
	
	Notice that \Cref{conj:plateau-equivariant} implies \Cref{conj:plateau}. Indeed, suppose $(N, \mathrm g)$ and $\Gamma$ are as in \Cref{conj:plateau} and set $\widetilde{N}=N\sqcup (-N)$, where $-N$ denotes $N$ with the opposite orientation. Let $\tau:\widetilde{N}\to \widetilde{N}$ interchange the two copies of $N$, and let $\widetilde{\Gamma}=\Gamma\sqcup(-\Gamma)$. By applying \Cref{conj:plateau-equivariant} to $\widetilde{N}$ and boundary $\widetilde{\Gamma}$, we recover \Cref{conj:plateau} for $N$ and $\Gamma$.
	
	In \Cref{ap:equivariant-Plateau}, we prove that the results in \cite{CMS1,CMS2,CMSW} imply \Cref{conj:plateau-equivariant} for $9\leq n+1\leq 11$.
	
	\medskip
	
	When $H_n(M;\Z)=0$, minimisation in a homology class cannot
	produce a nontrivial minimal hypersurface. Min-max theory provides an alternative, producing minimal hypersurfaces by considering topologically nontrivial families of cycles rather than individual homology classes.
	
	In this paper, we shall consider the class $\Pcal$ of $L^1$-continuous one-parameter families of sets of finite perimeter, starting at the empty set and ending at $M$, and the following min-max width associated to this class:
	\begin{equation}
		\Wbf(M,g)\coloneqq\inf_{\Omega\in\Pcal}\sup_{t\in[0,1]}
		\Per_g(\Omega(t))>0.
	\end{equation}
	Almgren--Pitts min-max theory, together with Schoen--Simon's regularity theory, shows that the first min-max width is realised by a stationary integral varifold supported on a finite union of closed embedded minimal hypersurfaces, each appearing with some positive integer multiplicity and smoothly embedded away from a closed singular set of Hausdorff dimension at most $n-7$ \cite{Pitts,SchoenSimon}. In particular, for $3 \leq n+1 \leq 7$, any smooth closed Riemannian manifold $(M^{n+1}, g)$ admits a nonempty smooth closed embedded minimal hypersurface.
	
	The subsequent development of min-max theory has greatly strengthened
	these existence and regularity results. Marques--Neves proved the existence of infinitely many minimal hypersurfaces under positive Ricci curvature in dimensions $3 \leq n+1 \leq 7$ \cite{MNRicci}. The Weyl law for the volume spectrum of Liokumovich--Marques--Neves \cite{LMNWeyl} was used to prove density of minimal hypersurfaces for
	generic metrics in dimensions $3 \leq n+1 \leq 7$ by Irie--Marques--Neves \cite{IMNDensity}. Finally, Song established the existence of
	infinitely many smooth closed embedded minimal hypersurfaces for every
	metric in these dimensions \cite{Song23}. 
	
	In ambient dimensions $n+1\geq8$, Li \cite{LiInfinitelyMany23} proved that a $C^\infty$-generic metric admits infinitely many closed minimal hypersurfaces with singular sets of Hausdorff dimension at most $n-7$. Further, Chodosh--Liokumovich--Spolaor \cite{CLS} proved generic existence of a smooth minimal hypersurface in $8$-manifolds with positive Ricci curvature\footnote{See also \cite{BellettiniMarshallStevens25}, where the techniques of \cite{CLS} are adapted to the Allen--Cahn setting to prove generic existence of smooth constant mean curvature hypersurfaces in closed Riemannian 8-manifolds with positive Ricci curvature.}. Li--Wang \cite{LiWang25} subsequently established smoothness and nondegeneracy of all embedded locally stable minimal hypersurfaces for generic metrics in dimension $n+1 = 8$; see also Wang \cite{WangDeformations20}. 
	
	
	We first show that generic regularity for the
	Plateau problem can be used to establish generic existence of smooth
	closed minimal hypersurfaces. Write $\MetRp(M)$ for the space of smooth metrics with positive Ricci curvature, endowed with the $C^\infty$ topology, and assume that this space is nonempty.
	
	\begin{theorem}
		\label{thm:conditional}
		Let $M^{n+1}$ be a smooth closed manifold with $n\geq2$, and assume
		\Cref{conj:plateau-equivariant} holds in ambient dimension $n+1$. Then the set of metrics in $\MetRp(M)$ admitting a nonempty smooth closed embedded two-sided nondegenerate minimal hypersurface is open and dense in $\MetRp(M)$. Moreover, every $g\in\MetRp(M)$ can be approximated in the $C^\infty$-topology by such metrics within its conformal class. If $M$ is orientable, then \Cref{conj:plateau} suffices.
	\end{theorem}
	
	As we mentioned above, the results of \cite{CMS1,CMS2,CMSW} imply \Cref{conj:plateau-equivariant} for $9\leq n+1\leq11$ (see \Cref{thm:equivariant-Plateau}). In these dimensions, the almost-everywhere regularity of ordered families of minimisers also allows us to choose the smooth hypersurface so that it realises the first min-max width of the area functional. We obtain the following strengthening of \Cref{thm:conditional}.

	\begin{theorem}\label{thm:main}
		Let $M^{n+1}$ be a closed smooth manifold with $9\leq n+1\leq11$.
		There is an open dense set $\Gscr\subset\MetRp(M)$ such that, for every $g\in\Gscr$, the first min-max width $\Wbf(M,g)$ is realised with multiplicity one by a smooth closed connected embedded two-sided nondegenerate minimal hypersurface of index one.
		Moreover, every $g\in\MetRp(M)$ can be approximated by metrics in $\Gscr$ within its conformal class.
	\end{theorem}
	
	When $M$ is connected, we can moreover choose $\Gscr$ so that, for every $g\in \Gscr$, the smooth minimal hypersurface $\Sigma_g$ in \Cref{thm:main} induces the unique varifold of \emph{boundary type} which realises the first min-max width $\Wbf(M,g)$ (see \Cref{def:first-width-realiser} and \Cref{cor:unique-boundary-type}). Any other varifold realising this width must be induced by a one-sided, optimally regular minimal hypersurface $S$ (with multiplicity one). Such an $S$ cannot occur if $H_n(M;\Z_2)=0$, nor can it arise as a limit of the Allen--Cahn min-max critical points considered by Bellettini in \cite{BellettiniMultiOne} (see  \Cref{rmk:uniqueness-without-boundary-type} and \Cref{rmk:one-sided-allen-cahn}).
	
	There is a further sense in which $\Sigma_g$ is unique, without any homological assumption. For every $g\in\Gscr$ as above, the critical set of \emph{every} minimising sequence of sweepouts contains $|\Sigma_g|$, and there is a minimising sequence whose critical set is exactly $\{|\Sigma_g|\}$ (see \Cref{cor:critical-sets}). Indeed, by adapting the deformation argument of Marques–Neves \cite[Section~7]{MNIndex2}, we can modify any given minimising sequence without changing the metric. In the new sequence, whenever we choose one slice from each sweepout so that the perimeters tend to the width, the boundaries of these slices converge as varifolds to $|\Sigma_g|$.
	
	\medskip
	
	Finally, the gluing construction for \Cref{thm:conditional}, combined with the higher-dimensional conclusion of \Cref{thm:equivariant-Plateau}, yields a quantitative improvement of the dimension estimate for the
    singular set for a dense set of metrics in higher dimensions.
	
	\begin{theorem}\label{thm:higher-dimensional}
		Let $M^{n+1}$ be a closed smooth manifold with $n+1\geq12$. There is a
		constant $\varepsilon_n>0$, depending only on $n$, such that every
		$g\in\MetRp(M)$ is the smooth limit of metrics
		\begin{equation}
			g_j=e^{2f_j}g\in\MetRp(M),
		\end{equation}
		where the $f_j\in C^\infty(M)$ converge smoothly to $0$, and  for each $j$, $M$ admits a nonempty, possibly singular, $g_j$-minimal hypersurface $\Sigma_j$ with closed support, embedded two-sided regular part, and
		\begin{equation}
			\dim_{\Hcal}\sing\Sigma_j\leq n-10-\varepsilon_n.
		\end{equation}
		In particular, metrics admitting such a hypersurface form a dense subset
		of $\MetRp(M)$.
	\end{theorem}
	
	\medskip
	\noindent\textbf{Outline of the argument.}
	As discussed above, the main idea of the proof is to reduce the regularity problem for min-max minimal hypersurfaces to a Plateau problem near their singular sets. For simplicity, assume throughout this outline that $M$ is connected. Fix a smooth positive Ricci metric $g$. The results of \cite{ZhouPositiveRicci,RamirezLuna,BellettiniMultiOne} provide a connected, two-sided, multiplicity-one, index-one minimal hypersurface $\Sigma$ realising the first min-max width; see \Cref{thm:positive-Ricci-width}. Moreover, $\Sigma$ bounds a set $E$ of finite perimeter and belongs to an optimal nested sweepout whose perimeter has a strict maximum at $E$; see \Cref{prop:ONVP-Zhou-hypersurface}.
	
	The first step is to show that $E$ minimises perimeter against changes supported near the singular set $\Scal=\overline\Sigma\setminus\Sigma$. Following the strategy of \cite{CLS}, we use an unstable variation $(\phi_s)_{s\in(-1, 1)}$ supported away from the singular set $\Scal$ of $\Sigma$ to decrease perimeter on both sides of $E$. If a sufficiently small modification away from this unstable region also decreased perimeter, the interpolation arguments of \cite{CLS} would allow us to combine these deformations and obtain a new sweepout with maximal perimeter strictly below the width. This contradiction gives \Cref{prop:minimisation-near-S}. In particular, by choosing a sufficiently small neighbourhood of $\Scal$, we obtain that $E$ is a perimeter-minimiser against every change compactly supported in that neighbourhood.
	
	We next turn this perimeter-minimising property into a Plateau problem in the space of integral currents. To treat orientable and non-orientable manifolds uniformly, we take $\pi:\widetilde M\to M$ to be the identity if $M$ is orientable and its orientation double cover otherwise, and set $\widetilde E=\pi^{-1}(E)$ and $C=\partial\cur{\widetilde E}$.
	
	In \Cref{prop:unique-minimiser}, we choose a smooth domain $D$ containing the lifted singular set such that $T=C\mres D$ is the unique area-minimising integral current with boundary $\cur{\Gamma}$, where $\Gamma=\pi^{-1}(\Sigma)\cap\partial D$ is smooth.
	
	Keeping the ambient metric fixed, we now perturb $\Gamma$ using the assumption that \Cref{conj:plateau-equivariant} holds\footnote{\Cref{conj:plateau} is sufficient when $M$ is orientable.}. This gives boundaries $\Gamma_j$ converging smoothly to $\Gamma$ for which every area-minimising integral current is smooth and has multiplicity one. In the non-orientable case, the boundary perturbations commute with the deck involution $\tau$, and \Cref{lem:equivariant-minimiser} allows us to choose minimisers $T_j$ satisfying $\tau_\#T_j=-T_j$. The uniqueness of $T$ therefore forces the $T_j$ to converge back to $T$ and this convergence is smooth on compact subsets of $\reg T\setminus \spt \partial T$ by the interior regularity theory.
	
	Finally, we perform a gluing construction on a fixed regular annulus surrounding the singular set and lying strictly inside $D$, where the supports of $T_j$ are small normal graphs converging smoothly to the original hypersurface. The resulting hypersurface is smooth, and its mean curvature is supported in the regular transition region and tends smoothly to zero. A conformal change of metric supported near that region then makes it minimal.
	In the non-orientable case, the construction is equivariant, and the unit normal descends to the quotient, giving an embedded two-sided hypersurface in $M$. This proves \Cref{prop:gluing}. A further arbitrarily small conformal perturbation makes the resulting smooth minimal hypersurface nondegenerate while preserving its minimality; see \Cref{lem:non-degenerate-conformal}. 
	
	Since positive Ricci curvature persists under sufficiently small perturbations, this proves the density assertion in \Cref{thm:conditional}. Nondegeneracy then allows us to apply the implicit function theorem, which proves openness.
	
	To obtain a smooth hypersurface realising the first min-max width in \Cref{thm:main}, we refine the choice of smooth approximations. Let $\phi_s$ denote the unstable flow as above. For fixed sufficiently small $\varepsilon>0$, we show that the functional
    \[
    	\Gcal_g(F)\coloneqq\max_{|s|\leq\varepsilon}\Per_g(\phi_s(F))
    \]
    has a local minimum at $E$. We then choose a small conformal perturbation $\widehat g$ of $g$ so that, among competitors $F$ close to $E$, equality $\Gcal_{\widehat g}(F)=\Gcal_{\widehat g}(E)$ holds only if $F=\phi_s(E)$ for some $|s|\leq\varepsilon$ (\Cref{subsec:unstable-flow}). We vary the Plateau boundary in a finite-dimensional family and, for each boundary parameter, solve the Dirichlet problem for a minimal graph on the regular exterior. Let $f$ denote the minimum filling area plus the area of the corresponding minimal exterior. The strict inequality for $\Gcal_{\widehat g}$ away from the unstable flow gives $f(p)>f(0)$ for all sufficiently small $p\neq0$. Since $f$ is semiconcave and the filling is smooth for almost every parameter, we obtain $p_j\to0$ and $a_j\to0$ such that the filling at $p_j$ is smooth and $p_j$ minimises $p\mapsto f(p)-a_j\cdot p$ on a fixed ball about zero (\Cref{prop:pc-contact}).

	Set $D_0=\pi(D)$. We glue the filling at $p_j$ to the minimal exterior and make the resulting hypersurface $T_j$ minimal by changing the metric outside $D_0$. We then make a further conformal change on a fixed collar inside $D_0$. The conformal factor equals one on $T_j$ and increases the area of any nearby graph by at least a constant times the squared $L^2$ norm of the difference of the graph heights on a smaller collar. Let $h_j$ be the resulting metric and choose $S_j$ realising the first min-max width $\Wbf(M,h_j)$ as in \Cref{thm:positive-Ricci-width}. Since $\widehat g=g$ on $\overline\Sigma$ and $\widehat g>g$ elsewhere, comparison of the signed-distance sweepouts through $S_j$ in the original and perturbed metrics gives smooth multiplicity-one convergence to $\Sigma$ on the regular exterior and collar (\Cref{lem:width-concentration}).

	On the collar, the graph functions of $S_j$ and $T_j$ satisfy the same minimal hypersurface equation. Elliptic estimates therefore control every derivative of the difference of their boundary heights by the $L^2$ norm of the difference of the two graphs on the smaller collar. We take the family of boundary heights to be spanned by eigenfunctions of the boundary Laplacian and project the boundary height of $S_j$ onto this space. Since $S_j$ is minimal, the first variations of the interior and exterior areas cancel. By choosing sufficiently many eigenfunctions, the area error from the projection is thus bounded by the increase due to the conformal change. The affine lower bound for $f$ gives $\Wbf(M,h_j)\geq\Area_{h_j}(T_j)$, and the signed-distance sweepout through $T_j$ gives the reverse inequality (\Cref{prop:width-comparison}). A final arbitrarily small conformal perturbation preserves the width and makes $T_j$ nondegenerate. The nearby hypersurfaces supplied by \Cref{thm:positive-Ricci-width} then coincide with the smooth continuation of $T_j$, which therefore has index one.

	For the sake of completeness, we include two technical appendices. In \Cref{ap:equality-widths}, we show that the notion of width used in \cite{ZhouPositiveRicci, RamirezLuna} coincides with the one in \cite{CLS}. Finally, in \Cref{ap:equivariant-Plateau}, we prove that the results in \cite{CMS1,CMS2,CMSW} imply \Cref{conj:plateau-equivariant} in (ambient) dimensions 9, 10, and 11, and give improved singular-set bounds in higher dimensions, which supply the regularity input for \Cref{thm:main} and \Cref{thm:higher-dimensional}.
	
	\medskip
	\noindent\textbf{Acknowledgements.} 
	The ideas of this paper were developed independently and at essentially the same time by M.G., L.S., and T.T. on the one hand, and by R.C. and F.S. on the other. Once we realised how closely our arguments agreed, we chose to present them in a single account. We believe the collaboration has strengthened the final result.\\
	M.G., L.S., and T.T. are grateful to Yevgeny Liokumovich for his invaluable supervision and encouragement throughout this work. We are also thankful to Otis Chodosh for his precious comments, which helped to improve the main results of this paper.\\
    M.G. was partially supported by Ontario Graduate Scholarship (OGS). T.T. was partially supported by Ontario Graduate Scholarship (OGS), University Doctoral Excellence Award (UDEA), and Dr. Sergiy and Tetyana Kryvoruchko Graduate Scholarship in Mathematics. R.C.~and F.S.~have received funding by the European Union (European Research Council (ERC), GENREG -- 101200301). Views and opinions expressed are however those of the authors only and do not necessarily reflect those of the European Union or the European Research Council. Neither the European Union nor the granting authority can be held responsible for them.
	
	\medskip
	\noindent\textbf{Statement of AI use.}
	Artificial intelligence tools were used solely to identify typographical errors in the manuscript. No AI-generated text is included in the paper. All mathematical ideas, arguments, and results are entirely the authors' own.
	
	\section{Preliminaries}
	
	Let $(M^{n+1}, g)$ be a closed connected Riemannian manifold with $n\geq 2$ and let $\Ccal(M)$ denote the collection of sets $\Omega\subset M$ of finite perimeter (also known as \emph{Caccioppoli sets}), identified up to sets of volume zero. Briefly, a measurable subset $\Omega$ of $M$ is a set of finite perimeter if 
	\begin{equation}
		\Per(\Omega)\coloneqq \sup\left\{\int_M\one_\Omega \divergence X\, \dvol_g: X\in \Xfrak(M), \|X\|_{C^0}\leq 1\right\}<+\infty,
	\end{equation}
	where $\one_\Omega$ denotes the indicator function of $\Omega$ and $\Xfrak(M)$ denotes the space of smooth vector fields on $M$. Alternatively, this can be expressed as saying that $\one_\Omega\in \BV(M)$, i.e. the indicator function $\one_\Omega$ of $\Omega$ is a function of bounded variation. 
	
	By a result of De Giorgi \cite[14.3]{SimonGMT}, the vector-valued Radon measure $D\one_\Omega$ can be represented as $D\one_\Omega=-\nu_\Omega\Hcal^n\mres\partial^*\Omega$, where the $n$-rectifiable set $\partial^*\Omega$ is the \emph{reduced boundary} of $\Omega$, and $\nu_\Omega$ is the outward pointing normal of $\Omega$, which is defined $\Hcal^n$-a.e. on $\partial^*\Omega$. See
	\cite[\S 14]{SimonGMT} for more details.
	
	Let $\Ibf_k(M)$ denote the space of $k$-dimensional integral currents on $M$, $\Zcal_k(M,\Z_2)$ the component of the zero cycle in the space of mod 2 flat $k$-cycles of finite mass (cf. \cite{FlemingFlatChains}), and let $\Fcal$ and $\Mbf$ denote the flat distance \cite[\S 31]{SimonGMT} and mass norm \cite[26.4]{SimonGMT}, respectively.
	Moreover, let $\Vcal_k(M)$ be the space of $k$-varifolds in $M$ and $\IV_k(M)$ the space of integral $k$-varifolds in $M$ (cf. \cite[Chapter 4]{SimonGMT}). 
	If $T\in \Ibf_k(M)$ or $\Zcal_k(M,\Z_2)$, then let $|T|$ denote the integral $k$-varifold associated to $T$, and $\|T\|$ the associated Radon measure.
	
	As in \cite[1.1]{CLS}, notice that if $\Omega \in \Ccal(M)$, then we can identify $D\one_\Omega$ with an element of $\Zcal_n(M, \Z_2)$, which we denote by
	\begin{equation}
		\partial\Omega\coloneqq \partial\cur{\Omega}_2, 
	\end{equation}
	where $[\![\Omega]\!]_2$ is the top-dimensional mod~2 chain associated with $\Omega$. Thus $\partial\Omega$ has multiplicity one on $\partial^*\Omega$ and $\Mbf(\partial\Omega)=\Per(\Omega)$.
	On $\Ccal(M)$ we use the $L^1$ metric, equivalently the flat distance of the associated top-dimensional mod~2 chains. Thus, for $\Omega_1,\Omega_2\in\Ccal(M)$,
	\begin{equation}\label{eq:flat-metric-Caccioppoli}
		\Fcal(\Omega_1, \Omega_2)=\|\one_{\Omega_1}-\one_{\Omega_2}\|_{L^1}=\Vol(\Omega_1\Delta\Omega_2),\quad \text{and}\quad\Fcal(\partial\Omega_1, \partial\Omega_2)\leq \Fcal(\Omega_1, \Omega_2),
	\end{equation}
	where, for simplicity, we write $\Vol(\Omega)=\Hcal^{n+1}(\Omega)=\|\one_\Omega\|_{L^1}$, and $\Omega_1\Delta\Omega_2$ denotes the symmetric difference $(\Omega_1\setminus\Omega_2)\cup(\Omega_2\setminus\Omega_1)$ of $\Omega_1$ and $\Omega_2$.
	
	\subsection{Singular hypersurfaces}
	Similarly to \cite{LiWang25}, throughout this paper, by a \emph{singular hypersurface} in $M$ we shall mean a $C^2$ $n$-dimensional submanifold $\Sigma$ such that
	\begin{equation}
		\Hcal^n(\Sigma)<+\infty, \quad \Hcal^{n-2}(\overline \Sigma \setminus \Sigma)=0.
	\end{equation}
	Then $|\Sigma|\coloneqq \vbf(\Sigma, \one_\Sigma)$ is an integral varifold with $\spt \|\Sigma\|=\overline{\Sigma}$ and
	\begin{equation}
		\reg|\Sigma|=\bigg\{x \in \overline{\Sigma}:
		\begin{array}{l}
			\textrm{$\exists r>0$ such that $\overline{\Sigma}\cap B_{r}(x)$ is a properly }
			\\
			\textrm{embedded $C^2$ hypersurface in $B_r(x)$}
		\end{array}\bigg\}, \quad \sing|\Sigma|=\overline{\Sigma}\setminus\reg|\Sigma|.
	\end{equation}
	
	\begin{convention}\label{convention-regular-set}
		Up to an $\Hcal^n$-null set, we may (and from now on shall) assume without loss of generality that $\Sigma=\reg|\Sigma|$ and $\overline{\Sigma}\setminus\Sigma=\sing|\Sigma|$. We shall then abuse notation and often write $\reg\Sigma$ and $\sing\Sigma$ for the regular and singular sets of the varifold $|\Sigma|$.
	\end{convention}
	
	We shall now define \emph{orientability} and \emph{two-sidedness} for singular hypersurfaces.
	\begin{definition}[Orientability]
		We say that a singular hypersurface is \emph{orientable} if its regular part is orientable, and otherwise we say it is \emph{non-orientable}.
	\end{definition}
	
	\begin{definition}[Two-sidedness]
		Let $U\subset M$ be open. 
		We say a singular hypersurface is \emph{two-sided} in $U$ if its regular part has trivial normal bundle in $U$, and otherwise we say it is \emph{one-sided}.
	\end{definition}
	
	\begin{remark}\label{rmk:simply-connected-two-sided}
		By \cite{Samelson}, since by our definition of singular hypersurface $\Hcal^{n-2}(\overline{\Sigma}\setminus\Sigma)=0$, then, when $U$ is simply-connected, $\Sigma$ is necessarily two-sided in $U$.
		Moreover, if $M$ is orientable, then $\Sigma$ is orientable if and only if it is two-sided.
	\end{remark}
	
	\begin{definition}[Singular minimal hypersurfaces]
		Let $\Sigma$ be a singular hypersurface in $M$. If the varifold $|\Sigma|$ induced by $\Sigma$ is stationary, namely $\delta|\Sigma|(X)=0$ for all compactly supported $C^1$ vector fields $X$ on $M$ (cf. \cite[16.3]{SimonGMT}), we say $\Sigma$ is a \emph{singular minimal hypersurface}. 
	\end{definition}
	
	\begin{remark}
		By \cite[Appendix B]{FBSchoenSimon}, if $\Sigma$ is a minimal hypersurface in the classical sense, i.e. its mean curvature vanishes identically, then stationarity extends across $\sing \Sigma$, so $|\Sigma|$ is a \emph{stationary} integral varifold in $M$ and, therefore, $\Sigma$ is a singular minimal hypersurface.
	\end{remark}
	
	As a consequence of Wickramasekera's sharp strong maximum principle \cite[Theorem 3.2]{WickSingularMaxPrinc}, we have the following.
	\begin{proposition}
		Let $U\subset M$ be an open set and assume $\Sigma$ is a singular minimal hypersurface in $U$. If $\overline{\Sigma}\cap U$ is connected, then $\Sigma \cap U$ is connected.
	\end{proposition}
	
	Therefore, as in \cite[Definition 2.4]{ZhouPositiveRicci}, we can adopt the following definition.
	\begin{definition}
		We say that a singular minimal hypersurface is \emph{connected} if its regular part is connected.
	\end{definition}
	
	\subsubsection{Stability and Morse index of singular minimal hypersurfaces}
	Let $\Sigma$ be a singular minimal hypersurface in $M$ and let $U\subset M$ be open. We say $\Sigma$ is \emph{stable} in $U$ if for every smooth family of diffeomorphisms $(\phi_t)_{t\in(-1,1)}$ supported in a compact subset of $U$ and satisfying $\phi_0=\mathrm{id}$, we have
	\begin{equation}
		\frac{d^2}{dt^2}\Big|_{t=0}\Hcal^n(\phi_t(\Sigma))\geq 0.
	\end{equation}
	If $\Sigma$ is two-sided in $U$, and therefore admits a global unit normal $\nu$ in $\Sigma \cap U$, stability is equivalent to the condition $Q_\Sigma(\varphi, \varphi)\geq 0$ for all $\varphi\in C_c^\infty(\Sigma \cap U)$, where 
	\begin{equation}\label{eq:index-form}
		Q_\Sigma(\varphi, \psi)\coloneqq \int_{\Sigma}\langle\nabla_\Sigma\varphi, \nabla_\Sigma \psi\rangle_g-(|A_\Sigma|^2+\Ric_g(\nu, \nu))\varphi\psi,
	\end{equation}
	and $A_\Sigma$ denotes the second fundamental form of $\Sigma$. Notice that
	\begin{equation}
		Q_\Sigma(\varphi, \varphi)=\int_\Sigma (-L_\Sigma\varphi)\varphi,
	\end{equation} 
	where 
	\begin{equation}\label{eq:Jacobi-operator}
		L_\Sigma  \coloneqq \Delta_\Sigma +(|A_\Sigma|^2+\Ric_g(\nu, \nu))
	\end{equation}
	is the \emph{Jacobi operator} of $\Sigma$. We can also define the \emph{Morse index} of a two-sided singular minimal hypersurface as the Morse index of its regular part.
	
	\begin{definition}[Morse index]\label{def:index-two-sided}
		Let $\Sigma$ be a two-sided singular minimal hypersurface, and let $U\subset M$ be an open set. Then the \emph{Morse index}\footnote{From now on, simply \emph{index}.} of $\Sigma$ in $U$ is defined to be
		\begin{equation}
			\ind(\Sigma; U)\coloneqq \sup\Bigl\{\dim\Ucal: \text{subspaces $\Ucal\subset C^\infty_c(\Sigma \cap U)$ such that $Q_\Sigma(\varphi, \varphi)<0$  $\forall\varphi \in \Ucal\setminus\{0\}$} \Bigr\}.
		\end{equation}
		Therefore, $\Sigma$ is stable in $U$ if and only if $\ind(\Sigma;U)=0$.
	\end{definition}

	If $\Sigma$ is one-sided, assume without loss of generality it is connected\footnote{Otherwise, argue component-by-component.}, and pass to its normal double cover
	\begin{equation}\label{eq:normal-double-cover}
		\widetilde{\Sigma}
		= \bigl\{(p,v): p\in\Sigma,\ v\in N_p\Sigma,\ |v|_g=1\bigr\},
	\end{equation}
	with projection $\pi(p,v)=p$ and deck involution $\tau(p,v)=(p,-v)$. Notice that $\widetilde{\Sigma}$ admits a two-sided immersion into $M$, given by the composition of $\pi$ with the inclusion $\Sigma\hookrightarrow M$. The unit normal field $\widetilde{\nu}(p,v)=v$ along this immersion satisfies $\widetilde{\nu}\circ\tau=-\widetilde{\nu}$ and the associated Jacobi operator $L_{\widetilde{\Sigma}}$, defined as in \eqref{eq:Jacobi-operator}, preserves the space of functions that are antisymmetric under $\tau$. We can then define the  index of a one-sided singular minimal hypersurface as follows.
	
	\begin{definition}\label{def:index-one-sided}
		Let $\Sigma$ be a connected one-sided singular minimal hypersurface, and let its normal double cover $\widetilde{\Sigma}$ be defined as in \eqref{eq:normal-double-cover}. Let $U\subset M$ be an open set. Then the (Morse) index of $\Sigma$ in $U$ is defined to be
		\begin{equation}
			\ind(\Sigma; U)\coloneqq \sup\Bigl\{\dim\widetilde{\Ucal}: \text{subspaces $\widetilde{\Ucal}\subset C^\infty_{c, \mathrm{odd}}(\pi^{-1}(U))$ s.t. $Q_{\widetilde{\Sigma}}(\widetilde\varphi, \widetilde \varphi)<0$  $\forall \widetilde \varphi \in \widetilde{\Ucal}\setminus\{0\}$} \Bigr\},
		\end{equation}
		where $C^\infty_{c, \mathrm{odd}}(\pi^{-1}(U))$ denotes the space of all compactly supported smooth functions on $\pi^{-1}(U)$ which are antisymmetric under $\tau$.
		We say $\Sigma$ is stable in $U$ if $\ind(\Sigma;U)=0$.
	\end{definition}
	
	\begin{remark}
		Notice that if $\widetilde \varphi\in C^\infty_{c, \mathrm{odd}}(\pi^{-1}(U))$, then the vector field $\widetilde{X}=\widetilde \varphi \widetilde \nu$ on $\widetilde{\Sigma}$ descends to a well-defined normal vector field $X$ on $\Sigma$. Since $\Sigma$ is a smooth embedded hypersurface (recall \Cref{convention-regular-set}), $X$ extends to a compactly supported ambient vector field in $U$. Therefore, our notion of stability in \Cref{def:index-one-sided} corresponds to the variational notion of stability of $\Sigma$ with respect to \emph{ambient normal variations}, namely
		\[
		\delta^2|\Sigma|(X, X)\geq 0 \quad \text{for all compactly supported $X\in \Xfrak(U)$ such that $X|_\Sigma\in N\Sigma$}. 
		\]
        The converse follows by cutting off near $\sing\Sigma$, using its vanishing relative $2$-capacity \cite[Corollary B.6]{FBSchoenSimon}, and passing to the limit in the second-variation formula.
        On the other hand, this is in general weaker than stability of the immersion $\widetilde{\Sigma}\to M$.
	\end{remark}
	
	We end this subsection with the definition of \emph{optimally regular} (singular) minimal hypersurfaces.
	\begin{definition}[Optimally regular minimal hypersurface]\label{def:optimally-regular-MH}
		A singular minimal hypersurface $\Sigma$ in $M$ is said to be \emph{optimally regular} if the singular set $\sing \Sigma$ has Hausdorff dimension at most $n-7$.
	\end{definition}
	\begin{remark}
		By \Cref{convention-regular-set}, this means that a singular minimal hypersurface $\Sigma$ is optimally regular if $\dim_{\Hcal}(\overline{\Sigma}\setminus\Sigma)\leq n-7$.
	\end{remark}
	
	As in \cite{CLS}, we adopt the following definition.
	\begin{definition}\label{def:optimally-regular-varifold}
		For an open set $U\subset M$, we say that a varifold $V$ is \emph{optimally regular} in $U$, and write $V\in \mathscr{R}(U)$ if 
		\begin{equation}
			V\mres U=\sum_{i=1}^qm_i|\Sigma_i|,
		\end{equation}
		where each $\Sigma_i$ is an optimally regular minimal hypersurface (cf. \Cref{def:optimally-regular-MH}) in $U$, their supports are pairwise disjoint in $U$, and each $m_i$ is a positive integer.
	\end{definition}

	\subsection{Sweepouts}
	For the purposes of this paper, we shall use the following definition of a (one-parameter) \emph{sweepout}.
	\begin{restatable}[Sweepout]{definition}{sweepout}
		\label[definition]{def:sweepout}
		A \emph{sweepout} of $M$ is an $L^1$-continuous map $\Omega:[0,1]\to \Ccal(M)$ with $\Omega(0)=\emptyset$ and $\Omega(1)=M$. Let $\Pcal$ be the collection of all sweepouts.
	\end{restatable}

	\begin{remark}\label{rmk:F-cty-boundaries}
		Notice that, by definition of the flat metric \eqref{eq:flat-metric-Caccioppoli}, if $\Omega:[0,1]\to \Ccal(M)$ is an $L^1$-continuous map, then $\partial \Omega:[0,1]\to \Zcal_n(M, \Z_2)$ is $\Fcal$-continuous.
	\end{remark}
	We can now define the first min-max width of $(M, g)$.
	\begin{restatable}[Width]{definition}{width}
		\label[definition]{def:width}
		The first min-max \emph{width} of $(M, g)$ is defined to be 
		\begin{equation}
			\Wbf=\Wbf(M, g) \coloneqq \inf_{\Omega\in \Pcal}\sup_{x\in[0,1]}\Per(\Omega(x)).
		\end{equation}
	\end{restatable}
	\begin{remark}
		By \cite[Proposition 0.5]{DeLellisTasnady}, as a consequence of the isoperimetric inequality, we have $\Wbf>0$.
	\end{remark}
	
	Notice that our definitions of sweepout and width differ from the discrete definitions used in Almgren--Pitts theory (\cite[Definition 3.4]{MNRicci} and \cite[Definition 2.6]{MNRicci}, respectively).
	Nonetheless, it is not hard to see (see \Cref{ap:equality-widths} for a proof) that they lead to the same numerical value for the width, namely, if $\Wbf_{\mathrm{AP}}$ denotes the Almgren--Pitts width associated to the discrete $(1, \Mbf)$-homotopy class of mod 2 $n$-cycles corresponding to the fundamental class $[M]_2\in H_{n+1}(M;\Z_2)$, then 
	\begin{equation}\label{eq:equality-widths}
		\Wbf=\Wbf_{\mathrm{AP}}.
	\end{equation}

	\begin{definition}[Critical set]\label{def:critical-set}
		Let $\{\Omega_i\}$ be a \emph{minimising sequence of sweepouts}, meaning that $\sup_x\Per(\Omega_i(x))\to\Wbf$. We define its  \emph{critical set} to be
		\begin{equation}\label{eq:critical-set}
			\Cbf(\{\Omega_i\})\coloneqq
			\left\{V\in\Vcal_n(M):
			\begin{array}{l}
				\text{there exist } i_j\to \infty \text{ and } x_j\in[0,1]\text{ such that}\\
				|\partial\Omega_{i_j}(x_j)|\to V
				\text{ and }\Per(\Omega_{i_j}(x_j))\to\Wbf
			\end{array}
			\right\}.
		\end{equation}
	\end{definition}
	
	We can now define what it means for a stationary integral varifold $V$ to \emph{realise the first min-max width} $\Wbf$.
	
	\begin{definition}\label{def:first-width-realiser}
		A stationary integral $n$-varifold $V$ is said to \emph{realise the first min-max width} $\Wbf$ if the following conditions hold.
		\begin{enumerate}[label=\textup{(\roman*)}]
			\item $V\in\Cbf(\{\Omega_i\})$ for some minimising sequence of sweepouts $\{\Omega_i\}$ of $M$.
			\item For every $p\in M$ there is $r_p>0$ such that $V$ is $\Z_2$-almost minimising in $B_r(p)\setminus\overline{B_s(p)}$ whenever $0<s<r<r_p$, in the sense of \cite[Definitions~2.9--2.10]{MNRicci}.
		\end{enumerate}
		We shall refer to such a varifold $V$ as a \emph{first min-max varifold}. 
		If, in addition to (i), the varifold $V$ satisfies the following strengthening of condition (ii), then we say that $V$ is of \emph{boundary type}.
		
		\begin{itemize}
			\item[(ii')] For every $p\in M$ there is $r_p>0$ such that $V$ is $\Z_2$-almost minimising of \emph{boundary type} in $B_r(p)\setminus\overline{B_s(p)}$ whenever $0<s<r<r_p$, in the sense of \cite[Remark~3.10]{MNIndex1}. Explicitly, for each such annulus $A$ and each $\varepsilon>0$, there exist $\delta>0$ and $E\in\Ccal(M)$ such that
			\[
			\partial E\in\mathcal A_n(A,\varepsilon,\delta)
			\qquad\text{and}\qquad
			\Fbf(V,|\partial E|)<\varepsilon,
			\]
			where $\mathcal A_n$ is defined as in \cite[Definition~6.3]{Zhou15}, with coefficients in $\Z_2$ and $\Fbf$ is the varifold metric on $M$.
		\end{itemize}
	\end{definition}
	
	\begin{remark}\label{rmk:AP-theory}
		Almgren--Pitts theory \cite{AlmgrenNotes, Pitts} shows that there always exists a stationary integral $n$-varifold $V$ which realises the first min-max width $\Wbf(M,g)$.  By the regularity theory of \cite{Pitts, SchoenSimon} every such $V$ is optimally regular in the sense of \Cref{def:optimally-regular-varifold}. In particular, there exist optimally regular minimal hypersurfaces $\Sigma_1, \dots , \Sigma_p$ and positive integers $m_1, \dots , m_p$ such that 
		\begin{equation}
			\Wbf=m_1\Hcal^n(\Sigma_1)+\dots+m_p\Hcal^n(\Sigma_p).
		\end{equation}
		By \cite{ZhouPositiveRicci, MNIndex1}, it is always possible to ensure that the first min-max width $\Wbf$ is realised by an optimally regular varifold of \emph{boundary type}. 
	\end{remark}
	
	We shall also use the following more restrictive class of sweepouts introduced by Chodosh--Liokumovich--Spolaor in \cite{CLS}.
	
	\begin{definition}[Optimal nested volume-parametrised (ONVP) sweepouts, {\cite[Definition 1.2]{CLS}}]\label{def:ONVP-sweepout}
		A sweepout $\Omega:[0,1]\to \Ccal(M)$ is said to be 
		\begin{itemize}
			\item \emph{optimal} if $\sup_{x\in[0,1]}\Per(\Omega(x))=\Wbf$;
			\item \emph{nested} if $\Omega(x_1)\subset\Omega(x_2)$ whenever $0\leq x_1\leq x_2\leq 1$;
			\item \emph{volume-parametrised} if $\Vol(\Omega(x))=x\Vol(M, g)$ for every $x\in[0,1]$.
		\end{itemize}
	\end{definition}
	
	\begin{remark}\label{rmk:existence-ONVP}
		By \cite[Proposition 6.1]{ChaLio}, for any $\varepsilon>0$, if $\Omega$ is a sweepout, then there exists a \emph{nested} sweepout $\widetilde{\Omega}$ with the property that 
		\begin{equation}
			\sup_{x\in[0,1]}\Per(\widetilde{\Omega}(x))\leq \sup_{x\in[0,1]}\Per(\Omega(x)) + \varepsilon.
		\end{equation}
		This fact, together with compactness of nested volume-parametrised sweepouts \cite[Lemma 1.3]{CLS}, is easily seen to imply that for any closed Riemannian manifold $(M, g)$ there exists an optimal nested volume-parametrised sweepout \cite[Theorem 1.4]{CLS}. 
	\end{remark}

	We end this subsection with the interpolation result used in the deformation argument of \Cref{sec:minimisation-near-S}.
    
	\begin{lemma}[Small-volume interpolation, {\cite[Lemma 1.12]{CLS}}]\label{lem:interpolation}
		For every $\Lambda<\infty$ and $\varepsilon>0$, there is $\delta>0$ such that, whenever $E_0,E_1\in\Ccal(M)$ satisfy
		\[
		E_0\subset E_1,\quad \Per(E_i)\leq \Lambda,\quad
		\Vol(E_1\setminus E_0)<\delta,
		\]
		there is a nested $L^1$-continuous path $E:[0,1]\to\Ccal(M)$ with $E(0)=E_0$, $E(1)=E_1$, and
		\[
		E_0\subset E(s)\subset E_1,\quad
		\Per(E(s))\leq\max\{\Per(E_0),\Per(E_1)\}+\varepsilon.
		\]
	\end{lemma}
	
	\subsection{Positive Ricci metrics}
	Let $\MetRp(M)$ be the collection of smooth Riemannian metrics on $M$ with positive Ricci curvature. We shall assume throughout the paper that $\MetRp(M)\neq \emptyset$. 
	
	The first assertion of the following theorem is a consequence of \cite[Theorem~1.1]{ZhouPositiveRicci} and \cite[Theorem~1.5 and Remark~1.6]{RamirezLuna}.
	Alternatively, it follows from the Allen--Cahn min-max construction of \cite[Theorem~1.1 and Remark~1.2]{BellettiniMultiOne}, together with the equality of the Allen--Cahn and Almgren--Pitts widths in \cite[Theorems~1.1--1.2]{Dey22}.
	
	\begin{theorem}\label{thm:positive-Ricci-width}
		 Let $g\in\MetRp(M)$. There exists a connected, two-sided,
		optimally regular minimal hypersurface $\Sigma$ in $M$ such that
		\[
		\Hcal^n(\Sigma)=\Wbf(M,g),\qquad \ind(\Sigma;M)=1.
		\]
		Moreover, $|\Sigma|$ realises the first min-max width $\Wbf(M,g)$ in the sense of \Cref{def:first-width-realiser} and is of boundary type.
	\end{theorem}
	
	\begin{remark}
		The results of \cite{ZhouPositiveRicci,RamirezLuna} give the first assertion of \Cref{thm:positive-Ricci-width} with $\Wbf_{\mathrm{AP}}$ in place of $\Wbf$. The equality $\Wbf=\Wbf_{\mathrm{AP}}$ is proved in \Cref{ap:equality-widths}.
	\end{remark}
	
	\begin{remark}\label{rmk:Ricci-unstable}
		The minimisation argument in \Cref{sec:minimisation-near-S} only requires $\ind(\Sigma;M)\geq 1$, which is a direct consequence of the assumption that $g$ is a positive Ricci metric. Indeed, if $\Sigma$ were known to be smooth (i.e. $\overline{\Sigma}\setminus\Sigma=\emptyset$), this would simply follow from plugging the test function $1$ into \eqref{eq:index-form}. Under the assumption $\Hcal^{n-2}(\overline{\Sigma}\setminus \Sigma)=0$, the cutoff argument in \cite[Lemma 2.8]{ZhouPositiveRicci} produces a non-negative function $\varphi\in C^\infty_c(\Sigma)$ such that $0\leq \varphi\leq 1$ on $\Sigma$, $\varphi\equiv 1$ on a nonempty open subset of $\Sigma$, and $Q_\Sigma(\varphi, \varphi)<0$.
	\end{remark}
	
	Fix $\Sigma$ as in \Cref{thm:positive-Ricci-width}, and let $\Scal=\overline{\Sigma}\setminus\Sigma$. In the next proposition, we shall construct an ONVP sweepout (in the sense of \Cref{def:ONVP-sweepout}) through $\Sigma$.
	
	\begin{proposition}\label{prop:ONVP-Zhou-hypersurface}
		Let $\Sigma$ be fixed as above. Then $M\setminus\overline{\Sigma}$ has exactly two connected components. Let $E$ denote either of these components. Then $E$ is a set of finite perimeter satisfying
		\begin{equation}
			|\partial E|=|\Sigma|, \quad \Per(E)=\Wbf.
		\end{equation}
		Moreover, there is an ONVP sweepout $\Omega:[0,1]\to \Ccal(M)$ such that $\Omega(x_*)=E$, where $x_*\coloneqq \Vol(M)^{-1}\Vol(E)$, and, for every compact $I\Subset [0,1]\setminus \{x_*\}$,
		\begin{equation}\label{eq:away-from-max}
			\sup_{x\in I}\Per(\Omega(x))<\Wbf.
		\end{equation}
	\end{proposition}
	
	\begin{proof}
		Let us first prove that $M\setminus\overline{\Sigma}$ has exactly two connected components. Since $\Sigma$ is two-sided, we can fix a continuous choice of unit normal $\nu$ on $\Sigma$. Suppose for a contradiction $M\setminus\overline{\Sigma}$ is connected. Pick $p\in \Sigma$ and the segment $\sigma(t)=\exp_p(t\nu(p))$ for $t\in[-\varepsilon, \varepsilon]$ for small enough $\varepsilon>0$. Since $M\setminus\overline{\Sigma}$ is connected, one can join $\sigma(\varepsilon)$ to $\sigma(-\varepsilon)$ through a path lying in $M\setminus\overline{\Sigma}$, and thus obtain a loop $\gamma$ intersecting $\Sigma$ exactly once. By Bonnet--Myers, $\pi_1(M)$ is finite, so for some integer $k\geq 1$ the loop $\gamma^k$ is homotopically trivial, and therefore bounds a disc in $M$. We can perturb this disc away from $\overline{\Sigma}\setminus \Sigma$ and then make it transverse to $\Sigma$ while keeping the boundary fixed to obtain a smooth map $F:D^2\to M\setminus \Scal$ transverse to $\Sigma$ such that $F|_{\partial D^2}=\gamma^k$. 
		
		Let us count signed intersections of the parametrised curve $\gamma^k$ with $\Sigma$ in two ways. Here, signed means that we count a transverse intersection with a positive sign when the velocity has positive scalar product with $\nu$, and a negative sign when that scalar product is negative.
		First, by construction, $\gamma^k$ has signed intersection number $k\geq 1$. On the other hand, consider $F^{-1}(\Sigma)$, which is a compact one-dimensional manifold in $D^2$, so it is a finite union of diffeomorphic copies of $[0,1]$ and $S^1$.  Each copy of $[0,1]$ must join two distinct points $z_1, z_2$ on $\partial D^2$. Notice that $F|_{\partial D^2}=\gamma^k$ must intersect $\Sigma$ at $F(z_1)$ and $F(z_2)$ with opposite signs. Therefore, each copy of $[0,1]$ in $F^{-1}(\Sigma)$ contributes a net zero to the signed intersection number. Clearly, each copy of $S^1$ lies in $D^2\setminus\partial D^2$ and therefore also contributes zero to the signed intersection number. Since $F|_{\partial D^2}=\gamma^k$, this implies the signed intersection number of $\gamma^k$ with $\Sigma$ must be 0, which gives the required contradiction.
		
		This shows that $M\setminus\overline{\Sigma}$ must have more than one connected component. Now consider a small tubular neighbourhood $\Ncal$ of $\Sigma$ in $M\setminus\Scal$. Since $\Sigma$ is connected and two-sided, $\Ncal\setminus\Sigma$ has two connected components. Since each connected component of $\Ncal\setminus\Sigma$ lies in a connected component of $M\setminus\overline{\Sigma}$, and each connected component of $M\setminus\overline{\Sigma}$ must meet one connected component of $\Ncal\setminus \Sigma$, this shows that $M\setminus\overline{\Sigma}$ has exactly two connected components, each having $\overline{\Sigma}$ as its boundary.
		
		Choose either component and call it $E$. Since the topological boundary of $E$ is $\overline{\Sigma}$ and $\Hcal^n(\Scal)=0$, the set $E$ has finite perimeter and $|\partial E|=|\Sigma|$.
		Now define the signed distance function $d:M\to \R$ as follows
		\begin{equation}
			d(p)=
			\begin{cases}
				-\dist(p,\overline\Sigma),&p\in E,\\
				0,&p\in\overline\Sigma,\\
				\dist(p,\overline\Sigma),&p\in M\setminus\overline E,
			\end{cases}
		\end{equation}
		and let $E_r\coloneqq \{d<r\}$ for all $r\in \R$. The sets $E_r$ are nested and $E_0=E$. For any $D>\diam_g M$, we have that $E_{-D}=\emptyset$, $E_D=M$.
		
		Notice that $d$ is a 1-Lipschitz function, and it satisfies $|\nabla d|=1$ almost everywhere on $M\setminus\overline{\Sigma}$. Since the gradient of a Lipschitz function is 0 almost everywhere on level sets, $\Hcal^{n+1}(\{d=r\})=0$ for all $r\in \R$ (at $r=0$, this is because $\Hcal^n(\overline{\Sigma})<+\infty$), and 
		\begin{equation}\label{eq:L1-continuity}
			\one_{E_{r_j}}\to \one_{E_r}\ \  \text{in $L^1$ as $r_j\to r$.}
		\end{equation}
		
		By compactness, since $g\in \MetRp(M)$, there exists $\rho>0$ such that $\Ric_g\geq \rho g$ on $M$ and $\sqrt{\rho/n}\,\operatorname{diam}(M)<\frac{\pi}{2}$. Zhou's normal comparison estimate \cite[Corollary 3.3 and equation (3.3)]{ZhouPositiveRicci} gives
		\begin{equation}
			\Hcal^n(\{d=r\}) \leq \cos^n\bigl(\sqrt{\rho/n}\,r\bigr)\Hcal^n(\Sigma) \leq e^{-\rho r^2/2}\Wbf
		\end{equation}
		for $0<|r|\leq\operatorname{diam}(M)$, where we used $\cos t\leq e^{-t^2/2}$ for $|t|<\pi/2$.
		By \cite[Lemmas 2.1 and 3.1]{ZhouPositiveRicci}, every point of a nonzero level set of $d$ is reached by a minimising normal geodesic from the regular part $\Sigma$. Notice that the Jacobian estimate in \cite[Corollary 3.3]{ZhouPositiveRicci} and the area formula do not require ambient orientability, so the same proof applies here.
		
		By the coarea formula, $E_r=\{d<r\}$ has finite perimeter and satisfies
		\begin{equation}\label{eq:estimate-good-parameters}
			\Per(E_r)\leq e^{-\rho r^2/2}\Wbf
		\end{equation}
		for almost every $r$. For an arbitrary $r$, choose
		$r_j\to r$ such that \eqref{eq:estimate-good-parameters} holds for all $j$. By \eqref{eq:L1-continuity} and lower semicontinuity of perimeter, 
		\begin{equation}\label{eq:distance-perimeter}
			\Per(E_r) \leq \liminf_{j\to\infty}\Per(E_{r_j}) \leq e^{-\rho r^2/2}\Wbf.
		\end{equation}
		Thus the estimate holds for every $r$, and $E_r\in \Ccal(M)$ for all $r$.
		
		We shall reparametrise the family $r\mapsto E_r$ to obtain the desired ONVP sweepout. Let $a=\min_Md\in(-D, 0)$ and $b=\max_M d\in(0, D)$, so that by definition $E_a=\emptyset$ and $E_b=M$ up to a null set. The function $v:[a, b]\to [0,1]$ given by $v(r)=\Vol(M)^{-1}\Vol(E_r)$ is continuous and strictly increasing, so it is a homeomorphism, and we can define $\Omega:[0,1]\to \Ccal(M)$ by
		\begin{equation}
			\Omega(x)\coloneqq E_{v^{-1}(x)}.
		\end{equation}
		It is immediate to check that the family $\Omega$ is an ONVP sweepout and that it satisfies \eqref{eq:away-from-max} with $x_*=v(0)\in(0,1)$.
	\end{proof}
	
	\begin{remark}\label[remark]{rmk:boundary-type-distance}
		Suppose $M$ is connected and $g\in\MetRp(M)$. Every $V$ of boundary type realising the first min-max width $\Wbf$ (\Cref{def:first-width-realiser}) is the multiplicity-one varifold induced by some connected, two-sided, optimally regular minimal hypersurface. Indeed, by the regularity theory and the singular Frankel theorem \cite[Theorem~2.10]{ZhouPositiveRicci}, $V=m|\Sigma|$ for a single connected optimally regular hypersurface $\Sigma$ and a positive integer $m$. Thus $\Wbf(M,g)=\|V\|(M)=m\Hcal^n(\Sigma)$.
		
		To see why $\Sigma$ is two-sided, fix $q\in\Sigma$ and choose $0<s<r<r_q$ so that by \Cref{def:first-width-realiser}(ii') $V$ is $\Z_2$-almost minimising of boundary type in the annulus $A\coloneqq B_r(q)\setminus\overline{B_s(q)}$. Fix a regular point $p\in\Sigma\cap A$. As in \cite[Appendix]{WhiteFoliation}, a neighbourhood $U\Subset A$ of $p$ is foliated by connected minimal graphs $D_t=\{f=t\}$, with $D_0=\Sigma\cap U$. Take a small open ball $B$ centred at $p$ such that $\bar B\subset U$.
		
		Arguing as in \cite[proof of Proposition~6.5]{MNIndex1}, the replacement construction \cite[Theorem~3.11]{Pitts} gives a stationary varifold $V^*$ agreeing with $V$ outside $\bar B$ and mod 2 cycles $T_i$ locally mass-minimising in $B$ with $|T_i|\to V^*$ as varifolds on $M$. By \Cref{def:first-width-realiser}(ii'), the cycles $T_i$ can be taken to be boundaries $T_i=\partial E_i$.
		
		We claim that $V^*=V$. Indeed, $f=0$ on $\spt V^*\cap(U\setminus \bar B)$. If $f$ took a positive value on $\spt V^*\cap U$, it would attain a positive maximum $t_*$ in $\bar B$. Since $\spt V^*\cap U$ lies on one side of $D_{t_*}$ and touches it, the strong maximum principle \cite[Theorem~4(1)]{WhiteMaximum} would give $D_{t_*}\subset\spt V^*$. This is impossible since $D_{t_*}$ extends beyond $\bar B$, where $V^*=V$. Similarly, $f$ cannot take negative values. Hence $\spt V^*\cap U\subset D_0$, and constancy gives multiplicity $m$ throughout $D_0$.
		
		After passing to a subsequence, $E_i\to E$ in $L^1$ and $T_i\to T=\partial E$ in flat distance. Since the varifolds $|T_i|$ are stationary in $B$, \cite[Theorem~3.3]{WhiteFlatChains} gives $T\mres B=(m\bmod 2)\cur{\Sigma\cap B}_2$. By lower semicontinuity, $\|T\|\leq\|V\|$. Thus  $\|T\|(M\setminus \Sigma)=0$. Since $\Sigma$ is connected and $\partial T=0$, the mod~2 Constancy Theorem \cite[Theorem~2.1]{MorganConstancy} gives that $T=(m\bmod 2)\cur{\Sigma}_2$ globally.
		
		If $m$ is odd, then for every $p\in\Sigma$ and every sufficiently small $r>0$ (depending on $p$), the set $E\cap B_r(p)$ coincides, up to a null set, with one of the two connected components of $B_r(p)\setminus\Sigma$. Choosing in each such ball the unit normal pointing into $E$ therefore gives a well-defined continuous unit normal on $\Sigma$. Thus, if $\Sigma$ were one-sided, $m$ would necessarily be even, contradicting the strict inequality $\Wbf(M,g)<2\Hcal^n(\Sigma)$ in \cite[Remark~1.6 and (3.16)]{RamirezLuna} and \cite[Theorem 3.5]{KMNCatenoid}.
		
		Since $\Sigma$ is two-sided, the sublevel sets of the signed distance $d$ from $\Sigma$ sweep out $M$ as in the proof of \Cref{prop:ONVP-Zhou-hypersurface}. By \cite[Lemma~6.3]{ZhouPositiveRicci} and the same normal comparison as in \eqref{eq:distance-perimeter},
		\[
		m\Hcal^n(\Sigma)=\Wbf(M,g)\leq\sup_r\Per_g(\{d<r\})\leq\Hcal^n(\Sigma).
		\]
		Hence $m=1$ and the signed-distance sweepout is optimal.
	\end{remark}
	
	\section{Minimisation near the singular set}\label{sec:minimisation-near-S}\label{subsec:unstable-flow}
	Let $g\in\MetRp(M)$ and let $\Sigma$ be a connected, two-sided, index 1 optimally regular minimal hypersurface as in \Cref{thm:positive-Ricci-width}. Set  $\Scal\coloneqq \overline{\Sigma}\setminus\Sigma$. By \Cref{prop:ONVP-Zhou-hypersurface}, there is an ONVP sweepout $\Omega$ with $E=\Omega(x_*)$, $|\partial E|=|\Sigma|$ and $\Per(E)=\Wbf$.
	
	\begin{convention}
		For sets $A,B$ of finite perimeter and an open set $U$, we write $A\Delta B\Subset U$ if $\spt(\one_A-\one_B)\Subset U$, or equivalently if $\Vol((A\Delta B)\setminus W)=0$ for some compact $W\subset U$.
	\end{convention}
	
	In this section, we shall prove the following result.
	
	\begin{proposition}\label{prop:minimisation-near-S}
		There are an open set $U\Subset M\setminus\Scal$ and a constant $\delta>0$ such that
		\begin{equation}\label{eq:conclusion-prop-minimisation-near-S}
			\Per(F)\geq \Per(E)=\Wbf
		\end{equation}
		for all $F\in \Ccal(M)$ such that
		\begin{equation}\label{eq:condition-prop-minimisation-near-S}
			F\Delta E\Subset M\setminus \overline{U}, \quad \Vol(F\Delta E)<\delta. 
		\end{equation}
		In particular, there is an open neighbourhood $\Ocal$ of $\Scal$ such that $E$ minimises perimeter among all $F\in \Ccal(M)$ such that $F\Delta E\Subset \Ocal$.
	\end{proposition}
	
	To prove \Cref{prop:minimisation-near-S}, we shall first maximise the perimeter of each competing set along an unstable flow supported away from $\Scal$ and show that the resulting functional has a local minimum at $E$. For competitors which agree with $E$ near the support of the flow, this maximum is their perimeter, so the proposition follows. We shall then make the minimum strict modulo the flow by a small conformal change of metric, as needed to select the boundary perturbations in \Cref{sec:plateau-contact}.

	In the proof, we shall use the following inequality (see \cite[Lemma 12.22]{Maggi})
	\begin{equation}\label{eq:perimeter-union-intersection}
		\Per(A\cap B)+\Per(A\cup B)\leq \Per(A)+\Per(B)
	\end{equation}
	for $A, B\in \Ccal(M)$.

	\begin{lemma}\label{lem:constrained-min}
		There exist an open set $U\Subset M\setminus\Scal$, a constant $\varepsilon>0$, and a smooth flow $(\phi_s)_{s\in[-2\varepsilon,2\varepsilon]}$ supported in a compact subset of $U$ such that, defining $E_s\coloneqq\phi_s(E)$, the following facts hold.
		\begin{enumerate}[label=(\alph*)]
			\item The family $(E_s)_{s\in[-2\varepsilon,2\varepsilon]}$ is nested, and $s\mapsto\Per(E_s)$ is strictly concave with maximum $\Per(E)=\Wbf$ at $s=0$.
			\item The sets $E_{-\varepsilon}$ and $E_\varepsilon$ can be joined to $\emptyset$ and $M$, respectively, by $L^1$-continuous paths with maximal perimeter strictly below $\Wbf$.
		\end{enumerate}
	\end{lemma}

	\begin{proof}
		First, let $\varphi\in C^\infty_c(\Sigma)$ be the function in \Cref{rmk:Ricci-unstable}. Choose an open set $U\Subset M\setminus\Scal$ such that $\spt\varphi\Subset U$, and let $\nu$ be the unit normal of $\Sigma$ pointing towards $M\setminus E$. In normal coordinates $(y,z)$ on a tubular neighbourhood of the compact support of $\varphi$, extend $\varphi\nu$ as $X=\varphi(y)\chi(z)\partial_z$, where $\chi\geq0$ is smooth, compactly supported, and equals one near $z=0$. Extend $X$ by zero, with support compactly contained in $U$, and let $\phi_s$ be the flow generated by $X$. By \cite[Proposition 17.1]{Maggi}, $E_s\coloneqq\phi_s(E)\in\Ccal(M)$ for all sufficiently small $s$. Since $\varphi$ is non-negative, the family $(E_s)_s$ is nested. Moreover, since $\Sigma$ is minimal and $X$ is supported away from $\Scal$, the first and second variation formulae give
		\begin{equation}\label{eq:perimeter-second-order}
			\left.\frac{d}{ds}\right|_{s=0}\Per(E_s)=0,\quad
			\left.\frac{d^2}{ds^2}\right|_{s=0}\Per(E_s)=Q_\Sigma(\varphi,\varphi)<0.
		\end{equation}
		Thus we may choose $\varepsilon>0$ sufficiently small that $s\mapsto\Per(E_s)$ is strictly concave on $[-2\varepsilon,2\varepsilon]$ and attains its maximum $\Wbf$ at $s=0$.

		Minimise perimeter among all sets $G\in\Ccal(M)$ such that $E_{-\varepsilon}\subset G\subset E$. BV compactness and lower semicontinuity of perimeter (cf. \cite[Proposition 12.29]{Maggi}) give a minimiser $L$, which satisfies $\Per(L)\leq\Per(E_{-\varepsilon})<\Wbf$. Similarly, minimising among $E\subset G\subset E_\varepsilon$ gives a set $R$ with $\Per(R)<\Wbf$.

		For $s\in[-\varepsilon,0]$, the path $s\mapsto E_s\cap L$ joins $E_{-\varepsilon}$ to $L$. Since $E_{-\varepsilon}\subset E_s\cup L\subset E$, the constrained minimality of $L$ and \eqref{eq:perimeter-union-intersection} give
		\begin{equation}
			\Per(E_s\cap L)\leq\Per(E_s)+\Per(L)-\Per(E_s\cup L)\leq\Per(E_s).
		\end{equation}
		Moreover,  we notice that $E_s\cup L\to E$ in $L^1$ as $s\uparrow0$, so lower semicontinuity of perimeter and \eqref{eq:perimeter-union-intersection} give
		\begin{equation}
			\limsup_{s\uparrow0}\Per(E_s\cap L)\leq\Per(L)<\Wbf.
		\end{equation}
		Together with the strict concavity of $s\mapsto\Per(E_s)$, these estimates show that
		\begin{equation}
			\sup_{s\in[-\varepsilon,0]}\Per(E_s\cap L)<\Wbf.
		\end{equation}

		Now consider the path $x\mapsto\Omega(x)\cap L$ for $x\in[0,x_*]$, which joins $\emptyset$ to $L$. Since $L\subset\Omega(x)\cup L\subset E$, constrained minimality and \eqref{eq:perimeter-union-intersection} imply
		\begin{equation}
			\Per(\Omega(x)\cap L)\leq\Per(\Omega(x))+\Per(L)-\Per(\Omega(x)\cup L)\leq\Per(\Omega(x)).
		\end{equation}
		Similarly, as $x\uparrow x_*$, we have $\Omega(x)\cup L\to E$ in $L^1$, so together with \eqref{eq:perimeter-union-intersection} we get
		\begin{equation}
			\limsup_{x\uparrow x_*}\Per(\Omega(x)\cap L)\leq\Per(L)<\Wbf.
		\end{equation}
		Combining these estimates with \eqref{eq:away-from-max}, we obtain
		\begin{equation}
			\sup_{x\in[0,x_*]}\Per(\Omega(x)\cap L)<\Wbf.
		\end{equation}
		Thus, following $x\mapsto\Omega(x)\cap L$ and then traversing $s\mapsto E_s\cap L$ backwards joins $\emptyset$ to $E_{-\varepsilon}$ with maximal perimeter strictly below $\Wbf$.

		For $s\in[0,\varepsilon]$ and $x\in[x_*,1]$, the paths $s\mapsto E_s\cup R$ and $x\mapsto\Omega(x)\cup R$ join $R$ to $E_\varepsilon$ and $R$ to $M$, respectively. Since $E\subset E_s\cap R\subset R$ and $E\subset\Omega(x)\cap R\subset R$, the same argument, using the constrained minimality of $R$, gives
		\begin{equation}
			\sup_{s\in[0,\varepsilon]}\Per(E_s\cup R)<\Wbf,\quad
			\sup_{x\in[x_*,1]}\Per(\Omega(x)\cup R)<\Wbf.
		\end{equation}
		Traversing the first path backwards and then following the second gives the required connection from $E_\varepsilon$ to $M$. All these paths are $L^1$-continuous because the flow and the sweepout $\Omega$ are $L^1$-continuous, and intersection or union with a fixed set preserves this continuity.
	\end{proof}

	Fix the flow and the constant $\varepsilon$ given by \Cref{lem:constrained-min}. For a smooth metric $k$ and $F\in\Ccal(M)$, define
	\begin{equation}\label{eq:flow-functional}
		\Gcal_k(F)\coloneqq\max_{|s|\leq\varepsilon}\Per_k(\phi_s(F)).
	\end{equation}
	By the area formula, $\Per_k(\phi_s(F))$ is the integral of the tangential Jacobian of $\phi_s$ over the (reduced) boundary of $F$, and hence the map $s\mapsto\Per_k(\phi_s(F))$ is continuous. Thus, the maximum in \eqref{eq:flow-functional} is attained.

	\begin{lemma}\label{lem:flow-minimum}
		There exists $r>0$ such that
		\begin{equation}\label{eq:flow-minimum}
			\Gcal_g(F)\geq\Gcal_g(E)=\Wbf \quad\text{ for all } F\in\Ccal(M) \mbox{ such that }\, \Fcal(F,E)<r.
		\end{equation}
	\end{lemma}

	\begin{proof}
		We first record a consequence of \Cref{lem:interpolation}. If $F_j\to F$ in $L^1$ and $\Per(F_j)\to\Per(F)$, then $F_j$ can be joined to $F$ by $L^1$-continuous paths whose maximal perimeters tend to $\Per(F)$. Indeed, \eqref{eq:perimeter-union-intersection} and lower semicontinuity imply
		\begin{equation}
			\Per(F_j\cap F),\ \Per(F_j\cup F)\to\Per(F).
		\end{equation}
		Since $\Vol(F_j\Delta F)\to0$ and these perimeters are bounded, we may apply \Cref{lem:interpolation} to the nested pairs $F_j\cap F\subset F_j$ and $F_j\cap F\subset F$, choosing errors tending to zero. Concatenating the resulting paths proves the claim.

		Suppose now that \eqref{eq:flow-minimum} fails. There are sets $F_j\to E$ in $L^1$ with $\Gcal_g(F_j)<\Wbf$. Since
		\begin{equation}
			\Per(F_j)\leq\Gcal_g(F_j)<\Per(E),
		\end{equation}
		lower semicontinuity gives $\Per(F_j)\to\Per(E)$, so $F_j\to E$ \emph{strictly}\footnote{Recall that a sequence $(u_j)\subset \BV(M)$ converges strictly to $u\in\BV(M)$ if $u_j \to u$ in $L^1(M)$ and $|Du_j|(M)\to |Du|(M)$. Here $u_j=\one_{F_j}$ and $u=\one_E$.} in $\BV$. 
		By Reshetnyak's continuity theorem \cite[Theorem 2.39]{AFP} and the tangential Jacobian formula, we also have $\phi_{\pm\varepsilon}(F_j)\to E_{\pm\varepsilon}$ strictly in $\BV$. Since $\Per(E_{\pm\varepsilon})<\Wbf$, the preceding interpolation argument joins $\phi_{-\varepsilon}(F_j)$ to $E_{-\varepsilon}$ and $\phi_\varepsilon(F_j)$ to $E_\varepsilon$ by paths with maximal perimeter strictly below $\Wbf$, for all sufficiently large $j$. We concatenate these paths with $s\mapsto\phi_s(F_j)$ and use the paths from $\emptyset$ to $E_{-\varepsilon}$ and from $E_\varepsilon$ to $M$ given in \Cref{lem:constrained-min}. The resulting family is a sweepout in the sense of \Cref{def:sweepout} with maximal perimeter strictly below $\Wbf$, contradicting \Cref{def:width}.
	\end{proof}

	\begin{proof}[Proof of \Cref{prop:minimisation-near-S}]
		Let $U$ be as in \Cref{lem:constrained-min}, and choose $\delta=r$, where $r$ is given by \Cref{lem:flow-minimum}. If $F$ satisfies \eqref{eq:condition-prop-minimisation-near-S}, then $F$ agrees with $E$ near $\overline U$, whereas the flow is supported in a compact subset of $U$. Therefore, locality of the perimeter measure gives
		\begin{equation}
			\Per(\phi_s(F))=\Per(F)+\Per(E_s)-\Wbf\quad\text{for all }|s|\leq\varepsilon.
		\end{equation}
		Taking the maximum over $s$ yields $\Gcal_g(F)=\Per(F)$. Since $\Fcal(F,E)=\Vol(F\Delta E)<r$, \Cref{lem:flow-minimum} gives \eqref{eq:conclusion-prop-minimisation-near-S}.

		For the second claim, choose an open neighbourhood $\Ocal$ of $\Scal$ with $\overline\Ocal\subset M\setminus\overline U$ and $\Vol(\Ocal)<\delta$. Whenever $F\in\Ccal(M)$ satisfies $F\Delta E\Subset\Ocal$, it also satisfies \eqref{eq:condition-prop-minimisation-near-S}, proving the last assertion.
	\end{proof}
	
	\begin{proof}[Proof of the last assertion of
		\Cref{thm:positive-Ricci-width}]
		The optimal sweepout of \Cref{prop:ONVP-Zhou-hypersurface} gives \Cref{def:first-width-realiser}(i). By \Cref{prop:minimisation-near-S}, $E$ minimises perimeter against changes compactly supported in a neighbourhood of $\Scal$. The same holds locally about each $p\in\Sigma$. Indeed, as in \Cref{rmk:boundary-type-distance}, a neighbourhood of $p$ admits a foliation by minimal graphs with $\Sigma$ as the central leaf. The unit normal to the leaves is divergence-free, so the claim follows from the divergence theorem.
		
		Thus, every $p\in M$ has a small geodesic ball $B$ centred at $p$ in which $E$ minimises perimeter. If $T$ is a mod~$2$ integral $n$-cycle with $\spt(T-\partial E)\Subset B$, then taking the cone over $T-\partial E$ with vertex $p$ gives a set of finite perimeter $F\Subset B$ such that $\partial F=T-\partial E$. Hence $T=\partial(E\Delta F)$, and the perimeter-minimising property of $E$ gives
		\[
		\Mbf(T)=\Per(E\Delta F)\geq\Per(E)=\Mbf(\partial E).
		\]
		Thus, $\partial E$ is mass-minimising against changes compactly supported in $B$. In particular, for every annulus $A$ centred at $p$ and compactly contained in $B$, we have $\partial E\in\mathcal A_n(A,\varepsilon,\delta)$ for every $\varepsilon,\delta>0$. Since $|\partial E|=|\Sigma|$, this proves \Cref{def:first-width-realiser}(ii').
	\end{proof}

	Finally, a small conformal change of metric gives the following strict minimising property.

	\begin{lemma}\label{lem:flow-isolation}
		Every $C^\infty$ neighbourhood of $g$ contains a conformal metric $\widehat g\in\MetRp(M)$ which agrees with $g$ to all orders on $\overline\Sigma$, satisfies $\widehat g>g$ on $M\setminus\overline\Sigma$, and has the following property. There exists $\rho>0$ such that if $F\in\Ccal(M)$ satisfies $\Fcal(F,E)<\rho$ then
		\begin{equation}\label{eq:flow-isolation}
			\Gcal_{\widehat g}(F)\geq\Wbf=\Per_{\widehat g}(E),
		\end{equation}
		and equality implies $F=\phi_s(E)$ for some $|s|\leq\varepsilon$. Moreover, $s\mapsto\Per_{\widehat g}(E_s)$ is strictly concave on $[-2\varepsilon,2\varepsilon]$.\footnote{Note that here $\Wbf=\Wbf(M,g)$ is the width of the original metric.}
	\end{lemma}

	\begin{proof}
		Fix a $C^\infty$ neighbourhood of $g$ and choose a non-negative smooth function $\psi$ which is positive on $M\setminus\overline\Sigma$ and vanishes to all orders on $\overline\Sigma$. Such a function can be obtained by summing non-negative bump functions supported in $M\setminus\overline\Sigma$, with coefficients decreasing sufficiently rapidly. Set
		\[
			\widehat g=e^{2a\psi}g
		\]
		for $a>0$ sufficiently small. Since $\widehat g\to g$ smoothly as $a\to0$, we may choose $a$ so that $\widehat g$ lies in the chosen $C^\infty$ neighbourhood, has positive Ricci curvature, and $s\mapsto\Per_{\widehat g}(E_s)$ remains strictly concave on $[-2\varepsilon,2\varepsilon]$. Moreover, $\widehat g$ agrees with $g$ to all orders on $\overline\Sigma$, so $\Sigma$ remains minimal and its area is unchanged. Thus $s=0$ is the maximum point of $s\mapsto\Per_{\widehat g}(E_s)$, and hence
		\[
			\Gcal_{\widehat g}(E)=\Per_{\widehat g}(E)=\Wbf.
		\]
        By direct computation, for any finite-perimeter set $A$, we have
        \begin{equation}\label{eq:perimeter-conformal}
            \Per_{\widehat g}(A)=\int_{\partial^*A}e^{na\psi}\,d\Hcal_g^n\geq\Per_g(A),
        \end{equation}
        so \Cref{lem:flow-minimum} gives
		\[
			\Gcal_{\widehat g}(F)\geq\Gcal_g(F)\geq\Wbf
		\]
		whenever $\Fcal(F,E)<r$.

		Suppose equality holds, and choose $s\in[-\varepsilon,\varepsilon]$ maximising $\Per_g(\phi_s(F))$. Then
		\[
			\Wbf\leq\Per_g(\phi_s(F))\leq\Per_{\widehat g}(\phi_s(F))\leq\Gcal_{\widehat g}(F)=\Wbf.
		\]
		Equality in \eqref{eq:perimeter-conformal} implies that the perimeter measure of $\phi_s(F)$ is supported on $\overline\Sigma$, as $\psi>0$ on $M\setminus\overline\Sigma$. Consequently, $\one_{\phi_s(F)}$ is constant on each of the two components of $M\setminus\overline\Sigma$. Since $\overline\Sigma$ has zero ambient volume, $\phi_s(F)$ agrees, up to a null set, with one of $E$, $M\setminus E$, $\emptyset$, or $M$. The equality $\Per_g(\phi_s(F))=\Wbf>0$ excludes the last two possibilities.

		For every $|t|\leq\varepsilon$, nestedness implies that $\phi_t(E)$ either contains $E$ or is contained in $E$. Since $E$ and $M\setminus E$ both have positive volume, it follows that $\phi_t(E)\neq M\setminus E$, and therefore $\phi_t(M\setminus E)\neq E$. The map $t\mapsto\phi_t(M\setminus E)$ is continuous in $L^1$, so compactness of $[-\varepsilon,\varepsilon]$ gives
		\begin{equation}
			\min_{|t|\leq\varepsilon}\Fcal\bigl(E,\phi_t(M\setminus E)\bigr)>0.
		\end{equation}
		Choose $\rho<r$ smaller than this minimum. If $\Fcal(F,E)<\rho$, then $\phi_s(F)=M\setminus E$ would imply $F=\phi_{-s}(M\setminus E)$, contradicting the choice of $\rho$. Hence $\phi_s(F)=E$, which proves $F=\phi_{-s}(E)$.
	\end{proof}

	\section{Producing an area-minimising current}\label{sec:Plateau}
	Let $\pi:\widetilde M \to M$ be the identity if $M$ is orientable, and the connected orientation double cover of $M$ otherwise. Let $q\in \{1,2\}$ be the degree of the covering $\pi$, and endow $\widetilde{M}$ with the metric $\widetilde g\coloneqq \pi^*g$. In the case $q=2$, let $\tau:\widetilde{M}\to \widetilde{M}$ be the nontrivial deck transformation of this covering. Throughout the paper, all assertions involving $\tau$ and  requirements of equivariance under $\tau$ are entirely trivial in the case $q=1$ and only have nontrivial content in the case $q=2$. Now let 
	\begin{equation}\label{eq:lifted-quantities}
		\widetilde{E}\coloneqq \pi^{-1}E, \quad \widetilde{\Sigma}\coloneqq \pi^{-1}\Sigma, \quad \widetilde{\Scal}=\pi^{-1}\Scal. 
	\end{equation}
	Finally, let $C=\partial \cur{\widetilde{E}}$, where $\cur{\widetilde{E}}\in \Ibf_{n+1}(\widetilde{M})$ denotes the multiplicity-one integral $(n+1)$-current induced by $\widetilde{E}\in\Ccal(\widetilde{M})$. Notice that $\spt C=\widetilde{\Sigma}\cup\widetilde{\Scal}$ and $\Mbf(C)=q\Wbf$. When $q=2$, the deck transformation $\tau$ reverses the orientation of $\widetilde M$ and preserves $\widetilde E$ as a set. Consequently,
	\begin{equation}
		\tau_\#\cur{\widetilde{E}}=-\cur{\widetilde{E}}, \quad \tau_\#C=-C.
	\end{equation}
	
	\begin{lemma}\label{lem:min-currents}
		Let $\Ocal\Subset M\setminus \overline{U}$ be open with $\Vol(\Ocal)<\delta$. Whenever $\widetilde{F}\in\Ccal(\widetilde{M})$ and $\widetilde{F}\Delta\widetilde{E}\Subset \pi^{-1}\Ocal$, then 
		\[
			\Per(\widetilde{F})\geq \Per(\widetilde{E}).
		\]
		Moreover, if $Q\in \Ibf_{n+1}(\widetilde{M})$ and $\spt Q\Subset \pi^{-1}\Ocal$, then
		\begin{equation}\label{eq:min-fillings}
			\Mbf(C)\leq \Mbf(C+\partial Q).
		\end{equation}
	\end{lemma}
	
	\begin{proof}
		For $q=1$, the first claim follows from \Cref{prop:minimisation-near-S}. Suppose $q=2$. Let $\widetilde{F}\in\Ccal(\widetilde{M})$ be such that $\widetilde{F}\Delta\widetilde{E}\Subset \pi^{-1}\Ocal$. Consider $\widetilde{F}_-=\widetilde{F}\cap \tau\widetilde{F}$ and $\widetilde{F}_+=\widetilde{F}\cup\tau\widetilde{F}$, which descend to competitors $F_-, F_+\subset M$ for $E$. Notice that $F_\pm\Delta E\Subset \Ocal$, so by \Cref{prop:minimisation-near-S} and \eqref{eq:perimeter-union-intersection} we have
		\begin{equation}\label{eq:perim-minimality-tilde-E}
			2\Per(\widetilde{E})\leq \Per(\widetilde{F}_-)+\Per(\widetilde{F}_+)\leq \Per(\widetilde{F})+\Per(\tau\widetilde{F})=2\Per(\widetilde F).
		\end{equation}
		
		
		For the final claim, let $Q\in \Ibf_{n+1}(\widetilde{M})$ such that $\spt Q\Subset \pi^{-1}\Ocal$. By \cite[26.28]{SimonGMT}, $Q$ can be identified with $\theta \in \BV(\widetilde{M};\Z)$. Now let $u=\one_{\widetilde{E}}+\theta\in \BV(\widetilde{M};\Z)$ and let $h(t)=\min\{1, \max\{0, t\}\}$ for $t\in \R$. Then $h\circ u\in \BV(\widetilde{M};\{0,1\})$, so that $h\circ u=\one_{\widetilde F}$ for some $\widetilde F\in \Ccal(\widetilde{M})$. The sets $\widetilde F$ and $\widetilde E$ agree outside $\spt Q$, and $h$ is $1$-Lipschitz. Thus,
		\begin{equation}
			|D\one_{\widetilde{F}}|=|D(h\circ u)|\leq \Lip(h)|Du|=|Du|.
		\end{equation}
		Finally, by the previous claim, we have
		\begin{equation}
			\Mbf(C)=\Per(\widetilde{E})\leq \Per(\widetilde{F})=|D\one_{\widetilde{F}}|(\widetilde M)\leq |Du|(\widetilde M)=|D\one_{\widetilde{E}}+D\theta|(\widetilde M)=\Mbf(C+\partial Q)
		\end{equation}
		as required.
	\end{proof}
	
	\begin{proposition}\label{prop:unique-minimiser}
		There exists an open set $D$ with smooth boundary, invariant under $\tau$ when $q=2$, such that $\widetilde{\Scal}\Subset D\Subset \widetilde{M}\setminus \pi^{-1}\overline{U}$ and 
		\begin{equation}
			T\coloneqq C\mres D\in \Ibf_n(\widetilde M)
		\end{equation}
		is the unique area-minimiser among all integral currents $T'\in \Ibf_n(\widetilde{M})$ with $\partial T'=\partial T$. The boundary $\partial T$ is the multiplicity-one integral current induced by the smooth oriented submanifold $\Gamma=\widetilde{\Sigma}\cap \partial D$, $T$ has multiplicity one near $\Gamma$, and $\spt T$ and $\partial D$ meet smoothly and transversely along $\Gamma$. Finally, $\sing C\subset\spt T\setminus\Gamma$. When \(q=2\), we also have \(\tau_\#T=-T\).
	\end{proposition}
	
	\begin{proof}
		First, choose $\tau$-invariant open sets $\Ocal', \Ocal$ with smooth boundary such that 
		\begin{equation}
			\widetilde{\Scal}\Subset \Ocal'\Subset \Ocal\Subset \widetilde{M}\setminus\pi^{-1}(\overline{U}), \quad \Vol(\Ocal)<\delta,
		\end{equation}
		and $\widetilde{M}\setminus \overline{\Ocal'}$ is connected. This is possible because $\widetilde{M}\setminus \widetilde{\Scal}$ is path-connected, since $\dim_{\Hcal}(\Scal)\leq n-7$ (notice that $\Hcal^{n-1}(\Scal)=0$ would be enough here).
		
		Since $\pi(\Ocal)$ has volume less than $\delta$, \Cref{lem:min-currents} applies. Also, notice that Bonnet--Myers and Poincar\'e duality give
		\begin{equation}\label{eq:Poincare-duality}
			H_n(\widetilde{M};\Z)\cong H^1(\widetilde{M};\Z)=0.
		\end{equation}
		
		Now fix an invariant open neighbourhood $W$ of $\widetilde{\Scal}$ with compact closure contained in $\Ocal'$. By monotonicity, there exists a constant $c_0>0$ such that any minimising integral current $Q$ with $\spt \partial Q\subset\overline W$ and $\spt Q\cap (\widetilde{M}\setminus \Ocal')\neq\emptyset$ has mass at least $c_0$. Since $\|C\|(\widetilde{\Scal})=0$, we can choose an invariant open set $D$ with smooth boundary such that $\widetilde{\Scal}\Subset D\Subset W$ and $0<\|C\|(D)<c_0$ with $\partial D$ transverse to $\widetilde{\Sigma}$. This can be done, for example, by choosing an invariant smooth function $f:\widetilde{M}\to[0,1]$, equal to $1$ on a neighbourhood of $\widetilde{\Scal}$, with $\spt f\Subset W$ and $\|C\|(\spt f)<c_0$; by Sard's Theorem, we can choose $t\in(0,1)$ which is a regular value for both $f$ and $f|_{\widetilde{\Sigma}}$, and set $D=\{f>t\}$.
		
		This gives $T\in \Ibf_n(\widetilde{M})$ with smooth boundary $\Gamma=\widetilde{\Sigma}\cap \partial D$. By construction, $T$ has multiplicity one near $\Gamma$, and $\spt T$ and $\partial D$ meet smoothly and transversely along $\Gamma$. 
		
		Finally, we need to prove $T$ minimises mass among all integral currents with the same boundary. Let $Z\in \Ibf_n(\widetilde{M})$ satisfy $\partial Z=\partial T$ and
		\begin{equation}\label{eq:def-Z}
			\Mbf(Z)=\inf\{\Mbf(T'): T'\in \Ibf_n(\widetilde{M}), \partial T'=\partial T\}.
		\end{equation}
		Notice that such a $Z$ exists by the Compactness Theorem for integral currents \cite[32.2]{SimonGMT}. Since $\Mbf(Z)\leq \Mbf(T)=\|C\|(D)<c_0$, we have $\spt Z\Subset \Ocal'$. By \eqref{eq:Poincare-duality}, there exists $Q_0\in \Ibf_{n+1}(\widetilde{M})$ such that $Z-T=\partial Q_0$. Since $\partial Q_0$ vanishes outside $\overline{\Ocal'}$ and $\widetilde M\setminus\overline{\Ocal'}$ is connected, the Constancy Theorem gives $Q_0=m\cur{\widetilde{M}}$ there. Replacing $Q_0$ by $Q_0-m\cur{\widetilde{M}}$, we obtain a filling $Q$ supported in $\overline{\Ocal'}\Subset \Ocal$.
		
		Therefore, by definition of $T$ and \eqref{eq:min-fillings}, we have
		\begin{equation}\label{eq:T-minimising}
			\Mbf(C-T)+ \Mbf(T)=\Mbf(C)\leq \Mbf(C+\partial Q)=\Mbf(C-T+Z)\leq \Mbf(C-T)+\Mbf(Z),
		\end{equation}
		which implies $\Mbf(T)\leq \Mbf(Z)$. Hence $T$ is a minimiser. To prove uniqueness we follow the argument of \cite[Lemma A.3]{CMS1}. Let $C'=C+\partial Q=C-T+Z$. By \eqref{eq:T-minimising}, $\Mbf(C')=\Mbf(C)$. For every $Q'\in \Ibf_{n+1}(\widetilde{M})$ with $\spt Q'\Subset \Ocal$, by \Cref{lem:min-currents}, we have
		\begin{equation}\label{eq:C'-minimising}
			\Mbf(C')=\Mbf(C)\leq \Mbf(C+\partial(Q+Q'))=\Mbf(C'+\partial Q').
		\end{equation}
		Every cycle supported in a small enough ball in $\Ocal$ bounds an integral current in that ball by the cone construction in \cite[p. 141]{SimonGMT}. Therefore, \eqref{eq:C'-minimising} implies that $C'$ is locally area-minimising in $\Ocal$. Notice that $C'=C$ on $\widetilde{M}\setminus \overline{\Ocal'}$, where $C$ is smooth. Since $\partial C'=\partial C=0$, interior regularity for locally area-minimising codimension-one currents gives $\dim_{\Hcal}(\sing C')\leq n-7$.
		
		Let $\hat \Sigma$ be a connected component of $\widetilde{\Sigma}$. Since $\pi|_{\widetilde\Sigma}$ is a covering and $\Sigma$ is connected, $\pi(\hat\Sigma)=\Sigma$. Therefore, $\hat\Sigma \cap \pi^{-1}U\neq \emptyset$.
		The set $\hat\Sigma\setminus \sing C'$ is connected by the dimension bound on $\sing C'$. Following \cite[Proof of Proposition 6.1]{WickSingularMaxPrinc}, let 
		\begin{equation}
			Y \coloneqq \{p\in \hat\Sigma \setminus \sing C': C'\mres B_r(p) = C\mres B_r(p)\text{ for some $r>0$}\}.
		\end{equation}
		The set $Y$ contains $\hat\Sigma\cap\pi^{-1}U$ and is open in $\hat\Sigma\setminus\sing C'$. Let us now show that $Y$ is closed in $\hat\Sigma \setminus \sing C'$. Let $p_j\in Y$ such that $p_j\to p\in \hat\Sigma \setminus \sing C'$. Since $\spt C'$ is closed, $p\in \spt C'$. Also, $p\in \hat\Sigma\subset\reg C$. The graphical unique-continuation argument in \cite[Proof of Proposition 6.1]{WickSingularMaxPrinc} shows that the supports of $C$ and $C'$ coincide in a neighbourhood of $p$. By the Constancy Theorem \cite[26.27]{SimonGMT} and the definition of $Y$, $C'=C$ near $p$, showing $p\in Y$. Therefore, by connectedness of $\hat\Sigma\setminus \sing C'$, we conclude that $Y=\hat\Sigma\setminus \sing C'$.
		
		Applying this argument to every connected component $\hat \Sigma$ of $\widetilde{\Sigma}$ gives equality near every point of $\widetilde\Sigma\setminus\operatorname{sing}C'$. The omitted set has zero $\|C\|$-measure, so $\|C'\|\geq \|C\|$. Since $\Mbf(C')=\Mbf(C)$, then $\|C'\|= \|C\|$, so that $C'=C$ and therefore $Z=T$, concluding the proof of uniqueness.
		The remaining assertions follow directly from the construction.
	\end{proof}
	
	\section{Minimisers for perturbed boundaries}
	By \Cref{prop:unique-minimiser}, $T=C\mres D$ is uniquely area-minimising for its boundary $\partial T=\cur{\Gamma}$. We now use the assumption that \Cref{conj:plateau-equivariant} holds to approximate $T$ by smooth minimisers. In the non-orientable case, we shall choose the smooth minimisers to be $\tau$-equivariant.
	
%
	
	The following lemma and its proof are inspired by \cite[Theorem 1]{Lawson}, where the proof is credited to W. Fleming, based on an idea of K. Krickeberg.
	
	\begin{lemma}\label{lem:equivariant-minimiser}
		Let $(N^{n+1},\mathrm g)$ be a smooth closed oriented Riemannian manifold with a free orientation-reversing isometric involution $\tau$. Suppose $S\in \Ibf_n(N)$ satisfies $\tau_\#S=-S$ and $\spt \partial S$ is a smooth $(n-1)$-submanifold. Assume there exists an area-minimising integral $n$-current $Z$ with $\partial Z = \partial S$ and $Z-S=\partial Q$ for an integral $(n+1)$-current $Q$. Then there is an area-minimiser $Z'\in \Ibf_n(N)$ with $\partial Z' = \partial S$ and  $\tau_\#Z'=-Z'$ (i.e. $Z'$ is $\tau$-equivariant).
		
	\end{lemma}
	
	\begin{proof}
		Let $Z$ be as in the statement, so that $\partial Z=\partial S$ and $Z=S+\partial Q$ for some $Q\in \Ibf_{n+1}(N)$. As in the proof of \Cref{lem:min-currents}, by \cite[26.28]{SimonGMT}, $Q$ can be identified with $\theta \in \BV(N;\Z)$. Let us slightly abuse notation and write $Q=\cur{\theta}$ so that $Z=S+\partial \cur{\theta}$. Notice that $-\tau_\# Z=S+\partial \cur{\theta\circ\tau}$ and $\Mbf(-\tau_\#Z)=\Mbf(Z)$. Now let $\theta_-\coloneqq \min\{\theta, \theta\circ \tau\}$, $\theta_+\coloneqq \max\{\theta, \theta\circ\tau\}$, and $Z_\pm\coloneqq S+\partial\cur{\theta_\pm}$. Notice that $\partial Z_\pm=\partial S$.
		
		Now let $B$ be a small ball centred at a point away from $\spt \partial S$. Notice that $S$ has no boundary in $B$. By \cite[Corollary~29.3]{SimonGMT} and \cite[26.28]{SimonGMT}, after shrinking $B$, we may write $S=\partial \cur{v}$ in $B$ for some $v\in \BV(B;\Z)$. Thus in $B$, we have $Z+(-\tau_\#Z)=\partial \cur{v+\theta}+\partial\cur{v+\theta\circ\tau}$, and $Z_-+Z_+=\partial \cur{v+\theta_-}+\partial\cur{v+\theta_+}=\partial\cur{\min\{v+\theta, v+\theta\circ \tau\}}+\partial \cur{\max\{v+\theta, v+\theta\circ \tau\}}$.
		Hence, for every open $W\subset B$,
		\begin{equation}
			\begin{split}
				\|Z_-\|(W)+\|Z_+\|(W) &= |D\min\{v+\theta, v+\theta\circ \tau\}|(W)+|D\max\{v+\theta, v+\theta\circ \tau\}|(W)\\
				&\leq |D(v+\theta)|(W)+|D(v+\theta\circ\tau)|(W)\\
				&=\|Z\|(W)+\|-\tau_\#Z\|(W), 
			\end{split}
		\end{equation}
		using the property $|D\min\{a,b\}|+|D\max\{a,b\}|\leq |Da|+|Db|$ for functions $a, b$ of bounded variation \cite[Lemma 2.1]{Gorny}.
		Therefore,
		\begin{equation}\label{eq:min-equivariant}
			\|Z_-\|+\|Z_+\|\leq \|Z\|+\|-\tau_\#Z\|\quad \text{on $B$}.
		\end{equation}
		Since all four mass measures vanish on the smooth $(n-1)$-dimensional submanifold $\spt\partial S$, \eqref{eq:min-equivariant} extends across $\spt \partial S$ to $\Mbf(Z_-)+\Mbf(Z_+)\leq 2 \Mbf(Z)$. The reverse inequality holds since $Z$ is a minimiser. Therefore $\Mbf(Z_-)=\Mbf(Z_+)=\Mbf(Z)$, and each of $Z_\pm$ is a minimiser. Since by definition $\tau_\#Z_\pm=-Z_\pm$, this concludes the proof.
	\end{proof}
	
	In our application, we take $N=\widetilde{M}$ and $\mathrm{g}=\tilde{g}$. Notice that, by \eqref{eq:Poincare-duality}, we have $H_n(\widetilde M;\Z)=0$. Hence, whenever $S,Z\in\Ibf_n(\widetilde M)$ satisfy $\partial Z=\partial S$, the integral cycle $Z-S$ bounds an integral $(n+1)$-current, and, when $q=2$, we can apply \Cref{lem:equivariant-minimiser} provided $\spt\partial S$ is smooth and $\tau_\#S=-S$.
	
	\begin{proposition}\label{prop:smooth-approximations}
		Let $n+1\geq8$ and assume \Cref{conj:plateau-equivariant} holds in (ambient)
		dimension $n+1$. There is a sequence $\{T_j\}\subset \Ibf_n(\widetilde{M})$ of multiplicity-one area-minimisers with the following properties:
		\begin{enumerate}[label=(\roman*)]
			\item $\spt T_j$ is a compact smooth embedded hypersurface in $\widetilde{M}$ with boundary $\Gamma_j$;
			\item $\partial T_j=\cur{\Gamma_j}$ where $\Gamma_j\subset \widetilde{M}$ is a smooth closed $(n-1)$-dimensional submanifold and $\Gamma_j \to \Gamma$ smoothly;
			\item $T_j \to T$ in flat distance and $\Mbf(T_j)\to \Mbf(T)$, $\spt T_j \to \spt T$ in Hausdorff distance, and the convergence is smooth and graphical with multiplicity one on compact subsets of $\reg T\setminus\spt \partial T$.
		\end{enumerate}
		Moreover, if $q=2$, then $\tau_\#T_j = -T_j$ for all $j$.
	\end{proposition}
	
	\begin{proof}
		By assumption, \Cref{conj:plateau-equivariant} holds, so we have boundaries $\Gamma_j=\Psi_j(\Gamma)$, where $\Psi_j\to\mathrm{id}$ smoothly and $\Psi_j$ commutes with $\tau$ when $q=2$, such that every area-minimiser for $\cur{\Gamma_j}$ is smooth, embedded, and has multiplicity one.
		
		Set $S_j=(\Psi_j)_\#T$, so that $\partial S_j=\cur{\Gamma_j}$, and choose an area-minimiser $Z_j$ for this boundary. When $q=1$, set $T_j\coloneqq Z_j$. When $q=2$, notice that
		\[
		\tau_\#S_j=(\Psi_j)_\#(\tau_\#T)=-S_j.
		\]
		Since $Z_j-S_j$ is an integral cycle and $H_n(\widetilde M;\mathbb Z)=0$ by
		\eqref{eq:Poincare-duality}, then $Z_j-S_j=\partial Q_j$ for an integral $(n+1)$-current $Q_j$. Thus, \Cref{lem:equivariant-minimiser} gives a $\tau$-equivariant area-minimiser $T_j$ for $\cur{\Gamma_j}$. Since we are assuming \Cref{conj:plateau-equivariant} holds, $T_j$ is multiplicity one and is supported on a smooth, embedded hypersurface with boundary $\Gamma_j$. This proves~(i), (ii), and the equivariance assertion.
		
		Since $S_j$ is an admissible competitor and $\Psi_j$ converges smoothly to the identity,
		\[
		\limsup_{j\to\infty}\Mbf(T_j)\leq \lim_{j\to\infty}\Mbf(S_j) = \Mbf(T).
		\]
		The boundary masses are also uniformly bounded because $\Gamma_j\to\Gamma$ smoothly. By the Compactness Theorem for integral currents \cite[Theorems~27.3 and~31.2]{SimonGMT}, every subsequence of $\{T_j\}$ has an $\Fcal$-converging subsequence. If $T_{j_k}\to R$ is such a subsequence, then $\partial R=\cur{\Gamma}$, and minimality of $T$ and lower
		semicontinuity of mass give
		\[
		\Mbf(T) \leq \Mbf(R) \leq \liminf_{k\to\infty}\Mbf(T_{j_k}) \leq \Mbf(T).
		\]
		Thus $R$ minimises mass over all integral currents with boundary $\cur{\Gamma}$, and, by the uniqueness statement in \Cref{prop:unique-minimiser}, necessarily $R=T$. By arbitrarity of the subsequence $\{T_{j_k}\}$, it follows that the whole sequence converges to $T$ in $\Fcal$-distance and that $\Mbf(T_j)\to\Mbf(T)$.
		Hence, the mass measures also converge weakly $\|T_j\|\rightharpoonup\|T\|$. Indeed, lower semicontinuity implies that any weak limit $\mu$ of the mass measures satisfies $\|T\|\leq\mu$, while convergence of the total masses gives $\mu(\widetilde M)=\Mbf(T)$. Hence $\mu=\|T\|$.
		
		We next prove Hausdorff convergence of the supports. If points $x_j\in\spt T_j$ remained a fixed positive distance from $\spt T$, a subsequence would converge to $x\notin\spt T$. Choose a small ball about $x$ whose closure is disjoint from $\spt T$. Since $\Gamma_j\to\Gamma\subset\spt T$, this ball is disjoint from $\Gamma_j$ for all large $j$. Interior monotonicity at $x_j$ then gives a uniform positive lower bound for the mass in this ball, contradicting weak convergence of the mass measures. Conversely, weak convergence implies that every neighbourhood of every point of $\spt T$ meets $\spt T_j$ for all sufficiently large $j$, proving Hausdorff convergence.
		
		Finally, $T=C\mres D$, where $C=\partial\cur{\widetilde E}$, so $T$ has multiplicity one. Near each point of $\reg T\setminus\spt\partial T$, its support is therefore a smooth embedded minimal hypersurface of multiplicity one, disjoint from $\Gamma_j$ for all sufficiently large $j$. Allard's interior regularity theorem \cite[Theorem~24.2]{SimonGMT} then implies one-sheeted graphical convergence with locally uniform $C^{1,\alpha}$ estimates on $\reg T\setminus\spt\partial T$. The limit must be the original hypersurface by Hausdorff convergence, and interior elliptic estimates for the minimal hypersurface equation imply that the convergence is locally smooth. This proves~(iii).
	\end{proof}
	
    \section{Smooth fillings and affine lower bounds for the combined area}
	\label{sec:plateau-contact}

	Throughout this section, assume $9\leq n+1\leq11$ and $\Scal\neq\emptyset$. Let $\widehat g$ be as in \Cref{lem:flow-isolation}. Since $\widehat g\geq g$ and the two metrics agree along $\overline\Sigma$, the current $T$ of \Cref{prop:unique-minimiser} remains the unique area-minimiser for its boundary in $(\widetilde M,\pi^*\widehat g)$.

	Recall that $D\subset\widetilde M$ is the open neighbourhood of $\widetilde{\Scal}$ with smooth boundary constructed in \Cref{prop:unique-minimiser}. Define $D_0\coloneqq\pi(D)$ and $\Gamma_0\coloneqq\Sigma\cap\partial D_0$. Let $\nu$ be the unit normal to $\Sigma$ pointing towards $M\setminus E$, and let $\eta$ be the unit conormal to $\Gamma_0$ in $\Sigma$ pointing into $D_0$. For sufficiently small $a,b>0$, define
	\begin{equation}
		\begin{aligned}
			y(x,r)&\coloneqq\exp^\Sigma_x(r\eta(x)) &&\qquad\forall\,(x,r)\in\Gamma_0\times(-a,a),\\
			\Phi(x,r,z)&\coloneqq\exp^{\widehat g}_{y(x,r)}\bigl(z\nu(y(x,r))\bigr) &&\qquad\forall\,(x,r,z)\in\Gamma_0\times(-a,a)\times(-b,b),
		\end{aligned}
	\end{equation}
	where $\exp^\Sigma$ denotes the exponential map for the metric induced by $\widehat g$ on $\Sigma$. Since $\Gamma_0$ is compact, we may choose $a,b$ so that $\Phi$ is a diffeomorphism from $\Gamma_0\times(-a,a)\times(-b,b)$ onto an open neighbourhood $\Ncal_{a,b}$ of $\Gamma_0$ in $M$ whose closure is disjoint from the support of $\phi_s$. Since $\partial D_0$ meets $\Sigma$ transversely along $\Gamma_0$, after decreasing $a,b$, we can write
	\begin{align}
        D_0\cap\Ncal_{a,b}&=\Phi\big(\{(x,r,z)\in\Gamma_0\times(-a,a)\times(-b,b) \mbox{ : } r>h(x,z)\}\big)\\
		\partial D_0\cap\Ncal_{a,b}&=\Phi\big(\{(x,r,z)\in\Gamma_0\times(-a,a)\times(-b,b) \mbox{ : } r=h(x,z)\}\big),
	\end{align}
	for some smooth function $h:\Gamma_0\times(-b,b)\to(-a/2,a/2)$ satisfying $h(x,0)=0$ for every $x\in\Gamma_0$. Choose $\zeta\in C^\infty_c((-b,b))$ such that $0\leq\zeta\leq1$ and $\zeta\equiv1$ near zero. Define a new set $D_0'\subset M$ by letting $D_0'\setminus\Ncal_{a,b}\coloneqq D_0\setminus\Ncal_{a,b}$ and
	\begin{equation}
		D_0'\cap\Ncal_{a,b}\coloneqq\Phi\big(\{(x,r,z)\in\Gamma_0\times(-a,a)\times(-b,b) \mbox{ : } r>(1-\zeta(z))h(x,z)\}\big).
	\end{equation}
	Since $\zeta$ vanishes near $\pm b$, $0\leq\zeta\leq1$, and $|h|<a/2$, the sets $D_0'$ and $D_0$ agree near $\partial\Ncal_{a,b}$. Hence $D_0'$ is open and has smooth boundary. Moreover, $h(x,0)=0$ for every $x\in\Gamma_0$ implies that $D_0'\cap\Sigma=D_0\cap\Sigma$ and $\partial D_0'\cap\Sigma=\Gamma_0$. It follows that $C\mres\pi^{-1}(D_0')=T$. Since $\overline{D_0'}\subset\overline D_0\cup\overline{\Ncal_{a,b}}$, the set $\overline{D_0'}$ remains disjoint from the support of the unstable flow $\phi_s$. We shall henceforth denote $D_0'$ by $D_0$ and $\pi^{-1}(D_0')$ by $D$.
	
	Choose $b_0\in(0,b)$ such that $\zeta\equiv1$ on $[-b_0,b_0]$, and define
	\begin{equation}
		\Ncal_\Gamma\coloneqq \Ncal_{a,b_0}=\Phi\bigl(\Gamma_0\times(-a,a)\times(-b_0,b_0)\bigr).
	\end{equation}
	Note that
    \begin{align}
        D_0\cap\Ncal_\Gamma&=\Phi\big(\{(x,r,z)\in\Gamma_0\times(-a,a)\times(-b_0,b_0) \mbox{ : } r>0\}\big),\\
        E\cap\Ncal_\Gamma&=\Phi\big(\{(x,r,z)\in\Gamma_0\times(-a,a)\times(-b_0,b_0) \mbox{ : } z<0\}\big).
    \end{align}
    Furthermore, by construction,
	\begin{equation}
		\partial_z\Phi(x,0,0)=\nu(x),\quad \partial_r\Phi(x,0,0)=\eta(x) \qquad\forall\,x\in\Gamma_0.
	\end{equation}
	Thus $\partial D_0$ meets $\Sigma$ orthogonally along $\Gamma_0$, and $\eta$ is the outward unit conormal of $\Sigma\setminus D_0$.

	\subsection{Interior minimisers for finite-dimensional families of boundary variations}\label{sec:finite-dim-boundary}

	Let $V$ be any finite-dimensional subspace of $C^\infty(\Gamma_0)$ containing a strictly positive function, and choose a basis $e_0,\ldots,e_{N-1}$ of $V$ with $e_0>0$. For $p=(p_0,\ldots,p_{N-1})\in\mathbb R^N$ near the zero vector, define
	\begin{equation}\label{eq:pc-traces}
		b_p\coloneqq\sum_{\alpha=0}^{N-1}p_\alpha e_\alpha,
		\qquad
		\Gamma_p\coloneqq\Phi\big(\{(x,r,z)\in\Gamma_0\times(-a,a)\times(-b_0,b_0) \mbox{ : } r=0,\ z=b_p(x)\}\big).
	\end{equation}
	Choose non-negative smooth cutoffs $\chi\in C_c^\infty((-a,a))$ and $\vartheta\in C_c^\infty((-b_0,b_0))$ which are equal to one near zero. There exists $\delta>0$ such that, for every $p\in\mathbb R^N$ with $|p|<\delta$, the map $\Psi_p:\Ncal_\Gamma\to\Ncal_\Gamma$ defined by
	\begin{equation}
		\Psi_p\bigl(\Phi(x,r,z)\bigr)\coloneqq\Phi\bigl(x,r,z+\chi(r)b_p(x)\vartheta(z)\bigr)\qquad\forall\,(x,r,z)\in\Gamma_0\times(-a,a)\times(-b_0,b_0)
	\end{equation}
	extends by the identity to a smooth diffeomorphism of $M$ preserving $D_0$. For $|p|<\delta$, we define $E_p\coloneqq\Psi_p(E)$, so that $\spt|D\one_{E_p}|\cap\partial D_0=\Gamma_p$. Since $e_0>0$ and the cutoffs $\chi,\vartheta$ are non-negative, the sets $E_p$ increase with $p_0$ when $p_1,\ldots,p_{N-1}$ are fixed. We consider the minimisation problem
	\begin{equation}\label{eq:pc-relaxed}
		m(p)\coloneqq\inf\bigl\{\Per_{\widehat g}(F):F\in\Ccal(M),\ F=E_p\text{ almost everywhere on }M\setminus D_0\bigr\}.
	\end{equation} 

	\begin{lemma}\label{lem:pc-collar}
		After decreasing $\delta>0$ if necessary, the infimum defining $m(p)$ is attained for every $p\in\mathbb R^N$ satisfying $|p|<\delta$, and $E$ is the unique minimiser for $p=0$. Moreover, for any choice of minimisers $F_p$ attaining $m(p)$, the following facts hold. 
        \begin{enumerate}
            \item $\spt|D\one_{F_p}|\cap\partial D_0=\Gamma_p$. 
            \item $F_p\to E$ strictly in $\BV$ and $|\partial F_p|\to|\partial E|$ in the sense of varifolds as $p\to0$.
            \item There exist $a_1\in(0,a)$ and $b_1\in(0,b_0)$, independent of $p$ and of the choice of minimiser $F_p$, such that
    		\begin{equation}
    			\begin{aligned}
    				\spt|D\one_{F_p}|\cap\Phi\bigl(\Gamma_0\times[0,a_1)\times(-b_1,b_1)\bigr)=\{\Phi(x,r,u_p(x,r)):x\in\Gamma_0,\ 0\leq r<a_1\},
    			\end{aligned}
    		\end{equation}
    		for some smooth $u_p:\Gamma_0\times[0,a_1]\to(-b_1,b_1)$ satisfying
    		\begin{equation}
    			u_p(x,0)=b_p(x)\quad\forall\,x\in\Gamma_0,\qquad
    			u_p\to0\quad\text{in }C^\infty(\Gamma_0\times[0,a_1]) \mbox{ as } p\to0.
    		\end{equation}
            \item All singular points of $\spt|D\one_{F_p}|\cap D_0$ lie in a compact set $K\Subset D_0$ independent of $p$ and of the choice of minimiser $F_p$.
        \end{enumerate}
	\end{lemma}

	\begin{proof}
		Throughout the proof, we compute perimeters on $M$ with respect to $\widehat g$ and masses on $\widetilde M$ with respect to $\pi^*\widehat g$. We shall compare \eqref{eq:pc-relaxed} with an area-minimisation problem for integral currents in $\widetilde M$. Fix $p\in\mathbb R^N$ with $|p|<\delta$. Lift the isotopy $[0,1]\ni t\mapsto\Psi_{tp}$ to $\widetilde M$ starting at  $\mathrm{id}_{\widetilde M}$, and denote the endpoint by $\widetilde\Psi_p$. Recall that $T=C\mres D$, where $C=\partial\cur{\pi^{-1}(E)}$, as in \Cref{prop:unique-minimiser}. Define
		\begin{equation}
			\widetilde E_p\coloneqq\pi^{-1}(E_p),\quad
			S_p\coloneqq(\widetilde\Psi_p)_\#T,\quad
			B_p\coloneqq\partial\cur{\widetilde E_p}-S_p.
		\end{equation}
		Since $\Psi_p(D_0)=D_0$, we have $\widetilde\Psi_p(D)=D$. Moreover, the support of $\partial\cur{\widetilde E_p}$ meets $\partial D$ only along the smooth $(n-1)$-dimensional submanifold $\pi^{-1}(\Gamma_p)$, so $\partial\cur{\widetilde E_p}$ has no mass on $\partial D$. Consequently,
		\begin{equation}
			S_p=\partial\cur{\widetilde E_p}\mres D,\quad
			B_p=\partial\cur{\widetilde E_p}\mres(\widetilde M\setminus\overline D).
		\end{equation}
		Let $\mathcal M_p$ denote the collection of all integral $n$-currents in $\widetilde M$ which minimise mass among integral currents with boundary $\partial S_p$. The compactness theorem for integral currents and lower semicontinuity of the mass give $\mathcal M_p\neq\emptyset$. Moreover, comparison with $S_p$ gives
		\begin{equation}
			\Mbf(Z_p)\leq\Mbf(S_p)\to\Mbf(T)\quad\text{as }p\to0
		\end{equation}
		for every choice $Z_p\in\mathcal M_p$, since $\widetilde\Psi_p$ converges smoothly to the identity as $p\to 0$. Moreover, $\partial S_p=(\widetilde\Psi_p)_\#\partial T$, so the currents $\partial S_p$ converge to $\partial T$ in flat distance and have uniformly bounded masses. Hence compactness of integral currents and lower semicontinuity of the mass imply that every flat limit $R$ of currents $Z_p\in\mathcal M_p$ as $p\to0$ satisfies $\partial R=\partial T$ and $\Mbf(R)\leq\Mbf(T)$. Since $\partial R=\partial T$, minimality of $T$ gives $\Mbf(T)\leq\Mbf(R)$. Hence $\Mbf(R)=\Mbf(T)$, so $R$ is also an area-minimiser with boundary $\partial T$. The uniqueness assertion in \Cref{prop:unique-minimiser} therefore gives $R=T$. Therefore, every choice $Z_p\in\mathcal M_p$ converges to $T$ in flat distance, with $\Mbf(Z_p)\to\Mbf(T)$ as $p\to0$. The monotonicity argument in the proof of \Cref{prop:smooth-approximations} then gives Hausdorff convergence of $\spt Z_p$ to $\spt T$.

		Recall that $\Gamma=\pi^{-1}(\Gamma_0)$, and let $\widetilde\Phi:\Gamma\times(-a,a)\times(-b_0,b_0)\to\widetilde M$ be the lift of $\Phi$ to $\widetilde M$, characterised by
		\begin{equation}
			\pi\bigl(\widetilde\Phi(x,r,z)\bigr)=\Phi(\pi(x),r,z),\quad
			\widetilde\Phi(x,0,0)=x, \quad\forall\,(x,r,z)\in\Gamma\times(-a,a)\times(-b_0,b_0).
		\end{equation}
		By construction,
		\begin{align}
			\spt T\cap\pi^{-1}(\Ncal_\Gamma)&=\widetilde\Phi\big(\{(x,r,z)\in\Gamma\times(-a,a)\times(-b_0,b_0)\mbox{ : }r\geq0,\ z=0\}\big),\\
			\spt\partial S_p&=\widetilde\Phi\big(\{(x,r,z)\in\Gamma\times(-a,a)\times(-b_0,b_0)\mbox{ : }r=0,\ z=b_p(\pi(x))\}\big).
		\end{align}
        
        Since $T$ has multiplicity one near $\Gamma$ and $b_p\to0$ in $C^\infty(\Gamma_0)$, boundary regularity and elliptic estimates give smooth graphical convergence of $\spt Z_p$ to $\spt T$ up to $\Gamma$ as $p\to0$; see \cite{AllardBoundary,HardtSimonBoundary,Steinbruchel22} and \cite[Appendix~A]{CMS1}. Thus, after decreasing $\delta$, we can choose $a_1\in(0,a)$ and $b_1\in(0,b_0)$, independent of $p$ and of $Z_p$, and define
		\begin{equation}
			\widetilde\Ncal_{a_1,b_1}\coloneqq\widetilde\Phi\bigl(\Gamma\times(-a_1,a_1)\times(-b_1,b_1)\bigr),
		\end{equation}
		so that every $Z_p\in\mathcal M_p$ satisfies
		\begin{equation}
			\spt Z_p\cap\widetilde\Ncal_{a_1,b_1}
			=\{\widetilde\Phi(x,r,\widetilde u_p(x,r)):x\in\Gamma,\ 0\leq r<a_1\}
		\end{equation}
		for some smooth $\widetilde u_p:\Gamma\times[0,a_1]\to(-b_1,b_1)$ with
		\begin{equation}
			\widetilde u_p(x,0)=b_p(\pi(x))\quad\forall\,x\in\Gamma,\qquad
			\widetilde u_p\to0\quad\text{in }C^\infty(\Gamma\times[0,a_1])\mbox{ as }p\to0.
		\end{equation}
		Since
		\begin{equation}
			D\cap\pi^{-1}(\Ncal_\Gamma)=\widetilde\Phi\bigl(\Gamma\times(0,a)\times(-b_0,b_0)\bigr),
		\end{equation}
		the graph of $\widetilde u_p$ lies in $\overline D$ and meets $\partial D$ precisely along $\spt\partial S_p$. Moreover, $\spt T\setminus\widetilde\Ncal_{a_1,b_1}$ is a compact subset of $D$, so the convergence of $\spt Z_p$ to $\spt T$ in Hausdorff distance as $p\to0$ gives a compact set $\widetilde K\Subset D$ such that, after decreasing $\delta$ if necessary, we have
		\begin{equation}
			\spt Z_p\setminus\widetilde\Ncal_{a_1,b_1}\subset\widetilde K
		\end{equation}
		for every $|p|<\delta$ and every $Z_p\in\mathcal M_p$. Consequently,
		\begin{equation}\label{eq:pc-current-confinement}
			\spt Z_p\subset\overline D,\qquad
			\spt Z_p\cap\partial D=\spt\partial S_p.
		\end{equation}
		Since the graph of $\widetilde u_p$ is smooth, all singular points of $Z_p$ lie in $\widetilde K$.

		Choose $Z_p\in\mathcal M_p$, with $\tau_\#Z_p=-Z_p$ when $q=2$, using \eqref{eq:Poincare-duality} and \Cref{lem:equivariant-minimiser}. Since both $Z_p$ and $S_p$ converge to $T$ in flat distance, the cycles $Z_p-S_p$ converge to zero. Thus, after decreasing $\delta$ if necessary, \cite[Corollary~1.14]{AlmgrenHomCycles} gives currents $Q_p\in\Ibf_{n+1}(\widetilde M)$ satisfying
		\begin{equation}
			\partial Q_p=Z_p-S_p,\qquad\Mbf(Q_p)\to0\quad\text{as }p\to0.
		\end{equation}
		By \eqref{eq:pc-current-confinement}, $\partial Q_p$ is supported in $\overline D$. Hence the Constancy Theorem implies that $Q_p$ has constant integer multiplicity on each connected component of $\widetilde M\setminus\overline D$. Since $\partial D$ is smooth and compact, the complement $\widetilde M\setminus\overline D$ has finitely many connected components. Each component has positive volume, so $\Mbf(Q_p)\to0$ forces all the multiplicities to vanish for sufficiently small $p$. After decreasing $\delta$, we therefore have
		\begin{equation}
			\spt Q_p\subset\overline D.
		\end{equation}
		When $q=2$, the identities $\tau_\#Z_p=-Z_p$, $\tau_\#S_p=-S_p$, and $\tau(D)=D$ imply that $Q_p+\tau_\#Q_p$ is an $(n+1)$-cycle supported in $\overline D$. Since $\overline D\neq\widetilde M$, the Constancy Theorem gives $Q_p+\tau_\#Q_p=0$.

		By \cite[26.28]{SimonGMT}, we can write $Q_p=\cur{\theta_p}$ with $\theta_p\in\BV(\widetilde M;\Z)$. Define
		\begin{equation}
			v_p\coloneqq\one_{\widetilde E_p}+\theta_p,\qquad
			\widetilde F_p\coloneqq\{x\in\widetilde M\mbox{ : }v_p(x)\geq1\}.
		\end{equation}
		Since $v_p$ is integer-valued, we have $\one_{\widetilde F_p}=\min\{1,\max\{0,v_p\}\}$ almost everywhere. The function $t\mapsto\min\{1,\max\{0,t\}\}$ is $1$-Lipschitz, so $\widetilde F_p$ has finite perimeter and
		\begin{equation}
			|D\one_{\widetilde F_p}|\leq|Dv_p|.
		\end{equation}
		Moreover, $\spt Q_p\subset\overline D$ implies that $\theta_p=0$ almost everywhere on $\widetilde M\setminus D$, and hence $\widetilde F_p=\widetilde E_p$ almost everywhere on $\widetilde M\setminus D$. When $q=2$, since $\tau$ reverses orientation, the identity $Q_p+\tau_\#Q_p=0$ gives $\theta_p\circ\tau=\theta_p$ almost everywhere. Since $\widetilde E_p$ is also invariant under $\tau$, the set $\widetilde F_p$ is invariant under $\tau$ up to a null set. Thus there exists $F_p\in\Ccal(M)$ such that $\pi^{-1}(F_p)=\widetilde F_p$ almost everywhere and $F_p=E_p$ almost everywhere on $M\setminus D_0$. We also have
		\begin{equation}
			\partial\cur{v_p}=\partial\cur{\widetilde E_p}+\partial Q_p=B_p+Z_p.
		\end{equation}
		Since $\|B_p\|(\overline D)=0$ and $\spt Z_p\subset\overline D$, we obtain
		\begin{equation}\label{eq:pc-truncation-comparison}
			q\Per(F_p)=\Per(\widetilde F_p)\leq|Dv_p|(\widetilde M)
			=\Mbf(B_p+Z_p)=\Mbf(B_p)+\Mbf(Z_p).
		\end{equation}

		Conversely, let $F\in\Ccal(M)$ be admissible in \eqref{eq:pc-relaxed}, and define
		\begin{equation}
			Z_F\coloneqq\partial\cur{\pi^{-1}(F)}-B_p.
		\end{equation}
		Since $F=E_p$ almost everywhere on $M\setminus D_0$, the current $Z_F$ is supported in $\overline D$. Moreover, $\partial Z_F=-\partial B_p=\partial S_p$. Therefore, using $\|B_p\|(\overline D)=0$ and the minimality of $Z_p$, we obtain
		\begin{equation}
			q\Per(F)=\Mbf(B_p+Z_F)=\Mbf(B_p)+\Mbf(Z_F)
			\geq\Mbf(B_p)+\Mbf(Z_p).
		\end{equation}
		Taking the infimum over $F$ in \eqref{eq:pc-relaxed} and using \eqref{eq:pc-truncation-comparison}, we conclude that $F_p$ attains $m(p)$ and that
		\begin{equation}\label{eq:pc-value-current}
			q\,m(p)=\Mbf(B_p)+\min\{\Mbf(Z):Z\in\Ibf_n(\widetilde M),\ \partial Z=\partial S_p\}.
		\end{equation}
		For every minimiser $F$ of \eqref{eq:pc-relaxed}, \eqref{eq:pc-value-current} gives $\Mbf(Z_F)=\Mbf(Z_p)$, and hence $Z_F\in\mathcal M_p$.

				If $F$ minimises $m(0)$, then $Z_F\in\mathcal M_0$. Since $T$ is the unique area-minimising integral current with boundary $\partial T$, we have $Z_F=T$, and hence $\partial\cur{\pi^{-1}(F)}=\partial\cur{\pi^{-1}(E)}$. Since $F=E$ almost everywhere on $M\setminus D_0$, the Constancy Theorem implies that $F=E$ almost everywhere on $M$.

		Since $B_p=(\widetilde\Psi_p)_\#B_0$ and $\widetilde\Psi_p$ converges smoothly to the identity, we have $\Mbf(B_p)\to\Mbf(B_0)$ as $p\to0$. Therefore, \eqref{eq:pc-value-current} and the convergence $\Mbf(Z_p)\to\Mbf(T)$ give
		\begin{equation}
			m(p)\to\frac{\Mbf(B_0)+\Mbf(T)}{q}=\Per(E)\quad\text{as }p\to0.
		\end{equation}
		Let $p_j\to0$, and let $F_j$ minimise $m(p_j)$. Since $\Per(F_j)=m(p_j)$ is bounded, BV compactness gives an $L^1$-convergent subsequence. Moreover, $E_{p_j}\to E$ in $L^1$, so every $L^1$ limit $F$ of a subsequence of $\{F_j\}_j$ agrees with $E$ almost everywhere on $M\setminus D_0$. By lower semicontinuity, $\Per(F)\leq\Per(E)=m(0)$, so $F$ minimises $m(0)$ and therefore $F=E$. Hence the full sequence $F_j$ converges to $E$ in $L^1$. Since $\Per(F_j)=m(p_j)\to\Per(E)$, the convergence is strict in $\BV$. Reshetnyak's continuity theorem then gives $|\partial F_j|\to|\partial E|$ in the sense of varifolds, proving~(2).

		Finally, let $F_p$ be any minimiser of $m(p)$, so that $Z_{F_p}\in\mathcal M_p$. Since $Z_{F_p}$ is supported in $\overline D$ and $\|B_p\|(\overline D)=0$, the identity $\partial\cur{\pi^{-1}(F_p)}=B_p+Z_{F_p}$ gives
		\begin{equation}
			|D\one_{\pi^{-1}(F_p)}|=\|B_p\|+\|Z_{F_p}\|.
		\end{equation}
		Moreover, $\spt B_p\cap\overline D\subset\pi^{-1}(\Gamma_p)\subset\spt Z_{F_p}$, so
		\begin{equation}\label{eq:pc-interior-support}
			\pi^{-1}\bigl(\spt|D\one_{F_p}|\cap\overline D_0\bigr)=\spt Z_{F_p}.
		\end{equation}
		Combining \eqref{eq:pc-interior-support} with \eqref{eq:pc-current-confinement} proves~(1). Let $\widetilde u_p$ be the graph function for $Z_{F_p}$. By \eqref{eq:pc-interior-support} and the defining relation between $\Phi$ and $\widetilde\Phi$, we have $\widetilde u_p(x,r)=\widetilde u_p(x',r)$ whenever $x,x'\in\Gamma$ satisfy $\pi(x)=\pi(x')$. Hence
		\begin{equation}
			u_p(\pi(x),r)\coloneqq\widetilde u_p(x,r)\qquad\forall\,(x,r)\in\Gamma\times[0,a_1]
		\end{equation}
		defines a smooth function $u_p:\Gamma_0\times[0,a_1]\to(-b_1,b_1)$. Projecting the graph of $\widetilde u_p$ by $\pi$ gives the representation in~(3), while the boundary values and $C^\infty$ convergence of $\widetilde u_p$ give $u_p(x,0)=b_p(x)$ for every $x\in\Gamma_0$ and $u_p\to0$ in $C^\infty(\Gamma_0\times[0,a_1])$. Finally, since $\pi$ is a local isometry, all singular points of $\spt|D\one_{F_p}|\cap D_0$ lie in $K\coloneqq\pi(\widetilde K)\Subset D_0$, proving~(4).
	\end{proof}

	\subsection{Smooth minimal exteriors and strict minimisation of the combined area}

	For a hypersurface $T$ in $M$ and a Riemannian metric $k$ on $M$, we write $Q_{T,k}$ and $L_{T,k}$ for the  index form and the Jacobi operator in \eqref{eq:index-form} and \eqref{eq:Jacobi-operator}, with their dependence on the metric $k$ indicated explicitly. Note that $O\coloneqq\overline\Sigma\setminus D_0$ is a compact smooth hypersurface in $M$ with boundary $\Gamma_0$.

	\begin{lemma}\label{lem:pc-exterior}
    	Fix $\alpha\in(0,1)$. The operator $-L_{O,\widehat g}$ with homogeneous Dirichlet boundary conditions on $\Gamma_0$ is invertible and has exactly one negative eigenvalue, counted with multiplicity. Consequently, we may choose an open neighbourhood $\Ucal$ of zero in $C^{2,\alpha}(O)$ and decrease $\delta>0$ so that, for every $p\in\mathbb R^N$ with $|p|<\delta$, there is a unique $w_p\in\Ucal$ whose $\widehat g$-normal graph $C_p$ over $O$ is minimal and has boundary $\Gamma_p$. Each $C_p$ is a smooth hypersurface contained in $M\setminus D_0$ and has Dirichlet index one. The hypersurfaces $C_p$ depend smoothly on $p$ and satisfy $C_0=O$.
    \end{lemma}

	\begin{proof}
    	For $v\in C_c^\infty(\operatorname{int}O)$, extend $v$ by zero to $\Sigma$. Since $\widehat g$ and $g$ agree to all orders along $\overline\Sigma$ by \Cref{lem:flow-isolation}, we have
        \begin{equation}
        	Q_{O,\widehat g}(v,v)=Q_{\Sigma,g}(v,v).
        \end{equation}
        Hence the Dirichlet index of $O$ is at most one, since $\Sigma$ has index one. On the other hand, the function $\varphi$ of \Cref{rmk:Ricci-unstable} belongs to $C_c^\infty(\operatorname{int}O)$ and satisfies $Q_{O,\widehat g}(\varphi,\varphi)<0$. Therefore the Dirichlet index of $O$ is exactly one.
    
    	We next prove that $-L_{O,\widehat g}$ with homogeneous Dirichlet boundary conditions has trivial kernel. Let $u\in H^1_0(O)$ satisfy $L_{O,\widehat g}u=0$, and denote its zero extension to $\Sigma$ by $\widetilde u$. Since $u$ satisfies $L_{O,\widehat g}u=0$ in the weak sense, we have
        \begin{equation}
        	Q_{O,\widehat g}(u,w)=0\qquad\forall\,w\in H^1_0(O).
        \end{equation}
        Let $Q\coloneqq Q_{\Sigma,\widehat g}$. Choosing $w=u$ and $w=\varphi$, and using that $\widetilde u$ is the zero extension of $u$ to $\Sigma$, we obtain
        \begin{equation}
        	\begin{aligned}
        		Q(\widetilde u,\widetilde u)&=Q_{O,\widehat g}(u,u)=0,\\
        		Q(\widetilde u,\varphi)&=Q_{O,\widehat g}(u,\varphi)=0.
        	\end{aligned}
        \end{equation}
    	For $v\in C_c^\infty(\Sigma)$, define
    	\begin{equation}
    		v_0\coloneqq v-\frac{Q(v,\varphi)}{Q(\varphi,\varphi)}\varphi,
    	\end{equation}
    	so that 
        \begin{equation}
    		Q(\widetilde u+tv_0,\varphi)=0 \qquad\forall\,t\in\mathbb R.
    	\end{equation}
        If $Q(\widetilde u+tv_0,\widetilde u+tv_0)<0$, then $Q$ would be negative definite on the two-dimensional space spanned by $\varphi$ and $\widetilde u+tv_0$. Approximating $\widetilde u+tv_0$ in $H^1$ by smooth functions supported in a fixed compact subset of $\Sigma$ would then give a two-dimensional subspace of $C_c^\infty(\Sigma)$ on which $Q$ is negative definite, contradicting the fact that $\Sigma$ has index one. Therefore,
    	\begin{equation}
    		0\leq Q(\widetilde u+tv_0,\widetilde u+tv_0)
    		=2tQ(\widetilde u,v_0)+t^2Q(v_0,v_0)\qquad\forall\,t\in\mathbb R.
    	\end{equation}
    	Taking positive and negative $t$ sufficiently close to zero gives $Q(\widetilde u,v_0)=0$, and hence $Q(\widetilde u,v)=0$. Since $v\in C_c^\infty(\Sigma)$ was arbitrary, $\widetilde u$ is a weak solution of $L_{\Sigma,\widehat g}\widetilde u=0$ on $\Sigma$. Elliptic regularity therefore implies that $\widetilde u$ is smooth. Since $\Sigma$ is connected and $\widetilde u$ vanishes on the nonempty open set $\Sigma\cap D_0$, unique continuation gives $\widetilde u=0$, and hence $u=0$. The Fredholm alternative therefore implies that $-L_{O,\widehat g}$ with homogeneous Dirichlet boundary conditions is invertible.
    	
    	For $w\in C^{2,\alpha}(O)$ with sufficiently small norm, define
    	\begin{equation}
    		\Theta_w(y)\coloneqq\exp^{\widehat g}_y\bigl(w(y)\nu(y)\bigr)\qquad\forall\,y\in O,
    	\end{equation}
    	and let $H(w)$ denote the scalar mean curvature of $\Theta_w(O)$, pulled back to $O$ by $\Theta_w$. The map $w\mapsto(H(w),w|_{\Gamma_0})$ from a neighbourhood of zero in $C^{2,\alpha}(O)$ to $C^{0,\alpha}(O)\times C^{2,\alpha}(\Gamma_0)$ has invertible derivative at zero because the Jacobi operator with homogeneous Dirichlet boundary conditions is invertible. Hence the implicit function theorem gives, for every sufficiently small $p$, a unique $w_p$ near zero such that
    	\begin{equation}
    		H(w_p)=0,\qquad w_p|_{\Gamma_0}=b_p.
    	\end{equation}
    	The functions $w_p$ satisfy $w_0=0$ and depend smoothly on $p$ in $C^{2,\alpha}(O)$. Elliptic boundary regularity gives smooth dependence in every $C^k(O)$ norm. Thus $C_p\coloneqq\Theta_{w_p}(O)$ is a smooth family of minimal hypersurfaces satisfying $\partial C_p=\Gamma_p$ and $C_0=O$.
    
    	After decreasing $\delta>0$ if necessary, we have $|w_p|<b_0$ on $O$ for $|p|<\delta$. The definition of $\Phi$ gives
    	\begin{equation}
    		\Theta_{w_p}\bigl(\Phi(x,r,0)\bigr)
    		=\Phi\bigl(x,r,w_p(\Phi(x,r,0))\bigr)
    		\qquad\forall\,(x,r)\in\Gamma_0\times(-a,0].
    	\end{equation}
    	By the formula for $D_0\cap\Ncal_\Gamma$, the image $\Theta_{w_p}(O\cap\Ncal_\Gamma)$ lies in $M\setminus D_0$. Moreover, $O\setminus\Ncal_\Gamma$ is a compact subset of $M\setminus\overline D_0$, so $w_p\to0$ uniformly implies that $\Theta_{w_p}(O\setminus\Ncal_\Gamma)$ also lies in $M\setminus D_0$ for sufficiently small $p$. Hence $C_p\subset M\setminus D_0$. Finally, $C_p\to O$ smoothly and $-L_{O,\widehat g}$ has no zero eigenvalue. Continuity of the Dirichlet eigenvalues therefore implies that $C_p$ has Dirichlet index one for every sufficiently small $p$.
    \end{proof}

	For sufficiently small $p$, define
	\begin{equation}\label{eq:pc-value}
		\begin{aligned}
			\Ical(p)&\coloneqq m(p)-\Per_{\widehat g}(E_p;M\setminus\overline D_0),\\
			f(p)&\coloneqq\Ical(p)+\Area_{\widehat g}(C_p).
		\end{aligned}
	\end{equation}
	Let $F_p$ be any minimiser of $m(p)$. By \Cref{lem:pc-collar}, the closure of $\spt|D\one_{F_p}|\cap D_0$ meets $\partial D_0$ precisely along $\Gamma_p$. Since $F_p=E_p$ almost everywhere on $M\setminus D_0$ and $|D\one_{F_p}|(\partial D_0)=0$, the area of the filling of $\Gamma_p$ determined by $F_p$ is $\Per_{\widehat g}(F_p;D_0)=\Ical(p)$. Since $\Psi_p$ preserves $D_0$, we have $\spt|D\one_{E_p}|\cap(M\setminus D_0)=\Psi_p(O)$. By compactness of $O$ and the definition of $\Phi$ near $\Gamma_0$, we may choose $\rho_0\in(0,b_0)$ so that the map
    \begin{equation}
    	\Theta(y,z)\coloneqq\exp^{\widehat g}_y\bigl(z\nu(y)\bigr)
    	\qquad\forall\,(y,z)\in O\times(-\rho_0,\rho_0)
    \end{equation}
    is a diffeomorphism onto a neighbourhood $\Ncal_O$ of $O$ in $M\setminus D_0$. After decreasing $\delta>0$ if necessary, both $\Psi_p(O)$ and $C_p$ lie in $\Theta(O\times(-\rho_0/2,\rho_0/2))$ for $|p|<\delta$. Define
    \begin{equation}
    	G_p\coloneqq (F_p\setminus\Ncal_O)\cup
    	\bigl\{\Theta(y,z):y\in O,\ -\rho_0<z<w_p(y)\bigr\}.
    \end{equation}
    
    Since $\nu$ points out of $E$, the sets $G_p$ and $E_p$ agree almost everywhere near the faces $z=\pm\rho_0$ in $M\setminus D_0$. Moreover, since $w_p|_{\Gamma_0}=b_p$, the exterior traces of $\one_{G_p}$ and $\one_{E_p}$ at $\Theta(x,z)$ both equal $\one_{(-\rho_0,b_p(x))}(z)$ for almost every $(x,z)\in\Gamma_0\times(-\rho_0,\rho_0)$. By \Cref{lem:pc-collar}, the interior trace of $\one_{F_p}$ on $\partial D_0$ agrees almost everywhere with the exterior trace of $\one_{E_p}$. Hence $G_p\in\Ccal(M)$ and
    \begin{equation}
    	\Per_{\widehat g}(G_p)
    	=\Per_{\widehat g}(F_p;D_0)+\Area_{\widehat g}(C_p)
    	=f(p).
    \end{equation}
    Finally, $E\cap\Ncal_O=\Theta(O\times(-\rho_0,0))$. Thus the uniform convergence $w_p\to0$ on $O$ and the convergence $F_p\to E$ in $L^1$ from \Cref{lem:pc-collar} give $G_p\to E$ in $L^1$ as $p\to0$.

	\begin{lemma}\label{lem:pc-value}
		For some $C_N>0$, the function $f(p)-C_N|p|^2/2$ is concave near zero. Moreover, we have $f(p)>f(0)=\Wbf$ for every sufficiently small $p\ne0$.
	\end{lemma}

	\begin{proof}
    	At $p=0$ we have $F_0=E$ and $C_0=O$, so $G_0=E$ and $f(0)=\Per_{\widehat g}(E)=\Wbf$. For $|s|\leq\varepsilon$, define $A_p(s)\coloneqq\Area_{\widehat g}(\phi_s(C_p))$. Since $\phi_s$ fixes a neighbourhood of $\overline D_0$, we have
    	\begin{equation}
    		\Per_{\widehat g}(\phi_s(G_p))=\Ical(p)+A_p(s).
    	\end{equation}
    	Since $C_p$ is minimal and $\phi_s$ fixes $\Gamma_p$, we have $A_p'(0)=0$. By \Cref{lem:flow-isolation}, $A_0$ has a strict maximum at zero on $[-\varepsilon,\varepsilon]$. Moreover, the velocity of $\phi_s$ along $O$ at $s=0$ is $\varphi\nu$, so the second variation formula gives $A_0''(0)=Q_{O,\widehat g}(\varphi,\varphi)<0$. Choose $s_0\in(0,\varepsilon)$ such that $A_0''<0$ on $[-s_0,s_0]$. Since $C_p\to O$ smoothly, $A_p\to A_0$ in $C^2([-\varepsilon,\varepsilon])$. Hence, for all sufficiently small $p$,
    	\begin{equation}
    		A_p''(s)<0\quad\forall\,|s|\leq s_0,\qquad
    		\max_{s_0\leq|s|\leq\varepsilon}A_p(s)<A_p(0).
    	\end{equation}
    	Thus, $A_p$ attains its maximum on $[-\varepsilon,\varepsilon]$ at zero, and \eqref{eq:flow-functional} gives
    	\begin{equation}
    		\Gcal_{\widehat g}(G_p)=\Ical(p)+A_p(0)=f(p).
    	\end{equation}
    
    	Since $G_p\to E$ in $L^1$, \Cref{lem:flow-isolation} gives $f(p)\geq\Wbf$ for all sufficiently small $p$. If $f(p)=\Wbf$, the same lemma gives $G_p=\phi_s(E)$ almost everywhere for some $|s|\leq\varepsilon$. The flow fixes a neighbourhood of $\partial D_0$, so $G_p$ and $E$ agree almost everywhere in that neighbourhood. Intersecting the supports of their perimeter measures with $\partial D_0$ therefore gives $\Gamma_p=\Gamma_0$. Since $\Phi$ is injective, \eqref{eq:pc-traces} implies that $b_p=0$ on $\Gamma_0$, and linear independence of $e_0,\ldots,e_{N-1}$ gives $p=0$.
    
    	To prove semiconcavity, let $\Acal$ be the class of all $F\in\Ccal(M)$ such that $F=E$ almost everywhere on $M\setminus D_0$. Since $\Psi_p(D_0)=D_0$ and $\Psi_p(E)=E_p$, the map $F\mapsto\Psi_p(F)$ is a bijection from $\Acal$ onto the admissible class in \eqref{eq:pc-relaxed}. Hence
    	\begin{equation}
    		m(p)=\inf_{F\in\Acal}\Per_{\widehat g}(\Psi_p(F)).
    	\end{equation}
    	For $x\in M$ and an $n$-plane $P\subset T_xM$, denote by $J(p,x,P)$ the $n$-dimensional Jacobian of $d\Psi_p(x)|_P$ with respect to $\widehat g$. By the area formula,
    	\begin{equation}
    		\Per_{\widehat g}(\Psi_p(F))
    		=\int_{\partial^*F}J(p,x,T_x\partial^*F)\,d\Hcal^n_{\widehat g}(x).
    	\end{equation}
    	Since $J$ is smooth, $J(0,x,P)=1$ and the bundle of tangent $n$-planes over $M$ is compact, we may decrease $\delta>0$ so that $1/2\leq J(p,x,P)\leq2$ and $D_p^2J(p,x,P)$ is uniformly bounded for $|p|<\delta$. Taking $F=E$ gives $m(p)\leq2\Wbf$. Every $F\in\Acal$ with $\Per_{\widehat g}(F)>4\Wbf$ satisfies $\Per_{\widehat g}(\Psi_p(F))>2\Wbf$, so we may restrict the infimum to $F\in\Acal$ with $\Per_{\widehat g}(F)\leq4\Wbf$ for every $|p|<\delta$.
    
    	On this fixed class, differentiating the area formula twice in $p$ gives
    	\begin{equation}
    		D_p^2\Per_{\widehat g}(\Psi_p(F))[\xi,\xi]
    		\leq c_N\Per_{\widehat g}(F)|\xi|^2
    		\leq4c_N\Wbf|\xi|^2\qquad\forall\,\xi\in\mathbb R^N,
    	\end{equation}
    	where $c_N$ is independent of $p$ and $F$. Thus each function $p\mapsto\Per_{\widehat g}(\Psi_p(F))-C_N|p|^2/2$ is concave for $C_N=4c_N\Wbf$. Taking the infimum over the same class for every $p$ shows that $p\mapsto m(p)-C_N|p|^2/2$ is concave. Finally, since $\spt|D\one_{E_p}|\cap(M\setminus D_0)=\Psi_p(O)$, \eqref{eq:pc-value} gives
    	\begin{equation}
    		f(p)-m(p)=\Area_{\widehat g}(C_p)-\Area_{\widehat g}(\Psi_p(O)).
    	\end{equation}
    	Both areas depend smoothly on $p$, so their difference has bounded Hessian near zero. Increasing $C_N$ if necessary gives the asserted concavity of $p\mapsto f(p)-C_N|p|^2/2$.
    \end{proof}

	\subsection{Smooth interior fillings minimising the affinely perturbed combined area}

	For each sufficiently small $p$, choose a minimiser $F_p$ of \eqref{eq:pc-relaxed} with least $\widehat g$-volume. Such a choice can be made because the set of minimisers is compact in $L^1$ and volume is continuous in this topology. By \eqref{eq:perimeter-union-intersection}, the intersection and union of two minimisers with the same exterior data are again minimisers. If both have least volume, their intersection must agree with each of them up to a null set. Thus $F_p$ is uniquely determined up to null sets. We denote its interior filling by
	\begin{equation}
		\Lambda_p\coloneqq\spt|D\one_{F_p}|\cap\overline D_0.
	\end{equation}

	\begin{remark}[Stable components]\label{rem:stable-components}
		A nonempty compact two-sided stable minimal hypersurface $T$ in $(M,\widehat g)$ with optimal regularity cannot have empty boundary in positive Ricci curvature. Indeed, suppose $\partial T=\emptyset$. Since $\dim_{\Hcal}\sing T\leq n-7$ and monotonicity gives locally uniform $n$-dimensional volume growth, $\sing T$ has zero $H^1$ capacity. We can therefore choose cutoffs $\eta_j\in C_c^\infty(\reg T)$ with $0\leq\eta_j\leq1$, converging to one, such that $\int_{\reg T}|\nabla\eta_j|^2\to0$. For some $\kappa>0$ we have $\Ric_{\widehat g}\geq\kappa\widehat g$, so stability gives
		\begin{equation}
			\kappa\int_{\reg T}\eta_j^2\leq\int_{\reg T}|\nabla\eta_j|^2\to0.
		\end{equation}
		Since the left-hand side converges to $\kappa\Hcal^n(T)>0$, this is a contradiction. The same argument applies to the closure of a regular component of a minimising boundary whose closure does not meet the prescribed boundary.
	\end{remark}

	\begin{lemma}\label{lem:pc-ae}
		The set of parameters for which $\Lambda_p$ is singular is measurable and has Lebesgue measure zero near zero.
	\end{lemma}

	\begin{proof}
		Fix $p^{\prime}=(p_1,\ldots,p_{N-1})$ and abbreviate $F_{(t,p^{\prime})}$ by $F_t$, using the same convention for $b_t$, $\Gamma_t$ and $\Lambda_t$ within this proof. If $s<t$, then $E_{(s,p^{\prime})}\subset E_{(t,p^{\prime})}$. Thus $F_s\cap F_t$ and $F_s\cup F_t$ are admissible for the exterior data $E_{(s,p^{\prime})}$ and $E_{(t,p^{\prime})}$, respectively. By minimality and \eqref{eq:perimeter-union-intersection}, both are minimisers for these data. Since $F_s$ is the minimiser of least volume for $E_{(s,p^{\prime})}$, we obtain $F_s\cap F_t=F_s$ up to a null set, and hence $F_s\subset F_t$.

		If the interior boundaries of $F_s$ and $F_t$ touched, the strong maximum principle \cite{SimonMaximum} would imply that they share a regular component. Since $\Gamma_s$ and $\Gamma_t$ are disjoint, this component could not meet $\partial D_0$. Its closure would therefore be a compact stable minimal hypersurface without boundary, contrary to \Cref{rem:stable-components}. Consequently, the compact fillings $\Lambda_t$ are pairwise disjoint.

		Along $\partial D_0$, the boundary heights satisfy $b_t-b_s=(t-s)e_0\geq c(t-s)$ for some $c>0$. The smooth collar convergence in \Cref{lem:pc-collar} gives uniform Lipschitz bounds for the graph functions describing the fillings near $\Gamma_0$. Combining these bounds with the separation of the boundary heights, and with the positive distance from the boundary to the portion outside the collar, gives
		\begin{equation}
			d_{\widehat g}(\Gamma_t,\Lambda_s)\geq c'(t-s),\qquad d_{\widehat g}(\Lambda_t,\Gamma_s)\geq c'(t-s)
		\end{equation}
		for some $c'>0$. We claim that a pair of points realising the distance between $\Lambda_s$ and $\Lambda_t$ must contain a boundary point. Otherwise, the distance-realising geodesic would give a supporting ball at an interior point of each filling. At such a point every tangent cone lies in a halfspace, so stationarity forces its support to be a plane. Since tangent cones of minimising boundaries have multiplicity one in this case, Allard's theorem implies that both endpoints are regular; see \cite[Lemma~2.1]{ZhouPositiveRicci}. We can therefore sum the free-endpoint second variation along the geodesic $\gamma$ over a parallel orthonormal frame perpendicular to $\dot\gamma$. Minimality cancels the boundary terms, giving
		\begin{equation}
			0\leq-\int_\gamma\Ric_{\widehat g}(\dot\gamma,\dot\gamma)<0,
		\end{equation}
		which is a contradiction. Thus at least one endpoint lies on the boundary, and the preceding estimates imply
		\begin{equation}\label{eq:pc-separation}
			d_{\widehat g}(\Lambda_t,\Lambda_s)\geq c'(t-s).
		\end{equation}

		In $D_0$, the fillings are minimising boundaries with pairwise disjoint supports. By \Cref{lem:pc-collar}, all their singular points lie in a fixed compact subset of $D_0$, and \eqref{eq:pc-separation} implies that the function taking the value $t$ on $\Lambda_t$ is Lipschitz. Hence \Cref{thm:CMSW-foliation} gives smoothness of $\Lambda_t$ for almost every $t$. If $M$ is non-orientable, we apply this theorem to the lifts in $\pi^{-1}(D_0)$. Indeed, \eqref{eq:pc-value-current} implies that these lifts are minimising boundaries, and the lifts retain disjointness, compact containment of the singular sets, and the separation estimate.
		
		In order to apply Fubini's theorem, let us verify that the least-volume minimiser $F_p$ depends measurably on $p$ in $L^1(M)$. Fix a small closed parameter ball $B$, and let $\mathcal K$ be the set of pairs $(p,F)$ with $p\in B$ and $F$ attaining the infimum $m(p)$ in \eqref{eq:pc-relaxed}. Then $\mathcal K$ is compact in $B\times L^1(M)$. Indeed, the uniform perimeter bound gives $L^1$ precompactness. Moreover, if $(p_j,F_j)\in\mathcal K$ converges to $(p,F)$, then $E_{p_j}\to E_p$ in $L^1$, so $F=E_p$ almost everywhere on $M\setminus D_0$. By \Cref{lem:pc-value} and \eqref{eq:pc-value}, $m$ is continuous. Thus $F$ is admissible, and lower semicontinuity of perimeter gives $\Per_{\widehat g}(F)\leq\lim_j m(p_j)=m(p)$, so $F$ attains $m(p)$. Compactness implies that the least volume of a minimiser is a lower semicontinuous function of the parameter. Consequently, the graph of the unique least-volume choice is Borel and $p\mapsto F_p$ is Borel.
		
		By Allard's interior regularity theorem, the set $\mathcal K_{\mathrm{sing}}$ of pairs $(p,F)\in\mathcal K$ whose filling has a singular point is closed. Since the set of singular parameters is the preimage of $\mathcal K_{\mathrm{sing}}$ under the Borel map $p\mapsto(p,F_p)$, it is Borel. For each fixed $p'=(p_1,\ldots,p_{N-1})$, the preceding argument shows that the set of $t$ for which $\Lambda_{(t,p')}$ is singular has one-dimensional Lebesgue measure zero. Fubini's theorem then concludes the proof.
	\end{proof}

	For $r>0$, let $B_r(0)\coloneqq\{p\in\mathbb R^N\mbox{ : }|p|<r\}$, so that $f$ is defined on the parameter ball $B_\delta(0)$.

    \begin{lemma}\label{lem:pc-jensen}
    	For every sufficiently small $R\in(0,\delta)$ and every set $\Nscr\subset B_R(0)$ of Lebesgue measure zero, there exist vectors $a_j\in\mathbb R^N$ and parameters $p_j\in B_R(0)\setminus\Nscr$ such that $a_j\to0$, $p_j\to0$, and for all $j$ we have
    	\begin{equation}
    		f(p_j)-a_j\cdot p_j
    		=\min_{p\in\overline{B_R(0)}}\bigl(f(p)-a_j\cdot p\bigr).
    	\end{equation}
    \end{lemma}
    
    \begin{proof}
    	
    	By \Cref{lem:pc-value}, for every sufficiently small $R\in(0,\delta)$, the function $f$ is semiconcave on a neighbourhood of $\overline{B_R(0)}$ and satisfies $f(p)>f(0)$ whenever $0<|p|\leq R$. Fix such an $R$. Since $f-f(0)$ has a positive minimum on the compact annulus $R/2\leq|p|\leq R$, for all sufficiently small $|a|$ every minimiser $p$ of $x\mapsto f(x)-a\cdot x$ on $\overline{B_R(0)}$ satisfies $|p|<R/2$. At such a minimiser $p$, the function $f$ has the lower affine support
		\begin{equation}\label{eq:affine-bound}
			f(x)\geq f(p)+a\cdot(x-p)\qquad (x\in\overline{B_R(0)}).
		\end{equation}
		Together with semiconcavity, this implies that $f$ is differentiable at $p$ and $Df(p)=a$.

		Choose $C>0$ so that $x\mapsto f(x)-C|x|^2/2$ is concave and the affine lower bound \eqref{eq:affine-bound} yields
		\begin{equation}\label{eq:quadratic-bound}
			0\leq f(x)-f(p)-a\cdot(x-p)\leq\frac C2|x-p|^2 \quad\text{for every }x\in\overline{B_R(0)}.
		\end{equation}
		Fix $a,b\in\mathbb R^N$, and let $p$, $q$ minimise $f(x)-a\cdot x$ and $f(x)-b\cdot x$, respectively, over $\overline{B_R(0)}$. Provided $|a|$ and $|b|$ are sufficiently small, $x=p+(b-a)/C$ belongs to $B_R(0)$ and \eqref{eq:quadratic-bound} gives
        \begin{equation}\label{eq:Df-Lip-minimisers}
        	\frac{|b-a|^2}{2C}\leq f(p)-f(q)-b\cdot(p-q)\leq\frac C2|p-q|^2.
        \end{equation}
        Fix $\eta>0$ sufficiently small, and let $K_\eta$ be the set of points that minimise $x\mapsto f(x)-a\cdot x$ on $\overline{B_R(0)}$ for some $|a|<\eta$. By \eqref{eq:Df-Lip-minimisers}, $|Df(p)-Df(q)|\leq C|p-q|$ whenever $p, q\in K_\eta$, so that $Df$ is $C$-Lipschitz on $K_\eta$ and it maps $K_\eta \cap \Nscr$ to a Lebesgue-null set. Choose $a_j\to0$ outside this image, and let $p_j$ minimise $f(p)-a_j\cdot p$ on $\overline{B_R(0)}$. Then $p_j\notin\Nscr$ because $Df(p_j)=a_j$. Finally, compactness and uniqueness of the minimum of $f$ give $p_j\to0$.
	\end{proof}

	\begin{proposition}\label{prop:pc-contact}
		Let $V$ be a finite-dimensional subspace of $C^\infty(\Gamma_0)$ containing a strictly positive function. For every sufficiently small $R\in(0,\delta)$ there are $a_j\to0$ and $p_j\to0$ such that $p_j\in B_R(0)$, the filling $\Lambda_{p_j}$ is smooth and
		\begin{equation}\label{eq:pc-contact-value}
			f(p)\geq f(p_j)+a_j\cdot(p-p_j)\qquad\forall\,p\in\overline{B_R(0)}.
		\end{equation}
	\end{proposition}

	\begin{proof}
		Fix $R\in(0,\delta)$ sufficiently small. By \Cref{lem:pc-ae}, the set $\Nscr\coloneqq\{p\in B_R(0)\mbox{ : }\Lambda_p\text{ is singular}\}$ has Lebesgue measure zero. Hence \Cref{lem:pc-jensen} gives $a_j\to0$ and $p_j\to0$ such that $\Lambda_{p_j}$ is smooth and $p_j$ minimises $p\mapsto f(p)-a_j\cdot p$ on $\overline{B_R(0)}$, which gives \eqref{eq:pc-contact-value}.
	\end{proof}

	\section{Realisation of the first min-max width after gluing}\label{sec:width-realisation}

	\begin{lemma}\label{lem:width-concentration}
		Let $M^{n+1}$ be closed and connected, let $g\in\MetRp(M)$, and let $\Sigma$ be a first min-max hypersurface as in \Cref{thm:positive-Ricci-width} for $g$, or a smooth closed connected embedded two-sided $g$-minimal hypersurface with $\Area_g(\Sigma)=\Wbf(M,g)$. Suppose that $h=e^{2u}g\in\MetRp(M)$, where $u\geq0$ and $u^{-1}(0)=\overline\Sigma$. Then $\Wbf(M,h)=\Area_h(\Sigma)=\Wbf(M,g)$. Let $k_j\in\MetRp(M)$ converge smoothly to $h$ and, for each $j$, let $S_j$ be a first min-max hypersurface as in \Cref{thm:positive-Ricci-width} for $k_j$. Then $|S_j|\to|\Sigma|$ in the sense of varifolds, $\overline{S_j}\to\overline\Sigma$ in Hausdorff distance, and the convergence is smooth and graphical with multiplicity one on compact subsets of $\Sigma$. If $E$ is either component of $M\setminus\overline\Sigma$, we can choose components $E_j$ of $M\setminus\overline{S_j}$ so that $E_j\to E$ in $L^1(M)$.
		In particular, if $\Sigma$ is smooth and nondegenerate for $h$, then for every smooth metric $k$ sufficiently close to $h$, the unique nearby $k$-minimal normal graph $\Sigma_k$ over $\Sigma$ has index one, and $|\Sigma_k|$ realises the first min-max width $\Wbf(M, k)$ and is of boundary type.
	\end{lemma}

	\begin{proof}
		Since $u=0$ and $du=0$ on $\Sigma$, the hypersurface $\Sigma$ remains minimal for $h$ and $\Area_h(\Sigma)=\Area_g(\Sigma)$. If $\Sigma$ is singular, its tangent cones have multiplicity one by \cite[Lemma 6.3]{ZhouPositiveRicci}. Since $h=g$ along $\overline\Sigma$, the tangent cones are the same for both metrics. The signed-distance sweepout in the proof of \Cref{prop:ONVP-Zhou-hypersurface} therefore gives $\Wbf(M,h)\leq\Area_h(\Sigma)$, while $h\geq g$ gives $\Wbf(M,h)\geq\Wbf(M,g)=\Area_g(\Sigma)$.

		Set $\Wbf\coloneqq\Wbf(M,g)$ and $\Wbf_j\coloneqq\Wbf(M,k_j)$. The $n$-dimensional area elements of $k_j$ converge to those of $h$ uniformly on the bundle of tangent $n$-planes, so $\Wbf_j\to\Wbf$ by \Cref{def:width}. Let $1+\varepsilon_j$ be an upper bound for the ratio of the $h$-area element to the $k_j$-area element, with $\varepsilon_j\to0$. Let $d_j$ be the signed $k_j$-distance to $\overline{S_j}$, negative on one of the two components of $M\setminus\overline{S_j}$, and set $E_{j,r}\coloneqq\{d_j<r\}$ for $r\in\R$. The sets $E_{j,r}$ sweep out $M$, so we can choose $r_j\neq0$ with $\Per_g(E_{j,r_j})>\Wbf-1/j$ by $L^1$-continuity and lower semicontinuity of perimeter. Since $k_j\to h\in\MetRp(M)$ smoothly, the constant $\rho>0$ in \eqref{eq:distance-perimeter} can be chosen independently of $j$. Applying that estimate to $S_j$ and using $g\leq h$ gives
		\begin{equation}\label{eq:width-distance-slice}
			\Wbf-1/j<\Per_g(E_{j,r_j})\leq\Per_h(E_{j,r_j})
			\leq(1+\varepsilon_j)e^{-\rho r_j^2/2}\Wbf_j
		\end{equation}
		and hence $r_j\to0$, since $\Wbf_j\to\Wbf>0$.

		Set $w\coloneqq e^{-nu}$. Every point of a nonzero level of $d_j$ is reached by a minimising normal geodesic from the regular part of $S_j$ by \cite[Lemmas 2.1 and 6.3]{ZhouPositiveRicci}. If the geodesic starts at $y\in S_j$ and ends at $x\in\{d_j=r_j\}$, then $w(x)\leq w(y)+L|r_j|$, where $L$ is a Lipschitz constant for $w$ common to all the metrics $k_j$. On each tangent $n$-plane the $g$-area element equals $w$ times the $h$-area element. Since $\partial^*E_{j,r_j}\subset\{d_j=r_j\}$ and the tangential Jacobian of the $k_j$-normal exponential map is at most one along each minimising geodesic by \cite[Corollary 3.3]{ZhouPositiveRicci}, the area formula gives
		\[
			\Per_g(E_{j,r_j})\leq(1+\varepsilon_j)
			\left(\int_{S_j}w\,d\Hcal^n_{k_j}+L|r_j|\Wbf_j\right).
		\]
		As $\Area_{k_j}(S_j)=\Wbf_j\to\Wbf$, combining this inequality with \eqref{eq:width-distance-slice} gives
		\[
			\int_{S_j}(1-w)\,d\Hcal^n_{k_j}\to0.
		\]

		Let $V$ be any subsequential varifold limit of $|S_j|$. Since $k_j\to h$ smoothly, $V$ is stationary in $(M,h)$ and $\|V\|(M)=\Wbf$. Moreover, $1-w$ is positive on $M\setminus\overline\Sigma$, so $\spt V\subset\overline\Sigma$. By the monotonicity formula, $\|V\|(B_r(x))\leq Cr^n$ for small $r$. Since $\Hcal^n(\overline\Sigma\setminus\Sigma)=0$, it follows that $\|V\|(\overline\Sigma\setminus\Sigma)=0$. The Constancy Theorem on the connected hypersurface $\Sigma$ gives $V=c|\Sigma|$, and $\|V\|(M)=\Area_h(\Sigma)$ gives $c=1$. Thus $|S_j|\to|\Sigma|$ along the full sequence. As in the proof of \Cref{prop:smooth-approximations}, monotonicity gives $\overline{S_j}\to\overline\Sigma$ in Hausdorff distance, and Allard's interior regularity theorem and elliptic regularity give smooth graphical convergence with multiplicity one on compact subsets of $\Sigma$.

		Fix a short normal segment crossing $\Sigma$ at a regular point, with endpoints $x_-\in E$ and $x_+\in M\setminus\overline E$. By graphical convergence, the segment crosses $S_j$ exactly once for all sufficiently large $j$. Hence $x_-$ and $x_+$ lie in different components of $M\setminus\overline{S_j}$. Choose $E_j$ to contain $x_-$. For $x\in E$, fix a path in $E$ from $x_-$ to $x$. By Hausdorff convergence the path avoids $\overline{S_j}$ for large $j$, so $x\in E_j$. Applying the same argument to the other component gives $\one_{E_j}\to\one_E$ almost everywhere and hence in $L^1(M)$.

		Finally, suppose that $\Sigma$ is smooth and nondegenerate for $h$.
		Since $S_j$ converges smoothly with multiplicity one on all of $\Sigma$, the implicit function theorem gives $S_j=\Sigma_{k_j}$ for all sufficiently large $j$. By \Cref{thm:positive-Ricci-width}, each $S_j$ has index one,  and $|S_j|$ realises the first min-max width and is of boundary type. The last assertion follows since the sequence $k_j\to h$ was arbitrary.
	\end{proof}
	
	\begin{remark}\label{rmk:boundary-type-concentration}
		In the setting of \Cref{lem:width-concentration}, assume that $\Sigma$ is smooth and nondegenerate for $h$. For any smooth metric $k$ sufficiently close to $h$ in $C^{2, \alpha}$ (for any fixed $0<\alpha<1$), denote by $\Sigma_k$ the unique $k$-minimal normal graph over $\Sigma$ provided by the implicit function theorem. We claim that there is a $C^\infty$ neighbourhood $\mathcal U$ of $h$ in $\MetRp(M)$ such that, for every $k\in\mathcal U$, $|\Sigma_k|$ is the unique varifold of boundary type which realises the first min-max width $\Wbf(M,k)$.

		Existence follows from \Cref{lem:width-concentration}. If uniqueness failed, there would be metrics $k_j\to h$ smoothly and first min-max varifolds $V_j\neq|\Sigma_{k_j}|$ of boundary type. By \Cref{rmk:boundary-type-distance}, $V_j=|S_j|$ with $\Area_{k_j}(S_j)=\Wbf(M,k_j)$, and the signed-distance sweepout $r\mapsto \{d_{S_j}<r\}$ constructed from $S_j$ satisfies \eqref{eq:distance-perimeter}. As in the proof of \Cref{lem:width-concentration}, choose $r_j\neq 0$ for which $\{d_{S_j}<r_j\}$ has $g$-perimeter greater than $\Wbf(M,g)-1/j$. Then \eqref{eq:width-distance-slice} gives $r_j\to0$, and the normal Jacobian estimate in the proof of \Cref{lem:width-concentration} yields $\int_{S_j}(1-e^{-nu})\,d\Hcal^n_{k_j}\to0$.
		
		Since $u>0$ off $\Sigma$, every subsequential varifold limit is supported on $\Sigma$. It is $h$-stationary and has mass $\lim_j\Wbf(M,k_j)=\Area_h(\Sigma)$, so constancy on the connected hypersurface $\Sigma$ identifies it with $|\Sigma|$. As in \Cref{lem:width-concentration}, Allard regularity and elliptic estimates now give smooth multiplicity-one graphical convergence on all of $\Sigma$. Thus $S_j=\Sigma_{k_j}$ for large $j$, which gives the required contradiction.
	\end{remark}

	Assume now that $9\leq n+1\leq11$ and $\Scal\neq\emptyset$. Equip $\Gamma_0$ with the metric induced by $\widehat g$ and let
	\[
		-\Delta_{\Gamma_0}\varpi_k=\lambda_k\varpi_k,\qquad 0=\lambda_1\leq\lambda_2\leq\cdots,
	\]
	where $(\varpi_k)$ is an orthonormal basis of $L^2(\Gamma_0)$. Let $V_N\coloneqq\operatorname{span}\{\varpi_1,\ldots,\varpi_N\}$ and denote by $P_N$ the $L^2$-orthogonal projection onto $V_N$. We take $N$ such that $V_N$ is a sum of eigenspaces and contains the constants. For $s\in(0,a)$, set
	\[
		O_s\coloneqq O\cup\Phi\bigl(\Gamma_0\times[0,s]\times\{0\}\bigr).
	\]
	Choose $\rho\in(0,a/5)$ so that $O_{5\rho}\Subset\Sigma$. For each fixed $N$, the interior fillings $\Lambda_p$ are graphs in the coordinates $\Phi$ on $\Gamma_0\times[0,5\rho]$ for all sufficiently small $|p|$, and their graph functions $u_p$ converge smoothly to zero as $p\to0$. Indeed, \Cref{lem:pc-collar} gives smooth graphical convergence on $\Gamma_0\times[0,a_1]$. If $a_1<5\rho$, the varifold convergence in the same lemma and Allard's interior regularity theorem give smooth graphical convergence on the remaining compact collar $\Phi(\Gamma_0\times[a_1/2,5\rho]\times\{0\})$.

	Choose non-negative smooth cutoffs $\chi\in C_c^\infty((\rho,4\rho))$ and $\vartheta\in C_c^\infty((-b_0,b_0))$ such that $\chi=1$ on $[2\rho,3\rho]$ and $\vartheta=1$ near zero.

	\begin{proposition}\label{prop:width-comparison}
		Let $t>0$ be sufficiently small and $N$ sufficiently large depending on $t$. Fix a parameter ball $B_R(0)$ for $V_N$ as in \Cref{prop:pc-contact}, and let $p_j\to0$ and $a_j\to0$ satisfy \eqref{eq:pc-contact-value} on $\overline{B_R(0)}$, with $\Lambda_{p_j}$ smooth. Let $k_j$ be smooth metrics on $M$ such that $k_j=\widehat g$ on $D_0$ and $k_j\to\widehat g$ smoothly. Suppose that $T_j$ is a smooth closed embedded two-sided $k_j$-minimal hypersurface such that $T_j\cap\overline D_0=\Lambda_{p_j}$ and $T_j\setminus D_0$ is a $\widehat g$-normal graph over $O$ whose graph function converges smoothly to zero. Define
		\begin{equation}\label{eq:width-collar-metric}
			\sigma_j(\Phi(x,r,z))\coloneqq t\chi(r)\vartheta(z)\bigl(z-u_{p_j}(x,r)\bigr)^2,\qquad h_j\coloneqq e^{2\sigma_j}k_j,
		\end{equation}
		for $(x,r,z)\in\Gamma_0\times(0,5\rho)\times(-b_0,b_0)$, with $\sigma_j=0$ elsewhere on $M$. Then $\Area_{h_j}(T_j)=\Wbf(M,h_j)$ for all sufficiently large $j$.
	\end{proposition}

	\begin{proof}
		Since $\sigma_j=d\sigma_j=0$ along $T_j$, the hypersurface $T_j$ remains minimal for $h_j$ and $\Area_{h_j}(T_j)=\Area_{k_j}(T_j)$. Moreover, $u_{p_j}\to0$ smoothly on $\Gamma_0\times[0,5\rho]$, so $h_j\to h_0\coloneqq e^{2\sigma_0}\widehat g$ smoothly, where $\sigma_0(\Phi(x,r,z))=t\chi(r)\vartheta(z)z^2$ on the collar and $\sigma_0=0$ elsewhere. For $t$ sufficiently small, $h_0$ has positive Ricci curvature and hence so does $h_j$ for large $j$. Let $S_j$ be the hypersurface given by \Cref{thm:positive-Ricci-width} for $h_j$, so that $\Area_{h_j}(S_j)=\Wbf(M,h_j)$. Since $\sigma_0$ vanishes on $\overline\Sigma$ and is non-negative on $M$, \Cref{lem:flow-isolation} implies that $h_0$ is conformal to $g$, agrees with $g$ on $\overline\Sigma$ and satisfies $h_0>g$ on $M\setminus\overline\Sigma$. Hence \Cref{lem:width-concentration} gives Hausdorff convergence of $\overline{S_j}$ to $\overline\Sigma$ and smooth convergence with multiplicity one on compact subsets of $\Sigma$. In particular, $S_j\setminus D_0$ is a $\widehat g$-normal graph over $O$ for large $j$, and the graph extends to $O_{4\rho}$.

		On $O_{4\rho}$, subtract the graph function of $T_j$ from that of $S_j$. Denote the difference by $w_j$ and set
		\[
			A\coloneqq O_{3\rho}\setminus O_{2\rho},\qquad d_j\coloneqq\|w_j\|_{L^2(A)},
		\]
		where the norm is computed with respect to $\widehat g$. On the graph of $S_j$ over $A$, \eqref{eq:width-collar-metric} gives $\sigma_j=tw_j^2$ for all large $j$. Since $\sigma_j\geq0$ on $M$, $e^{n\sigma_j}-1\geq n\sigma_j$, and the $k_j$-area element of the graph converges uniformly to the $\widehat g$-area element on $A$, we obtain
		\[
			\Area_{h_j}(S_j)-\Area_{k_j}(S_j)
			=\int_{S_j}(e^{n\sigma_j}-1)\,d\Hcal^n_{k_j}\geq c t d_j^2
		\]
		for some $c>0$ independent of $N$ and $j$.

		We next estimate the difference between $\Area_{k_j}(S_j)$ and $\Area_{k_j}(T_j)$. Since both graphs over $O_{4\rho}$ are $h_j$-minimal, the difference of their mean curvature equations gives a homogeneous linear elliptic equation for $w_j$. Its coefficients converge smoothly to those of the linearised mean curvature equation at $O_{4\rho}$ for $h_0$. We claim that, for every integer $m\geq0$,
		\begin{equation}\label{eq:width-band-control}
			\|w_j\|_{C^m(O_\rho)}\leq C_m d_j.
		\end{equation}
		By interior elliptic estimates it suffices to bound $\|w_j\|_{L^2(O_{3\rho})}$ by $C d_j$. If this bound failed, after passing to a subsequence the functions $w_j/\|w_j\|_{L^2(O_{3\rho})}$ would have unit $L^2(O_{3\rho})$ norm and tend to zero in $L^2(A)$. Interior estimates give a further subsequence converging smoothly on compact subsets of $\operatorname{int}O_{3\rho}$ to a solution of the limiting equation which vanishes on $\operatorname{int}A$. Since $\Sigma$ is connected and $\Gamma_0\neq\emptyset$, every component of $O_{3\rho}$ meets $\operatorname{int}A$. The limit therefore vanishes on $O_{2\rho}$ by unique continuation. Convergence to zero on $O_{2\rho}$ and in $L^2(A)$ contradicts the unit norm on $O_{3\rho}$. For fixed $t$, the limiting equation and the domains $O_s$ are independent of $N$. The same contradiction applies to any sequence of equations whose coefficients converge to these limits. Thus for each $m$ the constant $C_m$ can be chosen independently of $N$, provided $j$ is sufficiently large for the chosen $N$.

		Fix $\alpha\in(0,1)$. Let $b_j$ be the boundary value on $\Gamma_0$ of the graph function of $S_j$ and write $b_{q_j}\coloneqq P_Nb_j$ in the basis of $V_N$ used in \eqref{eq:pc-traces}. Then $w_j|_{\Gamma_0}=b_j-b_{p_j}$ and $P_N b_{p_j}=b_{p_j}$. For $s>2+\alpha+(n-1)/2$, \eqref{eq:width-band-control} gives $\|b_j-b_{p_j}\|_{H^{s+1}(\Gamma_0)}\leq C_{s+1} d_j$. In the spectral Sobolev norms, $P_N$ is a contraction on $H^s(\Gamma_0)$ and $1-P_N$ has norm at most $\varepsilon_N\coloneqq(1+\lambda_{N+1})^{-1/2}$ from $H^{s+1}(\Gamma_0)$ to $H^s(\Gamma_0)$. Hence Sobolev embedding gives
		\begin{equation}\label{eq:width-trace-projection}
			\|b_{q_j}-b_{p_j}\|_{C^{2,\alpha}(\Gamma_0)}\leq C d_j,\qquad
			\|b_{q_j}-b_j\|_{C^{2,\alpha}(\Gamma_0)}\leq C\varepsilon_N d_j.
		\end{equation}
		Since $N$ is fixed and $b_j\to0$ smoothly, we have $q_j\to0$, so $q_j\in B_R(0)$ for large $j$.

		Set $\Gamma(b)\coloneqq\{\Phi(x,0,b(x)):x\in\Gamma_0\}$. For $k$ close to $\widehat g$ in $C^{6,\alpha}(M)$ and $b$ close to zero in $C^{2,\alpha}(\Gamma_0)$, the implicit function theorem in the proof of \Cref{lem:pc-exterior} gives a unique nearby $\widehat g$-normal graph $C_k(b)$ over $O$, minimal for $k$ and with boundary $\Gamma(b)$. Taking $k$ and $b$ as parameters gives continuity of $J(k,b)\coloneqq\Area_k(C_k(b))$ and its first two derivatives in $b$. By uniqueness, $C_{\widehat g}(b_p)=C_p$. Since $h_j=k_j$ on $M\setminus D_0$, we also have
		\[
			S_j\setminus D_0=C_{k_j}(b_j),\qquad T_j\setminus D_0=C_{k_j}(b_{p_j}).
		\]

		We deform $S_j\cap D_0$ to a filling with boundary $\Gamma_{q_j}$. Choose $\zeta\in C_c^\infty((-\rho/2,\rho/2))$ equal to one near zero. Given $e\in C^{2,\alpha}(\Gamma_0)$ of sufficiently small norm, define
		\[
			Y_e(\Phi(x,r,z))\coloneqq\Phi(x,r,z+\zeta(r)\vartheta(z)e(x))
		\]
		on $\Ncal_\Gamma$ and extend $Y_e$ by the identity to $M$. As in the construction of $\Psi_p$, the diffeomorphism $Y_e$ preserves $D_0$ and sends $\Gamma(b)$ to $\Gamma(b+e)$ for $b$ sufficiently small. Set $e_j\coloneqq b_{q_j}-b_j$ and define
		\[
			A_j(s)\coloneqq\Area_{\widehat g}\bigl(Y_{s e_j}(S_j\cap D_0)\bigr)+J(k_j,b_j+s e_j),\qquad 0\leq s\leq1.
		\]
		We have $A_j(0)=\Area_{k_j}(S_j)$ because $k_j=\widehat g$ on $D_0$. The deformation $Y_{s e_j}$ is supported in $|r|<\rho/2$, where $h_j=k_j$. Hence at $s=0$ both pieces are $k_j$-minimal on the support of their variations. Since the two boundary velocities agree and the outward conormals are opposite along $\Gamma(b_j)$, the first variation gives $A_j'(0)=0$. By the tangential Jacobian formula, the second derivative of the interior area is bounded by $C\|e_j\|_{C^1}^2$, since the areas of $S_j$ are uniformly bounded. Since $D_b^2J$ is bounded near $(\widehat g,0)$, we obtain $|A_j''(s)|\leq C\|e_j\|_{C^{2,\alpha}}^2$ for $0\leq s\leq1$.

		Choose a component $F_j$ of $M\setminus\overline{S_j}$ with $F_j\to E$ in $L^1$ by \Cref{lem:width-concentration}. Near $\Gamma_0$ the trace of $Y_{e_j}(F_j)$ on $\partial D_0$ is given by $z<b_{q_j}(x)$, which is also the trace of $E_{q_j}$. On the remainder of $\partial D_0$ both traces agree with $E$ for large $j$ by Hausdorff convergence of $\overline{S_j}$ and $L^1$ convergence of $F_j$. Thus $(Y_{e_j}(F_j)\cap D_0)\cup(E_{q_j}\setminus D_0)$ is admissible in \eqref{eq:pc-relaxed} and has no perimeter on $\partial D_0$. By the definition of $\Ical$ in \eqref{eq:pc-value}, we obtain $A_j(1)\geq\Ical(q_j)+J(k_j,b_{q_j})$. Taylor's formula at zero, the previous discussion and \eqref{eq:width-trace-projection} now give
		\begin{equation}\label{eq:width-projected-area}
			\Area_{k_j}(S_j)\geq\Ical(q_j)+J(k_j,b_{q_j})-C\varepsilon_N^2d_j^2.
		\end{equation}

		It remains to compare the right-hand side with $\Area_{k_j}(T_j)$. Set $R_j(b)\coloneqq J(k_j,b)-J(\widehat g,b)$ and $\xi_j\coloneqq b_{q_j}-b_{p_j}$. For $s$ near zero, define
		\[
			B_j(s)\coloneqq\Area_{\widehat g}\bigl(Y_{s\xi_j}(\Lambda_{p_j})\bigr)+J(k_j,b_{p_j}+s\xi_j).
		\]
		The two pieces at $s=0$ form the $k_j$-minimal hypersurface $T_j$, so $B_j'(0)=0$ by the first variation. Moreover, $b_{p_j}+s\xi_j=b_{p_j+s(q_j-p_j)}$. The deformed interior is therefore admissible for this parameter after adjoining the prescribed exterior set, as above. By \eqref{eq:pc-contact-value}, we have
		\[
			B_j(s)-R_j(b_{p_j}+s\xi_j)\geq f(p_j+s(q_j-p_j))\geq f(p_j)+s a_j\cdot(q_j-p_j),
		\]
		with equality at $s=0$. The smooth function $s\mapsto B_j(s)-R_j(b_{p_j}+s\xi_j)-s a_j\cdot(q_j-p_j)$ thus has a minimum at zero. Since $B_j'(0)=0$, we obtain $DR_j(b_{p_j})[\xi_j]=-a_j\cdot(q_j-p_j)$. Since $k_j\to\widehat g$ and $b_{p_j},b_{q_j}\to0$ in $C^{2,\alpha}(\Gamma_0)$, continuity of $D_b^2J$ implies that $\|D^2R_j\|\leq\eta_j$ on the segment joining $b_{p_j}$ and $b_{q_j}$ for some $\eta_j\to0$. Using \eqref{eq:pc-contact-value} once more and Taylor's formula for $R_j$, we obtain
		\[
		\begin{aligned}
			\Ical(q_j)+J(k_j,b_{q_j})-\Area_{k_j}(T_j)
			&= f(q_j)-f(p_j)+R_j(b_{q_j})-R_j(b_{p_j})\\
			&\geq a_j\cdot(q_j-p_j)+DR_j(b_{p_j})[\xi_j]-\eta_j\|\xi_j\|_{C^{2,\alpha}}^2\\
			&\geq -C\eta_j d_j^2,
		\end{aligned}
		\]
		where the last inequality follows from \eqref{eq:width-trace-projection}. Combining this estimate with \eqref{eq:width-projected-area} and the lower bound for $\Area_{h_j}(S_j)-\Area_{k_j}(S_j)$ yields
		\[
			\Wbf(M,h_j)\geq\Area_{h_j}(T_j)+(ct-C\varepsilon_N^2-C\eta_j)d_j^2.
		\]
		Since $\varepsilon_N\to0$, we may first choose $N$ such that $C\varepsilon_N^2<ct/2$ and then take $j$ sufficiently large that $C\eta_j<ct/2$. This gives $\Wbf(M,h_j)\geq\Area_{h_j}(T_j)$. By Frankel's theorem, $T_j$ is connected. The signed-distance sweepout through $T_j$ in $(M,h_j)$ gives the reverse inequality, as in the proof of \Cref{prop:ONVP-Zhou-hypersurface}.
	\end{proof}

	\section{Generic regularity and uniqueness of first min-max hypersurfaces}
	We now prove \Cref{thm:conditional} by a gluing argument following \cite[Proposition 4.1]{CLS}. We shall use the smooth approximations from \Cref{prop:smooth-approximations} in place of the local desingularisations used in \cite{CLS}. If $M$ is disconnected, it suffices to work on one connected component and extend the conformal factors by zero on the remaining components.
	
	\begin{proposition}\label{prop:gluing}
		Let $g\in\MetRp(M^{n+1})$, suppose $n+1\geq8$, and assume
		\Cref{conj:plateau-equivariant} holds in (ambient) dimension $n+1$. There are an open set $W\Subset \pi(D)\setminus\Scal$, smooth functions $f_j\in C^\infty(M)$ with $\spt f_j\subset W$ and $f_j \to 0$ in $C^\infty(M)$, and nonempty smooth closed embedded two-sided hypersurfaces $\Sigma_j$ such that $\Sigma_j=\Sigma$ outside $\pi(D)$ with the property that each $\Sigma_j$ is minimal for the conformal metric $g_j\coloneqq e^{2f_j}g$. 
	\end{proposition}
	
	\begin{remark}
		Notice that, clearly, as $f_j\to 0$ smoothly, for all large $j$, the metric $g_j$ lies in $\MetRp(M)$.
	\end{remark}
	
	\begin{proof}
		If $\Scal=\emptyset$, we can clearly take $f_j= 0$ and $\Sigma_j= \Sigma$ for all $j$. Otherwise, let $T_j$ be as in \Cref{prop:smooth-approximations} and choose smooth domains $D_-, D_+$ such that
		\begin{equation}\label{eq:gluing-domains}
			\widetilde \Scal \Subset D_-\Subset D_+\Subset D
		\end{equation}
		by sliding $\partial D$ inward in a small collar of $\widetilde{\Sigma}$ where  $T_j$ converge smoothly for all sufficiently large $j$. Since $\Gamma_j$ converges to $\Gamma\subset \partial D$, then we have $\Gamma_j\cap \overline{D}_+=\emptyset$ for all large $j$. When $q=2$, make all the choices $D_-$, $D_+$, $A$, and $\chi$ $\tau$-invariant. Notice that, since $\partial D$ is transverse to $\widetilde{\Sigma}$ by construction,  we can choose $D_-, D_+$ so that both $\partial D_-, \partial D_+$ are transverse to $\widetilde{\Sigma}$.
		
		Let $A'=\widetilde{\Sigma}\cap (\overline{D}_+\setminus D_-)$ and choose a slightly larger $A$ such that $A'\Subset A\Subset \widetilde \Sigma\cap D$. In a sufficiently small tubular neighbourhood of $A$, by smooth multiplicity-one convergence $\spt T_j=\graph_A u_j$ for some smooth function $u_j\to 0$ in $C^\infty(\bar A)$. Choose a smooth ($\tau$-invariant, when $q=2$) cutoff $\chi\in C^\infty_c(D_+)$ such that $0\leq \chi\leq 1$ and $\chi\equiv 1$ on a neighbourhood of $\overline{D}_-$. Then $\nabla\chi$ is supported in $D_+\setminus\overline{D}_-$, and its restriction to $\widetilde\Sigma$ is supported in $A'$.
		
		Set $v_j\coloneqq \chi u_j$ and denote its normal graph by $G_j = \graph_Av_j$. For sufficiently large $j$, define
		\begin{equation}\label{eq:gluing-hypersurface}
			\widetilde\Sigma_j\coloneqq \bigl(\widetilde\Sigma\setminus\overline{D}_+\bigr) \cup G_j \cup\bigl(\spt T_j\cap D_-\bigr),
		\end{equation}
		and note that this union is smooth across the two interfaces $\Gamma_\pm = \widetilde\Sigma\cap\partial D_\pm$. Indeed, near $\Gamma_+$, the cutoff $\chi$ is identically zero, so $v_j=0$ and $G_j$ coincides with the original hypersurface; near $\Gamma_-$, the cutoff $\chi$ is identically one, so $v_j=u_j$ and $G_j$ coincides with $\spt T_j$. The orientations agree on the overlaps by convergence in the sense of currents. In the case $q=2$, recall $\tau_\#T_j=-T_j$ and the outward normal of $\widetilde{E}$ is preserved by $d\tau$. Hence, $u_j\circ\tau=u_j$, so $\tau_\#\cur{\widetilde{\Sigma}_j}=-\cur{\widetilde{\Sigma}_j}$. Also, $\tau$ reverses both the ambient and the hypersurface orientations, so it preserves the induced unit normal. The quotient is therefore a smooth closed embedded two-sided hypersurface $\Sigma_j\subset M$, which is nonempty because it agrees with $\Sigma$ on $\Sigma\cap U$.
		
		Finally, by construction  $\widetilde\Sigma_j\setminus\overline{D}_+=\widetilde\Sigma\setminus\overline{D}_+$ and $\widetilde\Sigma_j\cap D_-=\spt T_j\cap D_-$, so $\widetilde\Sigma_j\setminus\overline{D}_+$ and $\widetilde\Sigma_j\cap D_-$ are minimal for $\widetilde{g}=\pi^*g$, and their projections are minimal for $g$.
		Let $\nu_j$ be the global unit normal induced by the orientations
		above, and let $H_j:=\operatorname{div}_{\Sigma_j}\nu_j$ be the
		corresponding unnormalised scalar mean curvature. In particular, $H_j$ vanishes identically outside a tubular neighbourhood of $\pi(A')$, where it tends to 0 in $C^\infty$ as $j\to \infty$. We now correct this by the conformal construction in \cite[proof of Proposition 4.1]{CLS}. By smooth graphical
		convergence in a neighbourhood of $\overline A$, there exists $\rho>0$ independent of $j$, such that
		\[
		\Phi_j:\pi(G_j)\times(-\rho,\rho)\to M,
		\quad
		\Phi_j(x,t)=\exp_x^g(t\nu_j(x)),
		\]
		is a diffeomorphism onto its image. Let $\rho$ be small enough that for all $j$ the image $\Phi_j(\pi(G_j)\times(-\rho,\rho))$ is contained in a fixed open set $W\Subset\pi(D)\setminus\Scal$ and intersects $\Sigma_j$ precisely in $\pi(G_j)$.
		
		As in \cite[proof of Proposition 4.1]{CLS}, choose $\zeta\in C^\infty_c((-\rho,\rho))$ with $\zeta(0)=0$ and $\zeta'(0)=1$, and define
		\begin{equation}
			f_j(\Phi_j(x,t))\coloneqq-\frac{1}{n}H_j(x)\zeta(t).
		\end{equation}
		Set $f_j=0$ on $M\setminus\operatorname{im}\Phi_j$. This extension is smooth because $H_j$ vanishes near the tangential boundary of $\pi(G_j)$ and $\zeta$ is compactly supported in $(-\rho,\rho)$. Moreover, by definition $\spt f_j\subset W$ and $f_j\to 0$ in $C^\infty(M)$ since $H_j \to 0$ smoothly. Notice that along $\Sigma_j$ we have $f_j=0$ and $\partial_{\nu_j}f_j=-H_j/n$. Therefore, if we let $g_j\coloneqq e^{2f_j}g$, the conformal transformation law gives
		\[
		H_{g_j}(\Sigma_j) =e^{-f_j}(H_j+n\nu_j(f_j))=0, 
		\]
		and $\Sigma_j$ is minimal for $g_j$, as required.	
	\end{proof}
	
	Finally, nondegeneracy comes from the following simple result about the Jacobi operator, which follows from \cite[Proposition 2.3]{IMNDensity}.
	\begin{lemma}\label{lem:non-degenerate-conformal}
		Let $\Sigma_0$ be a smooth closed embedded two-sided minimal hypersurface in a closed Riemannian manifold $(N^{n+1}, \mathrm{g})$. For every integer $k\geq 0$ and every $\varepsilon>0$ there is a smooth function $\phi\in C_c^\infty(N)$ such that $\|\phi\|_{C^k}\leq \varepsilon$ and $\Sigma_0$ is minimal and nondegenerate in $(N, e^{2\phi}\mathrm{g})$.
	\end{lemma}
	
	We can now give the proof of \Cref{thm:conditional}.
	
	\begin{proof}[Proof of \Cref{thm:conditional}]
		Fix $g\in\MetRp(M)$ and assume \Cref{conj:plateau-equivariant} holds in (ambient)
		dimension $n+1$. Let $\Sigma$ be as in
		\Cref{thm:positive-Ricci-width}. If $\Scal=\emptyset$, set
		$g_j=g$ and $\Sigma_j=\Sigma$. Otherwise $n+1\geq8$, and
		\Cref{prop:gluing} gives, after discarding finitely many terms,
		smooth metrics $g_j\in\MetRp(M)$, all conformal to $g$ and
		converging smoothly to $g$, together with nonempty smooth closed
		embedded two-sided $g_j$-minimal hypersurfaces $\Sigma_j$. Apply \Cref{lem:non-degenerate-conformal} with $(N, \mathrm{g})=(M, g_j)$, $k=j$, $\varepsilon=j^{-1}$ and $\Sigma_0=\Sigma_j$ to obtain, after again discarding finitely many terms, new metrics $\{\hat g_j\}\subset \MetRp(M)$, all conformal to $g$ and converging smoothly to $g$, such that $\Sigma_j$ is minimal and nondegenerate in $(M, \hat g_j)$. This proves density.
		
		Openness follows from the implicit function theorem. Indeed, let $\Sigma$ be a nonempty smooth closed embedded two-sided nondegenerate minimal hypersurface in $(M, g)$ and consider normal graphs over $\Sigma$. The linearisation at the zero graph is $-L_\Sigma$, which has trivial kernel since $\Sigma$ is nondegenerate. Then, the implicit function theorem gives a nearby nondegenerate minimal hypersurface for every sufficiently close smooth metric. Two-sidedness persists as the nearby hypersurface is a graph over $\Sigma$, and positive Ricci curvature persists for close enough (e.g., in $C^2$) smooth metrics. This concludes the proof of openness.
	\end{proof}

	\begin{proof}[Proof of \Cref{thm:main}]
		Assume first that $M$ is connected. Fix $g\in\MetRp(M)$ and a $C^\infty$ neighbourhood $\mathcal U$ of $g$. We first find $h\in\mathcal U\cap\MetRp(M)$ conformal to $g$ and a smooth closed connected embedded two-sided $h$-minimal hypersurface $T$ with $\Area_h(T)=\Wbf(M,h)$. Let $\Sigma$ be the index-one minimal hypersurface supplied by \Cref{thm:positive-Ricci-width}, and set $\Scal=\overline\Sigma\setminus\Sigma$. If $\Scal=\emptyset$, take $h=g$ and $T=\Sigma$.

		Suppose now that $\Scal\neq\emptyset$, and fix the metric $\widehat g$ supplied by \Cref{lem:flow-isolation}, sufficiently close to $g$ that $\widehat g\in\mathcal U$. For each of the spaces $V_N$ in \Cref{sec:width-realisation}, choose a sequence $p_j\to0$ as in \Cref{prop:pc-contact} and set $I_j=\Lambda_{p_j}$ and $O_j=C_{p_j}$. For fixed $N$, the graph functions $u_{p_j}$ and $w_{p_j}$ converge smoothly to zero on $\Gamma_0\times[0,4\rho]$ and $O$, respectively, by the choice of $\rho$ in \Cref{sec:width-realisation} and by \Cref{lem:pc-exterior}.

		Choose $r_1\in(0,\rho)$. Denote the pullback of $w_{p_j}$ under $(x,r)\mapsto\Phi(x,r,0)$ by $u_{O,j}$, and define the exterior collar
		\begin{equation}
			A_{O,j}\coloneqq
			\{\Phi(x,r,u_{O,j}(x,r)):x\in\Gamma_0,\ -r_1\leq r\leq0\}.
		\end{equation}
		Using a fixed continuous extension operator, extend the interior graph function $u_{p_j}$ to a smooth function $\widetilde u_{I,j}$ on $\Gamma_0\times[-r_1,4\rho]$. Since $u_{p_j}\to0$ smoothly, we also have $\widetilde u_{I,j}\to0$ smoothly. Choose $\beta\in C^\infty([-r_1,0])$ with $0\leq\beta\leq1$, equal to zero near $-r_1$ and to one near zero, and define
		\begin{equation}
			v_j(x,r)\coloneqq
			\beta(r)\widetilde u_{I,j}(x,r)
			+(1-\beta(r))u_{O,j}(x,r)
			\qquad\forall\,(x,r)\in\Gamma_0\times[-r_1,0].
		\end{equation}

		Define $F_j:O_j\to M$ by
		\begin{equation}
			F_j\bigl(\Phi(x,r,u_{O,j}(x,r))\bigr)
			\coloneqq\Phi(x,r,v_j(x,r))
			\qquad\forall\,(x,r)\in\Gamma_0\times[-r_1,0],
		\end{equation}
		and by the identity on $O_j\setminus A_{O,j}$. Since $v_j=u_{O,j}$ near $r=-r_1$, the map $F_j$ is smooth. Moreover, $v_j(x,0)=b_{p_j}(x)$, so $F_j$ fixes $\Gamma_{p_j}$. Define
		\begin{equation}
			T_j\coloneqq I_j\cup F_j(O_j).
		\end{equation}
		Near $r=0$, the function $v_j$ agrees with the smooth extension $\widetilde u_{I,j}$ of the interior graph. Hence $T_j$ is smooth across $\Gamma_{p_j}$. Since $F_j$ preserves the coordinate $r$ on $A_{O,j}$ and the graph functions converge smoothly to zero, $T_j$ is a smooth closed embedded hypersurface for all sufficiently large $j$. The normals pointing out of $G_{p_j}$ extend across the modified exterior graph, so $T_j$ is two-sided. Denote the resulting $\widehat g$-unit normal by $\nu_j$, and define
		\begin{equation}
			H_j\coloneqq\operatorname{div}_{T_j}\nu_j.
		\end{equation}
		Since $I_j$ and $O_j$ are minimal, we have $\spt H_j\subset F_j(A_{O,j})$.

		To keep the metric equal to $\widehat g$ on $D_0$, we make the conformal change on the exterior side of $\partial D_0$. For $x\in\Gamma_0$, $-r_1<r<0$ and $|z|<b_0$, define
		\begin{equation}
			y_j(x,r)\coloneqq\Phi(x,r,v_j(x,r)),\qquad
			Z_j(\Phi(x,r,z))\coloneqq z-v_j(x,r).
		\end{equation}
		Since $Z_j$ vanishes on the graph of $v_j$ and $\partial_z(Z_j\circ\Phi)=1$, we have $dZ_j(\nu_j)\neq0$ there. Choose $\zeta\in C_c^\infty((-b_0,b_0))$ equal to one near zero, and set
		\begin{equation}
			\omega_j(\Phi(x,r,z))\coloneqq
			-\frac{H_j(y_j(x,r))}{n\,dZ_j(\nu_j)(y_j(x,r))}
			\bigl(z-v_j(x,r)\bigr)\zeta(z).
		\end{equation}
		Extend $\omega_j$ by zero to the remainder of $M$. Since $T_j$ agrees with $O_j$ near $r=-r_1$ and $H_j$ vanishes on $I_j$, the function $H_j\circ y_j$ vanishes near $r=-r_1$ and to all orders at $r=0$. Thus the extension is smooth and $\omega_j=0$ on $D_0$. Smooth convergence of the graphs gives $H_j\circ y_j\to0$ smoothly and bounds $|dZ_j(\nu_j)|$ away from zero, so $\omega_j\to0$ in $C^\infty(M)$. Along $T_j$, we have $\omega_j=0$ and $\nu_j(\omega_j)=-H_j/n$. Therefore, for $k_j\coloneqq e^{2\omega_j}\widehat g$, the conformal transformation law gives
		\begin{equation}
			H_{T_j,k_j}=e^{-\omega_j}\bigl(H_j+n\nu_j(\omega_j)\bigr)=0.
		\end{equation}
		Hence $T_j$ is $k_j$-minimal, $k_j=\widehat g$ on $D_0$ and $k_j\to\widehat g$ smoothly.

		For $t>0$ sufficiently small, the limit $h_0$ of the metrics in \eqref{eq:width-collar-metric} belongs to $\mathcal U\cap\MetRp(M)$, since $h_0\to\widehat g$ smoothly as $t\to0$. Fix such a $t$ and take $N$ as in \Cref{prop:width-comparison}. Then, for sufficiently large $j$, we have $h_j\in\mathcal U\cap\MetRp(M)$ and $\Area_{h_j}(T_j)=\Wbf(M,h_j)$. Since $T_j$ remains minimal for $h_j$, Frankel's theorem gives connectedness. We can therefore take $h=h_j$ and $T=T_j$.

		Let $s$ be the signed $h$-distance to $T$ in a tubular neighbourhood of $T$. Choose $\psi\in C^\infty(M)$ positive on $M\setminus T$ and equal to $s^2/(2n)$ near $T$, and set $h_\lambda\coloneqq e^{2\lambda\psi}h$. Along $T$, the function $\psi$ and its first derivatives vanish, while $\Hess_h\psi=\nu^\flat\otimes\nu^\flat/n$, where $\nu$ is an $h$-unit normal to $T$. Therefore the conformal change preserves the induced metric and the second fundamental form of $T$, and the conformal transformation law for Ricci curvature gives
		\begin{equation}
			\Ric_{h_\lambda}(\nu,\nu)=\Ric_h(\nu,\nu)-\lambda,\qquad
			-L_{T,h_\lambda}=-L_{T,h}+\lambda.
		\end{equation}
		Since $-L_{T,h}$ has discrete spectrum, we may choose $\lambda>0$ arbitrarily small such that $T$ is nondegenerate for $h_\lambda$ and $h_\lambda\in\mathcal U\cap\MetRp(M)$. We can now apply \Cref{lem:width-concentration} with reference metric $h$, since $\psi^{-1}(0)=T$ and $\Area_h(T)=\Wbf(M,h)$. Thus, for every metric sufficiently close to $h_\lambda$, the nearby minimal graph over $T$ realises the first min-max width with multiplicity one and has index one. The graph is connected and two-sided, and remains nondegenerate by continuity of the Jacobi eigenvalues. The union $\Gscr(M)$ of the open neighbourhoods obtained in this way is dense in $\MetRp(M)$, since every $g$ admits such an $h_\lambda$ in its conformal class in every $C^\infty$ neighbourhood $\mathcal U$.

		Finally, if $M$ has connected components $M_1,\ldots,M_k$, set $\Gscr(M)\coloneqq\prod_{i=1}^k\Gscr(M_i)$. This is an open dense subset of $\MetRp(M)$, and we obtain conformal approximations on $M$ by choosing them on each component. Restricting a sweepout of $M$ to each $M_i$, and conversely sweeping out the components successively, gives
		\begin{equation}
			\Wbf(M,g)=\max_{1\leq i\leq k}\Wbf(M_i,g|_{M_i})
		\end{equation}
		by \Cref{def:width}. For $g\in\Gscr(M)$, the hypersurface on any component attaining the maximum therefore realises the first min-max width $\Wbf(M,g)$ with multiplicity one, as required.
	\end{proof}
	
	\begin{corollary}\label{cor:unique-boundary-type}
		If $M$ is connected, the open dense set $\Gscr$ in \Cref{thm:main} can be chosen so that, for each $g\in\Gscr$, the multiplicity-one varifold $|\Sigma_g|$ induced by the smooth minimal hypersurface in \Cref{thm:main} is the unique stationary integral varifold of boundary type which realises the first min-max width.
	\end{corollary}
	
	\begin{proof}
		For each metric $h_\lambda=e^{2\lambda\psi}h$ constructed in the proof of \Cref{thm:main}, shrink the neighbourhood of $h_\lambda$ so that \Cref{rmk:boundary-type-concentration} applies with initial metric $h$, $u=\lambda \psi$ and $\Sigma=T$. For every metric $k$ in this neighbourhood, let $T_k$ denote the unique nearby $k$-minimal normal graph over $T$. By \Cref{lem:width-concentration}, $|T_k|$ realises the first min-max width $\Wbf(M, k)$ and is of boundary type. By \Cref{rmk:boundary-type-concentration}, it is the unique such varifold. The union of these neighbourhoods is still open and dense in $\MetRp(M)$ and retains the conformal approximation property of \Cref{thm:main}.
	\end{proof}
	
	\begin{remark}\label{rmk:uniqueness-without-boundary-type}
		If, for instance, $M$ is simply connected or $\pi_1(M)$ has odd order, then the qualification \emph{of boundary type} in \Cref{cor:unique-boundary-type} can be omitted and for all $g\in \Gscr$, the varifold $|\Sigma_g|$ is the unique stationary integral varifold which realises the first min-max width $\Wbf(M, g)$. 
		More generally, it suffices that every mod~$2$ integral $n$-cycle be null-homologous. This condition is automatic when $H^1(M;\Z_2)=0$, since $H_n(M;\Z_2)\cong H^1(M;\Z_2)$ by Poincar\'e duality.
		
		Fix $g\in \Gscr$ and let $V$ realise the first min-max width $\Wbf(M, g)$ in the sense of \Cref{def:first-width-realiser}. It suffices to show that $V$ is of boundary type. By regularity and the singular Frankel theorem, as in \Cref{rmk:boundary-type-distance}, $V=m|\Sigma|$ for some connected optimally regular minimal hypersurface $\Sigma$ and some positive integer $m$.
		
		Consider the multiplicity-one mod~$2$ chain $T=\cur{\Sigma}_2$.
		Since $\spt\partial T\subset\sing \Sigma$ and $\Hcal^{n-1}(\sing \Sigma)=0$ by optimal regularity, it follows from
		\cite[Theorem~3.1]{WhiteDeformation} that $\partial T=0$. The homological assumption gives $T=\partial E$ for some $E\in\Ccal(M)$. Thus $\Sigma$ is two-sided, as in \Cref{rmk:boundary-type-distance}. The signed-distance comparison in \Cref{rmk:boundary-type-distance}
		then gives $m=1$ and, after volume reparametrisation, an ONVP sweepout through $E$ satisfying \eqref{eq:away-from-max}. By \Cref{rmk:Ricci-unstable}, $\Sigma$ admits an unstable variation supported away from $\sing\Sigma$. The proof of \Cref{prop:minimisation-near-S} then implies that $E$ is perimeter-minimising near $\sing\Sigma$. Arguing as in the proof of the last assertion of \Cref{thm:positive-Ricci-width}, we conclude that $V=|\partial E|$ is of boundary type. Hence $V=|\Sigma_g|$ by \Cref{cor:unique-boundary-type}.
	\end{remark}
	
\begin{remark}\label{rmk:one-sided-allen-cahn}
	Let $M$ be connected and let $g\in\Gscr$ be as in \Cref{cor:unique-boundary-type}. We no longer assume that $H_n(M;\Z_2)=0$. Suppose that $V\neq|\Sigma_g|$ also realises the first min-max width $\Wbf(M,g)$. By \Cref{cor:unique-boundary-type}, $V$ cannot be of boundary type.
	
	As in \Cref{rmk:uniqueness-without-boundary-type}, write $V=m|\Sigma|$ for some connected optimally regular minimal hypersurface $\Sigma$ and some positive integer $m$, and consider the multiplicity-one mod~$2$ cycle $T=\cur{\Sigma}_2$. Observe that $T$ represents a nonzero class in $H_n(M;\Z_2)$. Indeed, if $T=\partial E$ for some $E\in\Ccal(M)$, the argument in \Cref{rmk:uniqueness-without-boundary-type} would imply that $V$ is of boundary type.
	
	In particular, $\Sigma$ is one-sided, since otherwise the separation argument in the proof of \Cref{prop:ONVP-Zhou-hypersurface} would give $T=\partial E$ for either connected component $E$ of $M\setminus\overline\Sigma$. Moreover, the strict inequality
	\[
	m\Hcal^n(\Sigma)=\Wbf(M,g)<2\Hcal^n(\Sigma)
	\]
	used in \Cref{rmk:boundary-type-distance} implies that $m=1$. Thus the only possibility left open by \Cref{cor:unique-boundary-type} is that a one-sided, possibly singular minimal hypersurface occurring with multiplicity one also realises the first min-max width.
	
	Notice that any sequence of boundaries converging to $|\Sigma|$ as varifolds must necessarily exhibit cancellation modulo~$2$ (cf.\ \cite[proof of Proposition~6.5, p.~503]{MNIndex1} and the discussion preceding \cite[Proposition~4.10]{MNIndex2}). More precisely, if $F_j\in\Ccal(M)$ are such that $|\partial F_j|\to|\Sigma|$ in the sense of varifolds, then $\partial F_j\to0$ in flat distance. Indeed, by BV compactness and lower semicontinuity, every subsequential flat limit of $\partial F_j$ is a boundary supported on $\overline\Sigma$. Since $\Sigma$ is connected and $\Hcal^n(\sing\Sigma)=0$, the mod~$2$ Constancy Theorem implies that the only possible limits are $0$ and $T$. The latter is excluded since $T$ is not null-homologous.
	
	Such cancellation cannot occur in Bellettini's Allen--Cahn min-max construction. Indeed, suppose that the varifolds associated with a sequence of Allen--Cahn min-max critical points $u_{\varepsilon_j}$, with $\varepsilon_j\downarrow0$, converge to $|\Sigma|$. After passing to a subsequence, $u_{\varepsilon_j}$ converges in $L^1(M)$ to a function $u_\infty\in\BV(M;\{-1,1\})$. By multiplicity-one convergence, the set $E=\{u_\infty=1\}$ satisfies
	\[
	|\partial E|=|\Sigma|
	\]
	(see \cite[Section~8, immediately before Remark~8.1]{BellettiniMultiOne}). Consequently, $T=\partial E$, contradicting the nontriviality of the homology class of $T$.
\end{remark}

	\begin{corollary}[Critical sets of minimising sequences]\label{cor:critical-sets}
	Let $M$ be connected and let $g\in\Gscr$ be as in \Cref{cor:unique-boundary-type}. Then
	\begin{enumerate}[label=\textup{(\roman*)}]
		\item $|\Sigma_g|\in\Cbf(\{\Omega_i\})$ for every minimising sequence of sweepouts $\{\Omega_i\}$.
		\item There exists a minimising sequence of sweepouts $\{\widetilde\Omega_i\}$ with $\Cbf(\{\widetilde\Omega_i\})=\{|\Sigma_g|\}$.
	\end{enumerate}
\end{corollary}

\begin{proof}
Assertion (i) follows from the deformation argument of Marques--Neves \cite[Section~7]{MNIndex2}. Starting from an arbitrary minimising
sequence, one can deform its discretisation, keeping the metric fixed, so that the boundaries of any sequence of slices of the deformed sweepouts whose perimeters tend to $\Wbf$ converge flatly to $\cur{\Sigma_g}_2$. The key point is that, by tracing these slices back through the deformation, it is possible to find slices of the original sweepouts whose boundaries also converge flatly to $\cur{\Sigma_g}_2$.
Since $\Mbf(\cur{\Sigma_g}_2)=\Wbf$ and the original sequence is minimising, the corresponding varifolds converge to $|\Sigma_g|$, as desired.

The deformed sequence constructed in the proof of (i) has critical set $\{|\Sigma_g|\}$, which also proves (ii).
Alternatively, (ii) follows directly by repeating the signed-distance sweepout through $\Sigma_g$ constructed in \Cref{prop:ONVP-Zhou-hypersurface}. Indeed, by \eqref{eq:away-from-max}, every sequence of parameters along
which the perimeters tend to $\Wbf$ converges to $x_*$. The corresponding boundaries are therefore smooth parallel hypersurfaces and converge to $\Sigma_g$ with multiplicity one.
\end{proof}
	
	\begin{proof}[Proof of \Cref{thm:higher-dimensional}]
		Let $\varepsilon_n>0$ be the constant in \Cref{thm:equivariant-Plateau}. Fix $g\in\MetRp(M)$ and let $\Sigma$ be as in \Cref{thm:positive-Ricci-width}. If $\Scal=\emptyset$, take $f_j=0$ and $\Sigma_j=\Sigma$ for all $j$.
		
		Suppose therefore that $\Scal\neq\emptyset$, and let $T$ be the uniquely minimising current from \Cref{prop:unique-minimiser}. Apply \Cref{thm:equivariant-Plateau} to obtain boundaries $\Gamma_j=\Psi_j(\Gamma)$, with $\Psi_j\to\mathrm{id}$ smoothly, such that every area-minimiser $T_j$ for $\cur{\Gamma_j}$ has multiplicity one and satisfies
		\[
		\dim_{\Hcal}\sing T_j\leq n-10-\varepsilon_n.
		\]
		When $q=2$, we can assume the maps $\Psi_j$ commute with $\tau$. As in the proof of \Cref{prop:smooth-approximations}, apply \Cref{lem:equivariant-minimiser} with $S_j=(\Psi_j)_\#T$ to choose $T_j$ satisfying $\tau_\#T_j=-T_j$ and the same dimension estimate on the singular set, since \Cref{thm:equivariant-Plateau} applies to every minimiser for the boundary $\cur{\Gamma_j}$.
		
		As in the proof of \Cref{prop:smooth-approximations}, $T_j\to T$ in flat distance and $\Mbf(T_j)\to\Mbf(T)$; the supports converge in Hausdorff distance, and the convergence is smooth and graphical with multiplicity one on compact subsets of $\reg T\setminus\spt\partial T$.
		
		Choose smooth domains
		\[
		\widetilde\Scal\Subset D_-\Subset D_+\Subset D
		\]
		as in the proof of \Cref{prop:gluing}, invariant under $\tau$ when $q=2$, and let 
		\[
		A'=\widetilde\Sigma\cap(\overline D_+\setminus D_-)\Subset\reg T\setminus\spt\partial T.
		\]
		For all sufficiently large $j$, the supports of $T_j$ are smooth single graphs over $\widetilde\Sigma$ in a fixed neighbourhood of $A'$, converging smoothly to $\widetilde{\Sigma}$.
		We repeat the cutoff construction in the proof of \Cref{prop:gluing}, using the annulus $A$ and cutoff $\chi$ chosen there to interpolate between $\reg T_j\cap D_-$ and $\widetilde\Sigma\setminus\overline D_+$. The pieces agree in neighbourhoods of both interfaces, so the resulting hypersurface $\widetilde\Sigma_j$ is smooth there. Notice that the closure of $\widetilde{\Sigma}_j$ is precisely $\widetilde\Sigma_j\cup(\sing T_j\cap D_-)$ and the orientations agree on the overlaps. When $q=2$, notice that $\tau$ reverses both the ambient and hypersurface orientations, so the induced unit normal descends to the quotient. Hence $\Sigma_j=\pi(\widetilde\Sigma_j)$ has embedded two-sided regular part and closed support. It is nonempty because it coincides with $\Sigma$ on $\Sigma\cap U$. Furthermore, $\sing\Sigma_j\subset \pi(\sing T_j\cap D_-)$, and
		\[
		\dim_{\Hcal}\sing\Sigma_j\leq n-10-\varepsilon_n.
		\]
		
		Applying the conformal change of metric constructed in the proof of \Cref{prop:gluing}, we obtain smooth functions $f_j\to0$ in $C^\infty(M)$,  supported near the gluing region, such that $\Sigma_j$ is minimal on its regular part for $g_j=e^{2f_j}g$.
		Near each singular point, $f_j=0$. After lifting to $\widetilde M$, the associated varifold therefore coincides locally with $|T_j|$ in the original metric $\widetilde g$. Since $T_j$ is area-minimising and its boundary lies outside this neighbourhood, $|T_j|$ is stationary there. Stationarity descends through the local isometry $\pi$ and, together with minimality on the regular part, proves that the multiplicity-one varifold associated with $\Sigma_j$ is stationary in $(M,g_j)$.
		Since $g_j\to g$ smoothly, for all sufficiently large $j$, the metric $g_j$ lies in $\MetRp(M)$. This concludes the proof.
	\end{proof}
	
	\appendix
	\crefalias{section}{appendix}
	\section{Comparison with the Almgren--Pitts width}\label{ap:equality-widths}
	
	Throughout this appendix, let $(M^{n+1}, g)$ be a closed connected Riemannian manifold with $n\geq 2$, and let $G$ be either $\mathbb{Z}$ or $\mathbb{Z}/p\mathbb{Z}$ for an integer $p\geq 2$.
	Recall for convenience our definition of sweepout (\Cref{def:sweepout}) and of the width (\Cref{def:width}).
	
	\LetLtxMacro{\SavedAppendixLabel}{\label}
	\sweepout*
	\width*
	\GlobalLetLtxMacro{\label}{\SavedAppendixLabel}
	
	We follow \cite[Chapter 4]{Pitts} for the basic Almgren--Pitts definitions (cf. also \cite[Section 4]{ZhouPositiveRicci} for the case of integer coefficients). In particular, we use the definitions of fineness, discrete homotopy and width, which Pitts refers to as the critical level.
	We denote by $\Zcal_n(M;G)$ the component of the zero cycle in the space of $G$-valued flat $n$-cycles of finite mass, by $\Mbf$ the mass norm, and by $\Fcal$ the flat norm. We shall tacitly assume the topology on $\Zcal_n(M;G)$ is the one induced by $\Fcal$ as in \cite{Pitts}, unless the mass-norm topology is explicitly indicated.
	
	We furthermore recall the Almgren isomorphism (\cite[Theorem 4.6]{Pitts} and \cite[Theorem 7.5]{AlmgrenHomCycles} for the case of integer coefficients). This states that there is an isomorphism of groups $$H_{m+k}(M,G)\cong \pi_k(\Zcal_m(M;G),\{0\})\cong \pi_k^\#(\mathcal Z_m(M;\Mbf;G),\{0\})$$
	for $k\geq 1$.
	
	Here $\pi_k^\#(\mathcal Z_m(M;\Mbf;G),\{0\})$ denotes the set of all $(k,\Mbf)$-homotopy classes of mappings into $(\Zcal_m(M;G),\{0\})$, following \cite[Section 4.1(2)]{Pitts}. We shall take $m=n$, $k=1$ and $G=\Z_2$. Since $M$ is connected, $H_{n+1}(M;\Z_2)\cong\Z_2$ is generated by the fundamental class $[M]_2$.
	
	For $E\in \Ccal(M)$, write $\cur{E}_2$ for its induced top-dimensional mod~2 chain and $\partial E$ for the $n$-cycle $\partial\cur{E}_2$. Then, after this identification, 
	\begin{equation}
		\Zcal_n(M;\Z_2)=\{\partial E: E\in \Ccal(M)\}.
	\end{equation}
	We write $F_M$ for the Almgren map inducing the isomorphism between  $\pi_1^\#(\mathcal Z_n(M;\Mbf;G),\{0\})$ and $H_{n+1}(M,G)$. 
	
	
	Let $\Pi$ denote the unique discrete $(1, \Mbf)$-homotopy class satisfying
	\begin{equation}
		F_M(\Pi)=[M]_2.
	\end{equation}
	Recall that its Almgren--Pitts width is defined by 
	\begin{equation}\label{eq:AP-width}
		\Wbf_{\mathrm{AP}}(M,g;\Z_2)\coloneqq \Lbf(\Pi)=\inf_{\{\phi_i\}\in \Pi}\limsup_i \max_{x\in\dmn \phi_i }\Mbf(\phi_i(x)).
	\end{equation}
	In other words, it is the critical level of the homotopy class $\Pi$.
	
	We shall also use two interpolation results: the continuous-to-discrete result \cite[Theorem~5.1]{ZhouPositiveRicci}, which, given an $\mathcal F$-continuous map $[0,1]\to  (\Zcal_n(M;\Z_2), \{0\})$ with mass bounded above, produces a $(1, \Mbf)$-homotopy sequence with fineness going to 0 and mass controlled by the original upper bound (up to an error going to 0), and the discrete-to-continuous result \cite[Theorem~2.11 and Appendix B]{LMNWeyl}, which constructs an $\Mbf$-continuous map out of a discrete map with small fineness via the so-called \emph{Almgren extension}. Notice that although \cite[Theorem~5.1]{ZhouPositiveRicci} is stated with integer coefficients on an orientable manifold, its proof also applies with mod~2 coefficients without the orientability assumption. Indeed, this adaptation is stated explicitly in \cite[Theorem~6.12]{GasparGuaracoAC}, to which we will refer in the argument.
	We also use the lifting of $\Fcal$-continuous loops of mod~2 boundaries to $L^1$-continuous families of sets of finite perimeter in \cite[Claim~5.2]{MNIndex2}.
	
	\begin{proposition}
		The width $\Wbf$ in \Cref{def:width} is equal to the Almgren--Pitts width $\Wbf_{\mathrm{AP}}$ defined by \eqref{eq:AP-width}, namely
		\begin{equation}\label{eq:equality-AP-W}
			\Wbf(M, g) = \Wbf_{\mathrm{AP}}(M,g;\Z_2).
		\end{equation}
	\end{proposition}
	
	\begin{proof}
		First, let $\Omega\in \Pcal$ be a sweepout in the sense of \Cref{def:sweepout} and let 
		\[ 
		L=\sup_{t\in[0,1]}\Per(\Omega(t))<+\infty.
		\] 
		Set $A(t)=\cur{\Omega(t)}_2$ and $\Phi(t)=\partial A(t)$. By definition, $\Phi(0)=0=\Phi(1)$. Also, by the observation in \Cref{rmk:F-cty-boundaries}, $\Phi$ is $\Fcal$-continuous.
		
		Fix  $0<\delta<\nu_M$ sufficiently small, where $\nu_M$ is as in \cite[Section~6.5]{GasparGuaracoAC}, and choose $0<s<\eta(\delta, L)$, where $\eta(\delta, L)\in(0, \delta)$ is the constant in \cite[Theorem~6.12]{GasparGuaracoAC}. By the uniform $L^1$ continuity of $\Omega$, choose an integer $k$ large enough that for every pair of adjacent vertices $a, b\in I(1, k)_0$
		\[
		\Mbf(A(a)-A(b)) = \Vol(\Omega(b)\Delta\Omega(a))<\min\{s, \Vol(M)/2\},
		\]
		so that $\Fcal(\Phi(b)-\Phi(a))<s$. On each edge $[a,b]$ of $I(1, k)$ apply \cite[Theorem~6.12]{GasparGuaracoAC} to get a uniform $\ell=\ell(\delta, L)$ and a map $\phi_\delta:I(1, k_\delta)_0\to \Zcal_n(M;\Z_2)$, where $k_\delta=k+1+\ell$, of fineness $\fbf(\phi_\delta)\leq\delta$ such that $\phi_\delta(0)=\phi_\delta(1)=0$ and
		\[
		\sup_{v\in I(1, k_\delta)_0}\Mbf(\phi_\delta(v))\leq L+\delta.
		\]
		For each edge $\alpha=[v, w]$ of $I(1, k_\delta)$, let $Q_\alpha$ be the isoperimetric choice for $\phi_\delta(w)-\phi_\delta(v)$ supplied by \cite[\S 6.5, p. 28]{GasparGuaracoAC} and notice that, by first summing over sub-edges of the original subdivision and then over the edges of the original subdivision, we obtain
		\begin{equation}
			\sum_{\alpha\in I(1, k_\delta)_1}Q_\alpha=\sum_{e\in I(1, k)_1}\sum_{\alpha\subset e}Q_\alpha =A(1)-A(0)=\cur{M}_2
		\end{equation}
		by \cite[Theorem~6.12(6)]{GasparGuaracoAC}. Consequently, 
		\begin{equation}
			F_M(\phi_\delta)=[M]_2.
		\end{equation}
		
		For $\delta$ sufficiently small, the Almgren extension theorem \cite[Theorem~2.11]{LMNWeyl} gives an $\Mbf$-continuous loop
		\begin{equation}
			\Psi_\delta:[0,1]\to \Zcal_n(M;\Z_2)
		\end{equation}
		with $\Psi_\delta(v)=\phi_\delta(v)$ for all $v\in I(1, k_\delta)_0$ and
		\begin{equation}
			\sup_{t\in[0,1]}\Mbf(\Psi_\delta(t))\leq \max_{v\in I(1, k_\delta)_0}\Mbf(\phi_\delta(v))+C\delta, 
		\end{equation}
		where $C$ depends on $M$ only.
		
		Therefore, by \cite[Theorem~6.4(1), (3) and \S6.5]{GasparGuaracoAC}, for sufficiently small $\delta$ we have
		\[
		F_M(\Psi_\delta)= F_M(\phi_\delta)=[M]_2.
		\]
		Fix such a $\delta$. By restricting $\Psi_\delta$ to finer and finer subdivisions, we obtain a $(1, \Mbf)$-homotopy sequence $S_\delta$ representing $\Pi$.
		Therefore, 
		\begin{equation}\label{eq:AP-leq-W}
			\Wbf_{\mathrm{AP}}(M,g;\Z_2)\leq \Lbf(S_\delta)\leq \sup_{t\in[0,1]}\Mbf(\Psi_\delta(t))\leq L+(1+C)\delta.
		\end{equation}
		Letting $\delta\downarrow0$ and taking the infimum over $\Omega$ gives $\Wbf_{\mathrm{AP}}(M,g;\Z_2)\leq\Wbf(M,g)$.
		
		For the other direction, let $\{\phi_i\}_i\in \Pi$. For all sufficiently large $i$, the Almgren extension theorem \cite[Theorem~2.11]{LMNWeyl} gives an $\Mbf$-continuous loop $\Phi_i:[0,1]\to \Zcal_n(M;\Z_2)$ with the same values at the vertices and
		\begin{equation}
			\sup_{t\in[0,1]}\Mbf(\Phi_i(t))\leq \max_{v\in \dmn \phi_i}\Mbf(\phi_i(v))+C\fbf(\phi_i),
		\end{equation}
		where, again, $C$ is independent of $i$. As above, by \cite[Theorem~6.4(1), (3) and \S6.5]{GasparGuaracoAC}, 
		\begin{equation}
			F_M(\Phi_i)=F_M(\phi_i)=[M]_2.
		\end{equation}
		By \cite[Claim~5.2]{MNIndex2}, $\Phi_i$ admits a unique $L^1$-continuous lift $\Omega_i:[0,1]\to \Ccal(M)$ such that $\Omega_i(0)=\emptyset$ and $\partial\cur{\Omega_i(t)}_2=\Phi_i(t)$. Since $F_M(\Phi_i)=[M]_2$, the loop $\Phi_i$ is not null-homotopic and the proof of \cite[Theorem~5.1]{MNIndex2} gives that $\Omega_i(1)=M$. 
		
		Thus, each $\Omega_i$ is a sweepout in the sense of \Cref{def:sweepout} and
		\begin{equation}
			\Wbf(M, g)\leq \sup_t\Per(\Omega_i(t))=\sup_t\Mbf(\Phi_i(t))\leq \max_{v\in \dmn \phi_i}\Mbf(\phi_i(v))+C\fbf(\phi_i).
		\end{equation}
		After taking the limsup over $i$ and the infimum over all sequences representing $\Pi$, we obtain 
		\begin{equation}\label{eq:W-leq-AP}
			\Wbf(M, g)\leq \Wbf_{\mathrm{AP}}(M, g;\Z_2).
		\end{equation}
		The two inequalities \eqref{eq:AP-leq-W} and \eqref{eq:W-leq-AP} together imply \eqref{eq:equality-AP-W}. This concludes the proof.
	\end{proof}
	
	\begin{remark}\label{rmk:critical-slices-AP}
		Let $V$ be a stationary $n$-varifold on $M$ of mass $\Wbf$. Then $V$ belongs to the critical set of some minimising sequence of sweepouts, as in \Cref{def:first-width-realiser}\textup{(i)}, if and only if it belongs to the critical set of some Almgren--Pitts minimising sequence in the class $\Pi$ corresponding to $[M]_2$.
		
		Indeed, suppose that $\{\Omega_i\}$ is a minimising sequence of sweepouts whose critical set contains $V$. After passing to a subsequence, choose $t_i\in(0,1)$ such that $|\partial\Omega_i(t_i)|\to V$ as varifolds. After reparametrising each $\Omega_i$, we may assume that $t_i=1/3$, which is a vertex of every subdivision $I(1,k)$ with $k\geq1$.
		
		Apply the first part of the proof of the preceding proposition to each $\Omega_i$ with $\delta=\delta_i\downarrow0$ and $k\geq1$. Both the interpolation on each edge and the Almgren extension preserve the values at the original vertices. Thus, for each $i$, restricting the extension to successively finer subdivisions gives a sequence $S_i=\{\phi_{i,j}\}_j\in\Pi$ such that, for every $j$, we have $\phi_{i,j}(1/3)=\partial\Omega_i(1/3)$ and
		\[
		\max_v\Mbf(\phi_{i,j}(v))
		\leq \sup_t\Per(\Omega_i(t))+(1+C)\delta_i,
		\]
		where the estimate follows from \eqref{eq:AP-leq-W}.
		
		It remains to choose one map from each $S_i$ so that the resulting sequence represents $\Pi$. Fix $R=\{\psi_j\}_j\in\Pi$. Since each $S_i$ is equivalent to $R$, we can choose strictly increasing indices $j_i$ so that $\varphi_i\coloneqq\phi_{i,j_i}$ is joined to $\psi_{j_i}$ by a discrete homotopy of fineness less than $1/i$. We join $\varphi_i$ to $\varphi_{i+1}$ by following this homotopy, then the successive homotopies of $R$ from $\psi_{j_i}$ to $\psi_{j_{i+1}}$, and finally the homotopy from $\varphi_{i+1}$ to $\psi_{j_{i+1}}$ in reverse. After passing to a common refinement, the fineness of the concatenation is bounded by the largest of the individual finenesses and hence tends to zero. Thus $\{\varphi_i\}_i$ is a homotopy sequence equivalent to the subsequence $\{\psi_{j_i}\}_i$ of $R$ and hence represents $\Pi$.
		
		The mass estimate above shows that $\{\varphi_i\}_i$ is minimising. Since $|\varphi_i(1/3)|=|\partial\Omega_i(1/3)|\to V$, its critical set contains $V$.
		
		Conversely, let $\{\phi_i\}\in\Pi$ be a minimising sequence whose critical set contains $V$. After passing to a subsequence, choose vertices $v_i$ such that $|\phi_i(v_i)|\to V$. Extending $\phi_i$ and lifting the resulting loop as in the second part of the proof of the preceding proposition gives a sweepout $\Omega_i$ with
		\[
		\partial\Omega_i(v_i)=\phi_i(v_i),\qquad
		\sup_t\Per(\Omega_i(t))
		\leq \max_v\Mbf(\phi_i(v))+C\fbf(\phi_i).
		\]
		Since $\fbf(\phi_i)\to0$, the sweepouts $\{\Omega_i\}$ form a minimising sequence whose critical set contains $V$.
	\end{remark}
	
	\begin{remark}[Integer coefficients]
		If $M$ is orientable, fix an orientation and let $\Wbf_{\mathrm{AP}}(M, g;\Z)$ denote the width of the integral fundamental class $[M]\in H_{n+1}(M;\Z)$ as in \cite[Section~4.2 and Definition~4.6]{ZhouPositiveRicci}. Then 
		\begin{equation}
			\Wbf(M, g)=\Wbf_{\mathrm{AP}}(M, g;\Z_2)\leq \Wbf_{\mathrm{AP}}(M, g;\Z)\leq \Wbf(M, g).
		\end{equation}
		The first inequality follows by reducing integral homotopy sequences and their discrete homotopies mod~2 and noticing that this does not increase mass or fineness.  
		
		For the second inequality, let $\Omega\in\Pcal$ be a sweepout with $\sup_t\Per(\Omega(t))<+\infty$. Applying \cite[Theorem~5.1]{ZhouPositiveRicci} to $t\mapsto\partial\cur{\Omega(t)}$ gives an integral $(1,\Mbf)$-homotopy sequence $S$ satisfying $\Lbf(S)\leq\sup_t\Per(\Omega(t))$.
		Since $\Omega(0)=\emptyset$ and $\Omega(1)=M$, \cite[Theorem~5.1(iv)]{ZhouPositiveRicci} gives $F_M(S)=[M]$. Finally, taking the infimum over all sweepouts $\Omega$ proves the second inequality. Hence, the width we used also agrees with the integer-coefficient width in Zhou's orientable setting.
	\end{remark}

	\section{\texorpdfstring
	{\cite{CMS1,CMS2,CMSW} imply \Cref{conj:plateau-equivariant} for $9\leq n+1\leq11$}
	{Equivariant Plateau regularity in dimensions 9, 10 and 11}}
    \label{ap:equivariant-Plateau}
	We prove that the results in \cite{CMS1,CMS2,CMSW} imply \Cref{conj:plateau-equivariant} in (ambient) dimensions 9, 10, and 11. The proof follows the reductions in \cite[\S6]{CMS2} and the construction in \cite[Proposition~8.1]{CMSW}. In particular, we shall use the following result for families of disjoint minimising boundaries. 
	
	\begin{theorem}[{\cite[Theorem~1.4 and Corollary~1.6]{CMSW}}]\label{thm:CMSW-foliation}
		Let $(N^{n+1},\mathrm g)$ be a smooth oriented Riemannian manifold without boundary, with $n+1\geq8$, and let $\mathscr{F}$ be a family of minimising boundaries in $N$ with pairwise disjoint supports. Suppose that
		\[
		\bigcup_{A\in\mathscr{F}}\sing A\Subset N,
		\]
		and that $\mathfrak{t}:\bigcup_{A\in\mathscr{F}}\spt A\to\mathbb{R}$ is Lipschitz with respect to the Riemannian distance and constant on $\spt A$ for each $A\in \mathscr{F}$. Then, for almost every $s\in\mathbb{R}$, every $A\in\mathscr{F}$ with $\mathfrak{t}\equiv s$ on $\spt A$ satisfies
		\[
		\sing A=\emptyset\quad\text{if }n+1\leq11,
		\quad \text{and} \quad 
		\dim_{\Hcal}\sing A\leq n-10-\varepsilon_{n}\quad\text{if }n+1\geq12,
		\]
		where $\varepsilon_{n}>0$ depends only on $n$.
	\end{theorem}
	
	We are now ready to state the main result of this appendix.
	
	\begin{theorem}\label{thm:equivariant-Plateau}
		Let $(N^{n+1},\mathrm g)$ be a smooth closed oriented Riemannian manifold, with $n+1\geq9$, and let $\tau$ be a free orientation-reversing isometric involution of $N$. Let $\Gamma\subset N$ be a smooth closed oriented embedded $(n-1)$-submanifold, and suppose that there is an area-minimising integral $n$-current $T$ with $\partial T=\cur{\Gamma}$ and $\tau_\#T=-T$.
		
		There are arbitrarily small $\tau$-equivariant $C^\infty$-perturbations $\Gamma'$ of $\Gamma$ such that every area-minimising integral $n$-current $T'$ with $\partial T'=\cur{\Gamma'}$ is of the form $T'=\cur{\Sigma'}$, where $\Sigma'\subset N$ is a smooth precompact oriented embedded hypersurface with $\partial\Sigma'=\Gamma'$ and $\spt T'=\overline{\Sigma'}$. Its singular set $\sing\Sigma'\coloneqq\overline{\Sigma'}\setminus\Sigma'$ satisfies
		\[
		\sing\Sigma'=\emptyset\quad\text{if }9\leq n+1\leq11,
		\quad\text{and} \quad 
		\dim_{\Hcal}\sing\Sigma'\leq n-10-\varepsilon_{n}\quad\text{if }n+1\geq12,
		\]
		where $\varepsilon_{n}>0$ depends only on $n$. In particular, \Cref{conj:plateau-equivariant} holds for $9\leq n+1\leq11$.
	\end{theorem}
	
	Let us begin with two technical lemmas about minimisers with prescribed boundary.
	
	\begin{lemma}\label{lem:selection-near-unique}
		Let $(N, \mathrm g)$ and $\tau$ be as above, and suppose that $T_{0}$ is the unique area-minimiser for its smooth boundary and satisfies $\tau_\#T_{0}=-T_{0}$. For every $\tau$-equivariant diffeomorphism $\Phi$ sufficiently $C^\infty$-close to the identity, every area-minimiser $Z$ for $\partial(\Phi_\#T_{0})$ is homologous to $\Phi_\#T_{0}$, so there is an integral $(n+1)$-current $Q$ such that
		\[
		Z-\Phi_\#T_{0}=\partial Q.
		\]
		In particular, that boundary admits an area-minimiser $Z'$ with $\tau_\#Z'=-Z'$.
	\end{lemma}
	
	\begin{proof}
		Let $\Phi_{j}\to\mathrm{id}$ smoothly, set $S_{j}=(\Phi_{j})_\#T_{0}$, and choose any area-minimiser $Z_{j}$ for $\partial S_{j}$. Since  $S_{j}$ is a valid competitor, by compactness and uniqueness of $T_0$ as a minimiser, we obtain $Z_{j}\to T_{0}$ in $\Fcal$-distance. Thus, the integral cycles $Z_{j}-S_{j}$ converge to zero in  $\Fcal$-norm. By \cite[Corollary~1.14]{AlmgrenHomCycles} (see also \cite[Corollary~29.3 and \S31]{SimonGMT}), for all large $j$, they bound integral $(n+1)$-currents. Since $\tau_\#(\Phi_\#T_{0})=-\Phi_\#T_{0}$, \Cref{lem:equivariant-minimiser} gives the final assertion.
	\end{proof}
	
	\begin{lemma}\label{lem:plateau-components}
		Let $S\neq0$ be an area-minimising integral $n$-current in $N$, with multiplicity one and boundary $\partial S=\cur{\Lambda}$ for a smooth closed oriented embedded $(n-1)$-submanifold $\Lambda$. Then there is a decomposition
		\[
		S=P_{1}+\cdots+P_{k},
		\quad
		\|S\|=\sum_{i=1}^{k}\|P_{i}\|,
		\]
		where the $P_{i}$ are area-minimising integral currents with pairwise disjoint connected supports and connected regular interiors. Their boundaries are $\partial P_{i}=\cur{\Lambda_{i}}$, where $\Lambda=\bigsqcup_{i=1}^{k}\Lambda_{i}$ and each $\Lambda_{i}$ is a nonempty union of connected components of $\Lambda$. If $S$ is uniquely minimising, so is each $P_{i}$.
	\end{lemma}
	
	\begin{proof}
		By the Hardt--Simon boundary regularity theorem \cite[Theorem~A.1]{CMS1} (see also \cite[Theorem~9.1]{Steinbruchel22}), we may write $S=\cur{\Pscr}$, where $\Pscr$ is a smooth oriented hypersurface with boundary $\partial \Pscr=\Lambda$, and $\mathscr S\coloneqq\overline \Pscr\setminus \Pscr=\sing S\Subset N\setminus\Lambda$ has Hausdorff dimension at most $n-7$. Let $\Pscr_i$ denote the connected components of $\Pscr$, and set $P_i=\cur{\Pscr_i}$ and $\Lambda_i=\partial \Pscr_i$. Each $\Lambda_i$ is a union of connected components of $\Lambda$. Since $\|S\|(\mathscr{S})=0$, then
		\[
		S=\sum_iP_i,
		\quad \text{and} \quad \|S\|=\sum_i\|P_i\|.
		\]
		
		There is no additional boundary in $\mathscr S= \sing S$. Indeed, $\Hcal^{n-1}(\mathscr S)=0$ so, by monotonicity and a standard covering argument, there is a sequence $\{\chi_\ell\}$ of smooth cutoffs $0\leq\chi_\ell\leq1$, vanishing near $\mathscr S$ and equal to one near $\Lambda$ such that $\chi_\ell\to1$ on $N\setminus \mathscr S$ and $\int_N|\nabla\chi_\ell|\,d\|S\|\to 0$. Then for a smooth $(n-1)$-form $\omega$, Stokes' theorem on $\Pscr_i$ gives
		\begin{equation}\label{eq:Stokes-cutoff}
		P_i\bigl(d(\chi_\ell\omega)\bigr)=\cur{\Lambda_i}(\omega).
		\end{equation}
		Since $P_i(d\chi_\ell\wedge\omega)\to 0$ and $P_i(\chi_\ell\,d\omega)\to P_i(d\omega)$ as $\ell\to \infty$, by taking the limit in \eqref{eq:Stokes-cutoff}, we obtain $\partial P_i=\cur{\Lambda_i}$.
		
		For any integral current $Q$ with $\partial Q=\partial P_i$, comparison with $S-P_i+Q$ gives
		\begin{equation}\label{eq:comparison-decomposition}
		\Mbf(S)\leq\Mbf(S-P_i+Q)
		\leq\Mbf(S)-\Mbf(P_i)+\Mbf(Q).
		\end{equation}
		Hence $P_i$ is area-minimising. The same argument applies to any finite sum of the $P_i$. Moreover, $\Lambda_i\neq\emptyset$, since otherwise we could take $Q=0$ and contradict $P_i\neq0$. There are therefore only finitely many $P_i$, because the $\Lambda_i$ partition the finitely many connected components of $\Lambda$.
		
		Boundary regularity implies that $\spt P_i$ and $\spt P_j$ cannot intersect on $\Lambda$ for $i\neq j$.
		Moreover, if $\spt P_i$ and $\spt P_j$ met in $N\setminus\Lambda$ for some $i\neq j$, the minimiser $A=P_i+P_j$ would have connected support there and hence connected regular part by \cite[Lemma~2.5]{CMS1}. Since $\partial P_i=0$ in $N\setminus\Lambda$, the Constancy Theorem \cite[26.27]{SimonGMT} would give $P_i=mA$ on $\reg A$ for a constant integer $m$. However, $P_i=A$ locally on the regular component of $S$ defining $P_i$, whereas $P_i=0$ locally on the component defining $P_j$. Thus $m$ would have to equal both $1$ and $0$, a contradiction. Therefore the supports of the $P_i$ are pairwise disjoint.
		
		Finally, if $S$ is uniquely minimising and $Q$ is another minimiser for $\partial P_i$, then \eqref{eq:comparison-decomposition} shows that $S-P_i+Q$ is a minimiser for $\partial S$. Uniqueness gives $S-P_i+Q=S$, and hence $Q=P_i$.
	\end{proof}
	
	\begin{proof}[Proof of \Cref{thm:equivariant-Plateau}]
	If $T=0$, the conclusion is immediate. Assume $T\ne0$. We first reduce to the case in which $T$ is uniquely minimising and has multiplicity one. The Riemannian boundary regularity theorem \cite[Theorem~9.1]{Steinbruchel22} and the Hardt--Simon decomposition \cite[Appendix~A]{CMS1} give smooth precompact oriented hypersurfaces
	\[
	\mathscr P^{(r)} =\left\{x\in\spt T\setminus\sing T:\Theta_T(x)\geq r-\tfrac12\right\},\quad r=1,\ldots,m,
	\]
	where $m$ denotes the maximum multiplicity of $T$ on its regular
    interior. These hypersurfaces are oriented consistently with $T$,
    with boundaries
	\[
	\partial\mathscr P^{(r)}=\Gamma^{(r)}\coloneqq\left\{x\in\Gamma:\Theta_T(x)=r-\tfrac12\right\}.
	\]
	Their associated currents are multiplicity-one area-minimisers and satisfy
		\[
		T=\sum_{r=1}^{m}\cur{\Pscr^{(r)}},
		\quad
		\|T\|=\sum_{r=1}^{m}\|\cur{\Pscr^{(r)}}\|,
		\quad
		\partial\cur{\Pscr^{(r)}}=\cur{\Gamma^{(r)}},
		\]
	and $\overline{\mathscr P^{(s)}}\subset\overline{\mathscr P^{(r)}}\setminus\Gamma^{(r)}$ for $r<s$. 
	Applying \Cref{lem:plateau-components} to each current $\cur{\mathscr P^{(r)}}$ shows that $\mathscr P^{(r)}$ has finitely many connected components, all with nonempty boundary. Since $\tau$ preserves the density of $T$ and $\tau_\#T=-T$, each $\mathscr P^{(r)}$ is $\tau$-invariant and $\tau_\#\cur{\mathscr P^{(r)}}=-\cur{\mathscr P^{(r)}}$.
		
	Choose small $\tau$-invariant collars of $\Gamma^{(1)}$ in $\mathscr P^{(1)}$, disjoint from $\overline{\mathscr P^{(r)}}$ for $r\geq2$. Let $A$ be the current induced by the union of these collars, oriented consistently with $T$, and set $T_*=T-A$. The trimming argument of \cite[Lemma~A.3]{CMS1} shows that $T_*$ is uniquely minimising, and the $\tau$-invariance of the collars implies that $\tau_\#T_*=-T_*$. Relabel $T_*$ and its boundary as $T$ and $\Gamma$, respectively.
		
	If $m>1$, apply the multiplicity reduction of \cite[Claims~6.2--6.3]{CMS2}, whose proofs apply in $N$ using the boundary regularity and component decomposition above. The oriented unit normal $\nu$ to $\mathscr P^{(1)}$ near $\Gamma^{(m)}$ satisfies $d\tau(\nu)=\nu\circ\tau$, since $\tau$ reverses both ambient and current orientations. At each step, choose the $\tau$-equivariant boundary perturbation sufficiently small that \Cref{lem:selection-near-unique} provides an area-minimiser $T'$ satisfying $\tau_\#T'=-T'$. Trimming $\tau$-invariant boundary collars then restores uniqueness, as above, before the next perturbation. Thus the finite iteration described at the end of \cite[\S6.3]{CMS2}  applies equivariantly. After arbitrarily small perturbations and relabelling, we may consequently assume that $T$ is uniquely minimising, has multiplicity one, and satisfies $\tau_\#T=-T$.
	
	By \Cref{lem:plateau-components}, write $T=\sum_{i=1}^kP_i$, with $\partial P_i=\cur{\Gamma_i}$, and choose neighbourhoods $W_i$ of $\spt P_i$ with pairwise disjoint closures, permuted by $\tau$. Following \cite[Claim~8.2(i)--(iii)]{CMSW}, using the local proof of \cite[Lemma~5.7]{CMS1} away from $\Gamma$ and extending through the smooth boundary collars, choose a $\tau$-invariant open set $D$ with smooth boundary such that
	\[
	\Gamma\subset\partial D,\quad
	\spt T\setminus\Gamma\subset D,\quad
	P_i=\partial\cur{E_i}\quad \text{in }W'_i\coloneqq W_i\cap D,
	\]
	where each $E_i$ has finite perimeter and $\spt T$ meets $\partial D$ smoothly and transversely along $\Gamma$. The construction can be made equivariantly because $\tau$ preserves the oriented normal and the corresponding local sides.
	
	Choose a $\tau$-equivariant boundary foliation $\Gamma_s\subset\partial D$, $s\in[0,a]$, as in \cite[proof of Claim~8.2, (I)--(II)]{CMSW}, and extend it to diffeomorphisms $\Psi_s$ of $N$ commuting with $\tau$, with $\Psi_0=\mathrm{id}$ and $\Gamma_s=\Psi_s(\Gamma)$. Let $\mathcal M_s$ denote the set of all area-minimisers with boundary $\cur{\Gamma_s}$.
	
	The compactness and regularity arguments of \cite[\S\S6.1--6.2]{CMS2} and \cite[proof of Claim~8.2]{CMSW}, using \Cref{lem:plateau-components}, give $T_s\to T$ in $\Fcal$-norm as $s\to0$ for every choice $T_s\in\mathcal M_s$, with smooth multiplicity-one convergence on compact regular regions, including up to $\Gamma$. For sufficiently small $a>0$, every $T_s$ has multiplicity one and is supported in $\bigcup_iW_i$. Setting $P_{i,s}=T_s\mres W_i$ and $\Gamma_{i,s}=\Psi_s(\Gamma_i)$, we have
	\[
	T_s=\sum_{i=1}^kP_{i,s},
	\quad
	\partial P_{i,s}=\cur{\Gamma_{i,s}}.
	\]
	Each $P_{i,s}$ is area-minimising and has connected support and connected regular interior, as in \cite[proof of Lemma~4.6]{CMS1}, using \Cref{lem:plateau-components}. The same convergence gives smooth transverse intersection with $\partial D$ along $\Gamma_s$,
	\begin{equation}\label{eq:replacement-confinement}
		\spt T_s\subset\overline D,
		\quad
		\spt T_s\cap\partial D=\Gamma_s,
	\end{equation}
	and compact sets $K_i\Subset W'_i$ containing $\sing P_{i,s}$ for every $s\in[0,a]$.
		
	Let $B_{i,s}$ be the current induced by the strip swept from $\Gamma_i$ to $\Gamma_{i,s}$ in $\partial D$, oriented so that $\partial B_{i,s}=\cur{\Gamma_i}-\cur{\Gamma_{i,s}}$. The integral cycles $P_{i,s}-P_i+B_{i,s}$ converge to zero in $\Fcal$-norm, so \cite[Corollary~1.14]{AlmgrenHomCycles} gives integral fillings $Q_{i,s}$ with $\Mbf(Q_{i,s})\to0$. As in the proof of \Cref{lem:pc-collar}, the Constancy Theorem and $\Mbf(Q_{i,s})\to0$ imply $\spt Q_{i,s}\subset\overline D$ for sufficiently small $a>0$. Thus
	\begin{equation}\label{eq:filling-identity}
		P_{i,s}-P_i=\partial Q_{i,s}-B_{i,s},
		\ \text{ and }\ 
		\spt Q_{i,s}\subset\overline D.
	\end{equation}
	
	For $s<t$, \eqref{eq:filling-identity} makes $P_{i,t}$ homologous to $P_{i,s}+B_{i,s}-B_{i,t}$ in $\overline D$. Applying \cite[Lemma~2.8]{CMS1} gives
	\begin{equation}\label{eq:replacement-disjointness}
		\spt P_{i,s}\cap\spt P_{i,t}=\emptyset
	\end{equation}
	for $s\neq t$.
	For two choices $P$ and $\widehat P$ of $P_{i,s}$, \eqref{eq:filling-identity} gives $P-\widehat P=\partial R$ with $\spt R\subset\overline D$, since the boundary strips cancel. The cut-and-paste argument in the proof of \cite[Lemma~2.8]{CMS1} therefore excludes smooth crossing in $D$. By \cite[Lemma~2.7]{CMS1}, their restrictions to $D$ coincide up to sign or have disjoint supports. The negative sign is impossible: both currents are supported in $\overline D$ and have no mass on $\partial D$, so it would imply $P=-\widehat P$ in $N$, contrary to their common nonzero oriented boundary.
	
	Finally, in $W'_i$, \eqref{eq:filling-identity} gives $P_{i,s}=\partial\bigl(\cur{E_i}+Q_{i,s}\bigr)$.
	Since $P_{i,s}$ has multiplicity one and connected regular interior, the decomposition argument at the beginning of the proof of \cite[Proposition~3.3]{CMS1} gives $P_{i,s}=\partial\cur{E_{i,s}}$ in $W'_i$ for a set $E_{i,s}$ of finite perimeter, and its restriction to $W'_i$ is a minimising boundary.
		
	By construction, there is $b>0$ such that
	\begin{equation}\label{eq:boundary-separation}
		\dist_{\mathrm g}(\Gamma_s,\Gamma_t)\geq b|s-t|
	\end{equation}
	for all $s, t\in [0,a]$. For $s\neq t$, the currents $P_{i,s}$ and $P_{i,t}$ minimise for the same metric, have disjoint supports, and meet $\partial D$ in uniformly smooth transverse collars. The comparison used in \cite[proof of Claim~9.3(v), (9.20)--(9.21)]{CMSW} therefore gives
	\begin{equation}\label{eq:support-separation}
		\dist_{\mathrm g}(\spt P_{i,s},\spt P_{i,t})\geq c_i|s-t|.
	\end{equation}
	Notice that after decreasing $a$, the same constant $c_i>0$ works for every $s,t\in[0,a]$ and every choice $T_s\in\mathcal M_s$, $T_t\in\mathcal M_t$.
	
	As in \cite[proof of Proposition~8.1]{CMSW}, consider, for each $i$,
	\[
	\mathscr F_i=\{T_s\mres W'_i:s\in[0,a],\ T_s\in\mathcal M_s\}
	\]
	as a set of currents in $W'_i$. We have shown that for each $i$, the elements of $\mathscr{F}_i$ are minimising boundaries with pairwise disjoint relative supports, and their singular sets lie in $K_i\Subset W'_i$. The function
	\[
	\mathfrak t_i(x)=s
	\quad\text{for }x\in\spt(T_s\mres W'_i),\qquad T_s\in\mathcal M_s,
	\]
	is well-defined and Lipschitz by \eqref{eq:support-separation}, since intrinsic distance in $W'_i$ dominates $d_{\mathrm g}$. Applying \Cref{thm:CMSW-foliation} to these finitely many families shows that, for almost every $s\in[0,a]$, every $T_s\in\mathcal M_s$ has the required interior regularity. Boundary regularity and multiplicity one then conclude the argument. Taking $s\to0$ along a sequence consisting entirely of such parameters completes the proof.
	\end{proof}
	
	\raggedbottom
    \bibliographystyle{amsalpha}
    \bibliography{genregbiblio}
\end{document}